\PassOptionsToPackage{dvipsnames}{xcolor}
\documentclass{article}

\usepackage{amsmath,amsthm,amsfonts}
\usepackage{colonequals}
\usepackage{todonotes}
\usepackage{mathtools}
\usepackage{latexsym}
\usepackage{tikz,tikz-cd}
\usepackage{comment}
	\usetikzlibrary{decorations.pathreplacing,fit,arrows.meta}
\usepackage{enumitem}
	\setlist[enumerate]{label=(\roman*)}  
	\setlist[enumerate,2]{label=(\alph*)}  
\usepackage[T1]{fontenc}
\usepackage[noadjust]{cite}
\usepackage{amssymb,xparse}
\usepackage{scalerel}
\usepackage{geometry}
\usepackage{bm}				
\usepackage{centernot}
\usepackage{xcolor}
\usepackage[outline]{contour}
\usepackage{authblk}

\colorlet{dgray}{black!45}
\colorlet{cgray}{dgray!64}
\colorlet{mgray}{dgray!37}
\colorlet{lgray}{mgray!40}

\tikzset{
	cbox/.style={
		rectangle, 
		thin, 
		draw=mgray, 
		fill=lgray, 
		inner sep=0mm,
	},
	setlabel/.style={
		anchor=south west,
		font=\scriptsize,
		color=cgray, 
		inner sep=2pt, 
	},
	catlabel/.style={
		anchor=south west,
		font=\small,
		color=cgray, 
		inner sep=3pt, 
	}
}

\usepackage[draft=false]{hyperref}
\hypersetup{colorlinks,
	linkcolor=black,
	citecolor=dgray,
	urlcolor=dgray,
	pdftitle={Category theory meets linear algebra: a generalization of enrichment},
	pdfauthor={Paolo Perrone}}

\usepackage[noabbrev,capitalize]{cleveref}
\crefname{construction}{Construction}{Constructions}
\Crefname{construction}{Construction}{Constructions}

\usepackage{etoolbox}
\patchcmd{\thebibliography}{\section*{\refname}}{\section*{\refname}\addcontentsline{toc}{section}{\refname}}{}{\GenericWarning{}{References ToC patch failed}}

\allowdisplaybreaks

\newtheorem{theorem}{Theorem}[section]
\newtheorem{proposition}[theorem]{Proposition}
\newtheorem{lemma}[theorem]{Lemma}
\newtheorem{corollary}[theorem]{Corollary}
\newtheorem{definition}[theorem]{Definition}

\newtheorem{assumption}[theorem]{Assumption}
\theoremstyle{definition}
\newtheorem{notation}[theorem]{Notation}
\newtheorem{example}[theorem]{Example}

\newtheorem{remark}[theorem]{Remark}
\newtheorem{construction}[theorem]{Construction}

\numberwithin{equation}{section}

\let\originalleft\left
\let\originalright\right
\renewcommand{\left}{\mathopen{}\mathclose\bgroup\originalleft}
\renewcommand{\right}{\aftergroup\egroup\originalright}

\newcommand{\N}{\mathbb{N}}

\newcommand{\C}{\mathbb{C}}

\newcommand{\into}{\hookrightarrow}

\newcommand{\cat}[1]{{\mathbf{#1}}} 
\newcommand{\op}{\mathrm{op}}
\newcommand{\id}{\mathrm{id}} 		

\DeclareMathOperator*{\colim}{colim}
\DeclareMathOperator{\Obj}{Obj}
\newcommand{\profunto}{\boldsymbol{\nrightarrow}} 
\tikzset{functor/.style={line width=0.6pt,-{>[scale=1]}}}
\tikzset{profunctor/.style={line width=0.6pt,-{>[scale=1]},"\boldsymbol{/}"{description, inner sep=-2},/tikz/commutative diagrams/labels={inner sep=1ex}}} 

\newcommand{\End}[1]{\displaystyle\int_{#1}} 

\newcommand{\newterm}[1]{\textbf{#1}}

\newcommand{\cR}{\cat{R}}			

\newcommand{\RMat}{\cR\text{-}\cat{Mat}}	
\newcommand{\DMat}{\mathbb{M}\mathrm{at}(\cR)}	
\newcommand{\Set}{\cat{Set}}
\newcommand{\Vect}{\cat{Vect}}
\newcommand{\Hilb}{\cat{Hilb}}
\newcommand{\Pfin}{\mathcal{P}_{\mathrm{fin}}}	
\newcommand{\pt}{o}				

\title{\bf Category theory meets linear algebra: \\
		a generalization of enrichment}

\author{Paolo Perrone}
\affil{University of Oxford}
\date{\today}

\begin{document}

\maketitle

\begin{abstract}
	A category enriched in a monoidal category $\cat{V}$ with compatible coproducts can be described as a monad in the bicategory of $\cat{V}$-valued matrices.
	In this work we replace the coproduct by the additive structure of a \emph{rig category} $\cR$ (a.k.a.\ bimonoidal category), obtaining a notion of enrichment where the ``sum over intermediate objects'' need not be a disjoint union. This includes, for example, the usual addition of nonnegative real numbers.

	The resulting notion of an \emph{$\cR$-category} composes through \emph{all intermediate objects at once}, in a way reminiscent of path integrals, and is more general than an enriched category: every $\cR$-category has an underlying enriched category of single-path composites, but forming it, in general, loses information.
	Crucially, as we prove, $\cR$-categories still satisfy a Yoneda lemma. We therefore argue that we can think of them as \emph{categories}, in a general sense: for example, we can talk about their universal properties.

	This work is devoted to setting up the basic theory. We define a notion of infinitary sums (as filtered colimits of finitary ones) which allows us to multiply infinite matrices.
	We then study these matrices and their algebra, give a graph-theoretic interpretation, and define $\cR$-categories as monads.
	We define $\cR$-presheaves as modules (which, unlike in a traditional enrichment, are not always functors), and state and prove a Yoneda lemma for them.
	As an example, we study the categories over the nonnegative extended reals, their universal properties, and their absolute weights.
\end{abstract}

{
\tableofcontents
}

\section{Introduction}

A category can be seen as a graph equipped with identities and composition.
By suitably ordering the vertices, we can encode the graph via its \emph{adjacency matrix}, and many graph-theoretic operations become linear algebra: for example, counting the paths of length two from $x$ to $z$ amounts to squaring the matrix,
\begin{equation*}
	(M^2)(x,z) \;=\; \sum_{y} M(x,y)\cdot M(y,z) ,
\end{equation*}
a sum, over all intermediate vertices $y$, of products of matrix entries.
We can also look at category theory from this point of view: hom-sets assemble into a ``matrix'' $\cat{C}(-,-)$ indexed by pairs of objects, and composition is a map\footnote{Mind that in the formula we have a coproduct, not a coend. (A coend would make the map an isomorphism.)}
\begin{equation*}
	\coprod_{y} \; \cat{C}(x,y)\times\cat{C}(y,z) \longrightarrow \cat{C}(x,z),
\end{equation*}
which is again a ``sum of products'', with the disjoint union playing the role of the sum, and the cartesian product playing the role of the product.
This idea is classical, and it is one of the standard ways to define enriched categories: given a monoidal category $\cat{V}$ with coproducts over which $\otimes$ distributes, one forms a bicategory of \emph{$\cat{V}$-valued matrices}, with matrix multiplication given by the formula above (with $\coprod$ and $\otimes$).
The $\cat{V}$-enriched categories are exactly the {monads} in this bicategory \cite{benabou,bcsw}.

In this work we take the linear-algebraic analogy one step further, and ask what happens if the sum appearing in matrix multiplication is \emph{not}, or at least not necessarily, a coproduct.
The natural setting is that of \emph{rig categories}, also known as \emph{bimonoidal categories} \cite{laplaza,johnsonyau}.
These are categories $\cR$ with two monoidal structures $(\oplus,O)$ and $(\otimes,I)$, with $\otimes$ distributing over $\oplus$ up to coherent isomorphism.
Examples include the categories $(\Set,\sqcup,\times)$ and $(\Vect,\oplus,\otimes)$, where $\oplus$ is a coproduct, as well as the poset $([0,\infty],\le)$ with \emph{addition} and multiplication of numbers, the \emph{arithmetic rig category}.
Given such an $\cR$, we form a bicategory $\RMat$ of $\cR$-valued matrices, with composition
\begin{equation*}
	(N\circ M)(x,z) \;=\; \bigoplus_{y} \; M(x,y)\otimes N(y,z) ,
\end{equation*}
and we define an \emph{$\cR$-category} to be a monad in $\RMat$.
When $\oplus$ is a coproduct we recover enriched categories, but in general we get something new.
The composition law of an $\cR$-category is a morphism
\begin{equation*}
	\bigoplus_{y} \; M(x,y)\otimes M(y,z) \longrightarrow M(x,z)
\end{equation*}
out of the \emph{total} sum over all intermediate objects, and when $\oplus$ is not a coproduct, such a morphism need not be determined by its behavior on the single components $x\to y\to z$: we can only compose through ``all intermediate objects at once'', a little as in a path integral.
(Compare with how, in an enriched category, single morphisms do not determine the entire ``hom-stuff'' between any two objects.)

This extra generality is what one needs in situations where composition involves genuine ``superposition'' of the different paths.
Our guiding example will be the arithmetic rig category. Over this category, matrix composition can be interpreted as the (unnormalized) Chapman--Kolmogorov formula for transition kernels, and so the theory developed here connects naturally to Markov chains and potential theory.
This rig category is similar to, but different from, the \emph{tropical} rig category $([0,\infty],\ge,\min,+)$, where $\min$ is a coproduct.
Its (traditionally enriched) categories are \emph{Lawvere metric spaces} \cite{lawvere-metric}, and its matrix calculus is the algebra of shortest paths.
The two rig categories are related by \emph{Maslov dequantization} (\cref{maslovdeq}), with the arithmetic structure as the ``quantized'' one.
So, in a way, this paper develops enriched category theory \emph{before} dequantization.

The theory that emerges for the arithmetic base has two complementary layers, and both carry mathematical content.
First, the $\cR$-categories over this base, which we characterize completely, are exactly the \emph{reachability structures} $\delta_X+\infty\cdot T$, for $T$ a transitive relation, with hom-values on the three-point scale $\{0,1,\infty\}$ (\cref{trivialrplus}).
This explains why such objects are not usually encountered in linear algebra: linear algebra does not normally work with the value $\infty$, and the only such structures with finite entries are identity matrices. It's only through the \emph{categorical point of view} that we can see the value of allowing infinities.
Second, at the level of \emph{modules}, the theory is equally rich.
Presheaves and copresheaves (\cref{presheaves}), together with the calculus of graphs, walks, and path matrices (\cref{secgraphs}), recover known ideas in graph theory and related fields such as discrete (super)harmonic functions, potentials and Green functions, and consistent heuristics.

Last but not least, even in this new setting, the core structures of category theory remain available:
a Yoneda lemma holds with no extra assumptions (not even monoidal closure of $\cR$, see \cref{yonedathm}), and representability gives universal properties and weighted (co)limits, which over the arithmetic base we again describe completely (\cref{arithcolimits,arithstrong}).

\paragraph{Outline.}
In \cref{rigcats} we review rig categories, and develop \emph{infinitary sums} as filtered colimits of finite ones (\cref{secinfsums}); the coherence proofs are collected in \cref{appcoherence}.

In \cref{matrices} we construct the bicategory $\RMat$ of $\cR$-valued matrices, and give a graph-theoretic interpretation (\cref{secgraphs}) which will be useful throughout the paper.
We then organize matrices, functions, and \emph{fiberwise} squares into a double category $\DMat$ (\cref{secsquares,secdouble}), whose squares recover the lumpability conditions of Markov chains (\cref{exmarkovmorphism,exexactlumping}).
We show that it has all companions, and that the existence of its conjoints measures exactly how far $\oplus$ is from a coproduct (\cref{conjointdichotomy}).

In \cref{rcats} we define $\cR$-categories as monads in $\RMat$, prove that for $\oplus=\sqcup$ they coincide with enriched categories (\cref{thmcoproduct}), and classify them completely over the arithmetic base (\cref{trivialrplus}).
We then define $\cR$-functors as vertical monad morphisms in $\DMat$, as well as their objects of natural transformations (\cref{defweighted}).

In \cref{presheaves} we study presheaves and copresheaves as left and right $\cR$-modules, construct their objects of natural transformations (\cref{secnat}), and prove our version of the Yoneda lemma (\cref{yonedathm}).
Universal properties follow, with adjunctions, weighted (co)limits and absolute weights completely worked out over the arithmetic base (\cref{secuniversal,secwcolimits,secabsolute}).

\paragraph{Where these ideas have appeared before.}
The standard reference for (traditional) enriched categories remains \cite{kelly}.
Matrices valued in a monoidal category with coproducts, and enriched categories as monads therein, go back to B\'enabou \cite{benabou,distributeurs}, with the general ``variation through enrichment'' perspective developed in \cite{bcsw}. 

Our main examples of base posets come from Lawvere's view of metric spaces as enriched categories \cite{lawvere-metric}.

Rig (bimonoidal) categories and their coherence are due to Laplaza \cite{laplaza}; we follow the modern treatment of the volumes of Yau and Johnson \cite{johnsonyau,johnsonyau2,johnsonyau3}. In particular, the first volume constructs, for every tight bimonoidal category, a bicategory of \emph{finite} matrices, symmetric monoidal when the base is tight symmetric \cite[Chapter~8]{johnsonyau}.
Our $\RMat$ extends their bicategory to infinite index sets.
It should be noted that a finite-matrix version of the double category of \cref{secdouble}, available over \emph{every} tight bimonoidal base (\cref{finitedouble}), answers affirmatively the first part of \cite[Question~A.1.5]{johnsonyauopen}, which asks whether this matrix bicategory is the horizontal bicategory of a double category.\footnote{Mind that the content is in the specific lift, with all functions as tight morphisms and companions for all of them: every bicategory being the horizontal bicategory of \emph{some} double category, with only identity tight arrows \cite{orendain}.}

Matrices over the rig category $(\Vect,\oplus,\otimes)$ appear prominently in the theory of \emph{2-vector spaces} of Kapranov and Voevodsky \cite{kapranovvoevodsky}.

The closest precedent we know of for the \emph{monads} over a non-coproduct sum comes by duality.
The enriched \emph{cocategories} of Vasilakopoulou \cite{vasilakopoulou}, comonads in $\cat{V}$-matrices, are, for finite object sets, exactly our monad objects over the opposite base, with addition opposite to a coproduct and not necessarily a coproduct itself.
(Here we study the construction over general summable rig bases, including sums which are neither coproducts nor products, and develop the corresponding fiberwise functors and module theory.)
Otherwise, in the long tradition of describing categorical structures as monads in bicategories of spans, relations, matrices, or polynomials, composition is built from pullbacks, joins, or coproducts (see \cite{buckleygarner} for a recent account of this pattern).
Accordingly, the monads include ordinary categories, enriched categories, and $T$-categories.

Double categories of matrices in the coproduct case are among the motivating examples of framed bicategories \cite{shulman-framed} and proarrow equipments \cite{wood-proarrows}; monads and their morphisms in double categories are developed in \cite{fgk}; and the virtual (multicategorical) approach to matrices, which needs no sums but again gives traditional enrichments, appears in \cite{leinster-operads,cruttwellshulman}.

Finally, infinitary operations indexed by arbitrary sets, defined through their finite partial evaluations, appear in partially additive categories \cite{arbibmanes} and unique decomposition categories \cite{haghverdi}.
In categorical probability, \emph{infinite tensor products} are constructed as limits over the directed poset of finite subsets in \cite{fritzrischel}, a construction which is formally dual to our infinitary sums (see \cref{frduality}).

\paragraph{Conventions.}
We write $\cat{V},\cR,\dots$ for categories, $X,Y,Z,\dots$ for sets, $x,y,z,\dots$ for their elements, and $A,B,C,\dots$ for objects of $\cR$.

Throughout, we make use of the coherence theorem for bimonoidal categories \cite{laplaza,johnsonyau}.
Parallel composites of coherence isomorphisms (associators, unitors, symmetries of the sum, distributors, absorbers) between two functorial expressions are equal, \emph{provided that the summands of the distributivity normal forms are labelled by pairwise distinct formal monomials}.
In our applications the summands are labelled by pairwise distinct indices or paths. 
We often treat these coherence isomorphisms as if they were identities. Where more care is needed, chiefly for the infinitary sums, we give explicit arguments in \cref{appcoherence}.

\paragraph{Acknowledgements.}
This paper resulted from ideas discussed with several researchers at different points in time, such as Caio Alves (for graph theory), Tobias Fritz (for Hilbert direct sums), Rostislav Matveev (for the tropical aspects), Sean Moss (for the free monad vs.\ Kleene star distinction), David Jaz Myers (for double categories), Walter Tholen (for Yoneda theory), Simon Willerton (for Lawvere metric spaces), and for sure many others. I want to thank them all. 

I also would like to thank the students of my Applied Category Theory course in Oxford, for their sharp intuition on how similar Markov chains and enriched categories are. This work can hopefully provide some answers to their very good questions.

\section{Rig categories}\label{rigcats}

Let's begin by setting up the base of our generalized enrichment.
In this section we recall rig categories, and give the examples that we will use throughout.
We also construct infinite sums as filtered colimits of finite ones (\cref{secinfsums}).
The coherence details, when not present in the literature, will be given in \cref{appcoherence}.

\subsection{Definition and first examples}

A rig category is, informally, a category with two monoidal structures (\emph{sum} and \emph{product}) which form a semiring with unit up to coherent isomorphism.

\begin{definition}\label{defrig}
	A \newterm{rig category}, or \newterm{bimonoidal category}, consists of a category $\cR$ together with
	\begin{itemize}
		\item a symmetric monoidal structure $(\oplus, O)$, called \emph{sum} or \emph{addition};
		\item a monoidal structure $(\otimes, I)$, called \emph{product} or \emph{multiplication};
		\item natural \emph{distributivity} isomorphisms\footnote{Also called \emph{distributors}, not to be confused with profunctors a.k.a.\ relators a.k.a.\ bimodules.}
		\begin{equation*}
			A\otimes(B\oplus C) \;\cong\; (A\otimes B)\oplus(A\otimes C),
			\qquad
			(A\oplus B)\otimes C \;\cong\; (A\otimes C)\oplus(B\otimes C),
		\end{equation*}
		\item and natural \emph{absorption} isomorphisms
		\begin{equation*}
			A \otimes O \;\cong\; O \;\cong\; O\otimes A ,
		\end{equation*}
	\end{itemize}
	satisfying the ``obvious'' coherence conditions given in \cite{laplaza,johnsonyau}.
\end{definition}

We do not assume that $\otimes$ is braided or symmetric, nor that $\oplus$ is a coproduct.
In the terminology of \cite{johnsonyau}, rig categories in this sense are the \emph{tight bimonoidal categories}.

\begin{example}[rigs]\label{exrigs}
	Every rig (i.e.~a ``ring without negatives'', such as $\N$ or the Boolean rig $\{0,1\}$) can be seen as a discrete rig category.
	More interestingly for us, a rig which is also a poset, with $\oplus$ and $\otimes$ monotone, is a rig category with morphisms given by the order.
	Two examples on the same underlying set $[0,\infty]$ will be important in what follows:
	\begin{enumerate}
		\item the \emph{arithmetic} rig category $([0,\infty], \le, +, \cdot\,)$, with $O=0$ and $I=1$, and with the convention $0\cdot\infty=\infty\cdot 0=0$;
		\item the \emph{tropical} rig category $([0,\infty], \ge, \min, +)$, with $O=\infty$ and $I=0$. Note the reversed order: a morphism $a\to b$ means $a\ge b$.
	\end{enumerate}
	In the tropical case $\oplus=\min$ is a coproduct (= least upper bound in the reversed order); in the arithmetic case $\oplus=+$ is not.
\end{example}

\begin{example}[distributive monoidal categories]\label{exdistmon}
	A \emph{distributive monoidal category} is a monoidal category $(\cR,\otimes,I)$ with finite coproducts over which $\otimes$ distributes.
	These are exactly the rig categories with $\oplus=\sqcup$ the coproduct (and $O$ initial).
	Examples: $(\Set,\sqcup,\times)$, more generally any category with finite limits and colimits where the \emph{cartesian} product distributes over coproducts. Also $(\Vect,\oplus,\otimes)$, where the direct sum is a (bi)product and a coproduct, and the \emph{tensor} product, not the cartesian one, is distributing over it; similarly, modules over a commutative ring, abelian groups, etc.
\end{example}

\begin{example}[Hilbert spaces and contractions]\label{exhilb}
	Let $\Hilb_1$ be the category of (say, complex) Hilbert spaces and linear maps of norm at most $1$ (``contractions'' or ``short maps'').
	The direct sum $A\oplus B$ (with the $\ell^2$ norm) and the Hilbert space tensor product $A\otimes B$ make $\Hilb_1$ a rig category.
	Here $\oplus$ is \emph{not} a coproduct: the canonical injections $A\to A\oplus B$ are isometries, but pairing two contractions $A\to C$ and $B\to C$ in general produces a map $A\oplus B\to C$ of norm up to $\sqrt{2}$.
\end{example}

\begin{example}[graphs]\label{exgraphrig}
	Take the category $\cat{G}$ of undirected graphs (sets with a symmetric relation, so loops are allowed) and graph homomorphisms, with the graph semiring operations of \cite{fritzgraphs}:
	\begin{itemize}
		\item The sum is the \emph{join}, i.e.~disjoint union with all edges between summands added, with $O$ the empty graph (initial);
		\item The \emph{disjunctive product} $G\otimes H$ has vertex set $V(G)\times V(H)$, with
		\begin{equation*}
			(g,h)\sim(g',h') \qquad\iff\qquad g\sim_G g' \;\text{ or }\; h\sim_H h' .
		\end{equation*}
		and $I$ the unlooped singleton.
	\end{itemize} 
	These operations can be motivated by seeing edges as modeling \emph{distinctions} rather than connections between vertices. (See \cref{exchannel} below for an example.) This way:
	\begin{itemize}
		\item In the sum (join), the vertices of different summands are all distinguishable from each other;
		\item In the disjunctive product, a vertex $(g,h)$ is distinguishable from $(g',h')$ if they are distinguishable in at least one component.
	\end{itemize}
	One can check that this is a non-thin category, and that $\oplus$ is not a coproduct.
\end{example}

\begin{example}[multigraphs]\label{exmultirig}
	We can generalize the example above to the category $\cat{MG}$ of undirected multigraphs, with operations defined as follows:
	\begin{itemize}
		\item The sum, i.e.\ join, adds a \emph{single} edge between each pair of vertices across summands;
		\item In a product, set 
		\begin{equation*}
			E_{G\otimes H}\big((g,h),(g',h')\big) = E_G(g,g')\star E_H(h,h'),
			\qquad A\star B \colonequals A\amalg_{A\times B} B ,
		\end{equation*}
		where $\star$ is the pushout of the two projections in $\Set$, acting on maps by functoriality of the pushout.
	\end{itemize}
	If one set is empty the product gives the other one, and if both are nonempty it gives a singleton. Thus we recover $\cat{G}$ as a full subcategory with the same rig operations.
	(Here is motivation for taking the pushout. Distributivity requires $1\star A\cong 1$: an edge across summands must stay unique after tensoring. So the canonical maps from $A,B$ into $A\star B$ induced by the unit $\varnothing$ must identify any $a\in A$ with any $b\in B$, by naturality along $a:1\to A$, $b:1\to B$. The pushout imposes just these identifications.)
\end{example}

\begin{example}[$\ell^p$ structures]\label{exlp}
	The two structures of \cref{exrigs} belong to a one-parameter family, with the tropical one at $p=\infty$ and the arithmetic one at $p=1$.
	For $0<p<\infty$, the operations
	\begin{equation*}
		a\oplus_p b \;\colonequals\; \big(a^p+b^p\big)^{1/p},
		\qquad
		a\otimes b \;\colonequals\; a\cdot b
	\end{equation*}
	make $([0,\infty],\le)$ a rig category.
	Distributivity is the homogeneity of the $\ell^p$-``norm'', and the infinitary sums of \cref{secinfsums} are given by
	\begin{equation*}
		\bigoplus_p{}_{i\in S}\, a_i = \big(\sum_i a_i^p\big)^{1/p}.
	\end{equation*}
	At $p=\infty$ the sum becomes $\max$, which \emph{is} a coproduct, and the structure is a multiplicative variant of the tropical one.
	In fact, the entire quantitative range $p<\infty$ behaves like the arithmetic case.
	The $p$-th power
	\begin{equation*}
		(-)^p \,:\; \big([0,\infty],\le,\oplus_p,\cdot\,\big) \longrightarrow \big([0,\infty],\le,+,\cdot\,\big)
	\end{equation*}
	is a monotone bijection with $(a\oplus_p b)^p=a^p+b^p$ and $(ab)^p=a^p\,b^p$, preserving $O$, $I$, and all suprema, i.e.~a strict \emph{isomorphism of rig categories}.
\end{example}

\begin{remark}[Maslov dequantization]\label{maslovdeq}
	The family of \cref{exlp} is well known in idempotent analysis.
	Writing $a=e^{-u}$, so that the cost $u=-\ln a$ ranges over the \emph{whole} extended real line, in the reversed order, and $h=1/p$, the operations $(\oplus_p,\cdot\,)$ become
	\begin{equation*}
		u\oplus v \;=\; -h\ln\big(e^{-u/h}+e^{-v/h}\big),
		\qquad
		u\otimes v \;=\; u+v,
	\end{equation*}
	and converge to $(\min,+)$ as $h\to 0^+$, for finite families.
	This is the \emph{Maslov dequantization} of the nonnegative reals into the tropical rig of extended real numbers, with $h$ playing the role of Planck's constant \cite{litvinov}.\footnote{%
	Note that at every finite $h$ the cost rig is a copy of the arithmetic one on the \emph{full} line, including the negatives, and the nonnegative costs are not closed under its sum: for instance, $0\oplus 0=-h\ln 2<0$.}
	In other words, \emph{categories are a dequantized phenomenon} in the Maslov sense (see \cref{tropicallimit}).
	In this light, the subject of this paper could be called enriched category theory before dequantization, a ``Maslov quantization'' of, for example, Lawvere metric spaces.
\end{remark}

\subsection{Initiality of the zero}\label{secinjections}

We would like to extend the sum $\oplus$ from pairs (and finite families) to potentially infinite families, the same way one does for nonnegative numbers: by taking finite partial sums and then their limit.
Taking the limit requires transition maps, namely canonical inclusions of summands into sums, of the kind that coproducts provide for free.
In a rig category, it turns out, such inclusions are available exactly when $O$ is initial, and in that case they are by definition unique.

\begin{proposition}\label{pointinginitial}
	For a rig category $\cR$, there is a morphism $O\to I$ if and only if $O$ is initial.
\end{proposition}

\begin{example}
	Ordering $\N$ by ``$m\preceq n$ iff $n-m$ is nonnegative \emph{and even}'' gives an ordered rig with a morphism $0\to 2$ and none $0\to 1$.
\end{example}

\begin{proof}
	One direction is immediate.
	For the other, let $p: O\to I$.
	For every object $A$, the composite
	\begin{equation*}
		O \;\cong\; O\otimes A \;\xrightarrow{\ p\otimes 1_A\ }\; I\otimes A \;\cong\; A
	\end{equation*}
	(an inverse absorber, then a unitor) gives existence of a morphism $O\to A$.
	For uniqueness, observe that the absorbers exhibit the functors $O\otimes-$ and $-\otimes O$ as naturally isomorphic to the functors constant at $O$.
	Hence, for any two morphisms $s,t: O\to A$, both $1_O\otimes s$ and $1_O\otimes t$ correspond to $\id_O$ under this isomorphism, so $1_O\otimes s=1_O\otimes t$; and $p\otimes 1_O$ corresponds to $\id_O$ as well, so it is invertible.
	By bifunctoriality of $\otimes$,
	\begin{equation*}
		(1_I\otimes s)\circ(p\otimes 1_O)
		\;=\; (p\otimes 1_A)\circ(1_O\otimes s)
		\;=\; (p\otimes 1_A)\circ(1_O\otimes t)
		\;=\; (1_I\otimes t)\circ(p\otimes 1_O) .
	\end{equation*}
	Cancelling the isomorphism $p\otimes 1_O$ gives $1_I\otimes s=1_I\otimes t$, and the naturality of the unitor $I\otimes-\cong\mathrm{id}$ gives $s=t$.
\end{proof}

For a bare monoidal category $(\cR,\oplus,O)$, a \emph{natural} family of injections $A\to A\oplus B$ compatible with the unitors already forces $O$ to be initial \cite[Theorem~3.5]{gerhold}; \cref{pointinginitial} says that over a rig category the absorbers reduce this to a single morphism $O\to I$, with no family and no naturality assumed.

\begin{assumption}[semicocartesianness]\label{oinitial}
	From now on, we assume that $O$ is \emph{initial} in $\cR$; dually to the semicartesian monoidal categories (``unit is terminal'') of e.g.\ categorical probability, we call such rig categories \newterm{semicocartesian}.
	We write $\pt_A: O\to A$ for the unique morphisms, the \newterm{pointings}, and
	\begin{equation*}
		\iota_A \,:\, A \;\cong\; A\oplus O \;\xrightarrow{\ 1\,\oplus\,\pt_B\ }\; A\oplus B,
		\qquad\qquad
		\iota_B \,:\, B \;\cong\; O\oplus B \;\xrightarrow{\ \pt_A\oplus\,1\ }\; A\oplus B
	\end{equation*}
	for the resulting \newterm{injections} of summands into sums.
\end{assumption}

Mind that \emph{we do not claim the injections to be universal} (i.e.~to exhibit $A\oplus B$ as a coproduct), nor to be monomorphisms: the hooked arrows are mere notation.

\begin{remark}[properties of the injections]\label{injectionprops}
	Initiality makes many properties automatic, because any two parallel morphisms out of $O$ agree: the injections reduce to unitors when one summand is $O$; modulo associators, the injection of $A\oplus B$ into $(A\oplus B)\oplus C$ is $1_A\oplus\iota_B$, for $\iota_B: B\to B\oplus C$; the symmetry of $\oplus$ carries $\iota_A: A\to A\oplus B$ to the injection $A\to B\oplus A$; and pointings and injections are natural in every variable (for $f: A\to B$, both $f\circ\pt_A$ and $\pt_B$ are maps out of $O$).
	On this account, several pieces of structure below become property rather than structure (see \cref{offdiagonal}).
\end{remark}

\begin{example}
	In the arithmetic rig category, the injection $a \to a + b$ expresses the inequality $a \le a+b$.
	Numbers, unlike sets, can only grow when we add to them something nonnegative.
	For instance, $1 \le 2$. (But still, $2=1+1\ne 1\sqcup 1 = 1$.)
\end{example}

\begin{remark}[two detection criteria]\label{detectioncriteria}
	Just as a single morphism $O\to I$ detects initiality, a single morphism $I\oplus I\to I$ restricting to the identity along both injections detects that $\oplus$ is a \emph{coproduct}.
\end{remark}

\begin{remark}\label{semicocartesian}
	Semicocartesianness holds in all the named examples above, with the exception of the discrete rigs of \cref{exrigs}, where a nontrivial rig has no morphisms from $O$ to \emph{other} objects:
	\begin{itemize}
	\item in the arithmetic rig category $0\le a$ for every $a$;
	\item in the tropical one $\infty \ge a$;
	\item in distributive monoidal categories $O$ is initial by definition;
	\item in $\Hilb_1$ the zero space is a zero object.
	\end{itemize}
	A non-semicocartesian matrix theory, in order to construct infinite sums, will need different techniques. We leave it to future work.
\end{remark}

\subsection{Infinitary sums}\label{secinfsums}

Let's now use the inclusion maps defined above to construct infinite sums. 

\begin{notation}
	For a finite family $(A_i)_{i\in F}$ of objects of $\cR$ we write $\bigoplus_{i\in F} A_i$ for its \emph{unbiased} sum, defined up to canonical coherence isomorphism (empty sum $O$, singleton sum $A_i$). (See \cite[Chapter~3]{leinster-operads} for unbiased monoidal structures in detail.)
\end{notation}

Throughout, fix an infinite cardinal $\kappa$.

\begin{definition}\label{defsummable}
	A rig category $\cR$ (with $O$ initial, \cref{oinitial}) is \newterm{$\kappa$-summable} if it has colimits of filtered diagrams of size at most $\kappa$, and both functors $\oplus$ and $\otimes$ preserve such colimits in each variable.
\end{definition}

\begin{construction}\label{constrinfsum}
	Let $\cR$ be $\kappa$-summable, let $S$ be a set with $|S|\le\kappa$, and let $(A_i)_{i\in S}$ be a family of objects of $\cR$.
	Let $\Pfin(S)$ denote the poset of finite subsets $F\subseteq S$, ordered by inclusion; it is directed, and of cardinality at most $\kappa$.
	We have a filtered diagram
	\begin{equation*}
		\Pfin(S) \longrightarrow \cR, 
		\qquad
		F \longmapsto \bigoplus_{i\in F} A_i ,
	\end{equation*}
	where for $F\subseteq F'$ the transition map is the injection
	\begin{equation*}
		\bigoplus_{i\in F} A_i 
		\;\cong\; \Big(\bigoplus_{i\in F} A_i\Big) \oplus O
		\;\xrightarrow{\ \id\,\oplus\,\pt\ }\; \Big(\bigoplus_{i\in F} A_i\Big) \oplus \Big(\bigoplus_{i\in F'\setminus F} A_i\Big)
		\;\cong\; \bigoplus_{i\in F'} A_i ,
	\end{equation*}
	with $\pt$ the pointing of $\bigoplus_{i\in F'\setminus F} A_i$.
	Functoriality (i.e.~that the transition maps compose correctly) is proved in the appendix (\cref{transitionfunctor}).
	We call the colimit of this diagram the \newterm{infinitary sum} of the family, and we denote it by
	\begin{equation*}
		\bigoplus_{i\in S} A_i \;\colonequals\; \colim_{F\in\Pfin(S)} \; \bigoplus_{i\in F} A_i .
	\end{equation*}
	For finite $S$ the poset $\Pfin(S)$ has a top element, so this is consistent with the finite (unbiased) sums.
\end{construction}

\begin{example}[nonnegative numbers]\label{exsumsreals}
	In the arithmetic rig category $([0,\infty],\le,+,\cdot\,)$, directed colimits are suprema, so
	\begin{equation*}
		\sum_{x\in S} a_x \;=\; \sup_{F\subseteq S \text{ finite}} \; \sum_{x\in F} a_x ,
	\end{equation*}
	which is the usual definition of an infinite sum of nonnegative numbers (and the reason why such sums are unconditional, i.e.\ do not depend on the order of the addenda).
	Similarly, in the tropical rig category, directed colimits are infima, and the formula above (with $\min$ in place of $+$) gives 
	\begin{equation*}
	\bigoplus_{x\in S} a_x \;=\; \inf_{F\subseteq S \text{ finite}} \; \min_{x\in F} a_x  = \inf_{x\in S} a_x .
	\end{equation*}
\end{example}

\begin{example}[Banach and Hilbert spaces]\label{exsumshilb}
	In $\Hilb_1$, the transition maps of the diagram above are isometries, and the colimit is the closure of the union of the finite direct sums.
	We recover the usual Hilbert direct sum $\bigoplus_{i\in S}^{\ell^2} A_i$.
	More generally, $\Hilb_1$ has all filtered colimits, and both $\oplus$ and $\otimes$ preserve them, so it is $\kappa$-summable for every $\kappa$ in the full sense of \cref{defsummable} \cite[Propositions~3.1--3.2]{nikolic}.
	For the additive part, concretely, the squared norm of the class of $(k,v)$ in $\colim_i\,(K\oplus H_i)$ is 
	\begin{equation*}
	\lVert k\rVert^{2}+\inf_{i\to j}\,\lVert H(i\to j)\,v\rVert^{2},
	\end{equation*}
	and completing gives $K\oplus\colim_i H_i$.
	(Compare with unconditional summability in Banach spaces, where a sum $\sum_{i\in S} v_i$ is defined as the limit of the {net} of finite partial sums \cite{albiackalton}.)
\end{example}

\begin{example}[graphs]\label{exgraphcolimit}
	Filtered colimits in the category $\cat{G}$ of \cref{exgraphrig} are formed on vertices, with edges witnessed at some stage. Since any two vertices occur at a common stage, both operations preserve these colimits separately. Thus $\cat{G}$ is $\kappa$-summable for every (small) $\kappa$, with joins as sums. The same can be said for the category $\cat{MG}$ of \cref{exmultirig}.
\end{example}

\begin{example}\label{frduality}
	In categorical probability one constructs infinite tensor products $\bigotimes_{i\in S} X_i$ in a semicartesian symmetric monoidal category as the {limit}, over the directed poset $\Pfin(S)^\op$, of the finite tensor products, with transition maps $\bigotimes_{F'} \to \bigotimes_{F}$ given by {discarding} the extra factors (using the maps $X\to I$ into the terminal unit) \cite{fritzrischel}.
	Our \cref{constrinfsum} is formally dual.
\end{example}

\begin{remark}[algebraic infinitary sums]\label{completeremark}
	One can also take the infinitary sums as \emph{primitive algebraic structure}, with no universal property at all, meaning functors $\bigoplus_{i\in S}: \cR^S\to\cR$ together with unitality, relabeling, and partition (Fubini) isomorphisms, suitably coherent.
	The decategorified version is classical in the semiring literature.
	Our \cref{defsummable} is a cardinal-bounded form of the \emph{continuous} semirings.
	The purely algebraic notion corresponds to the strictly larger class of \emph{complete semirings}, with the \emph{finitary} complete semirings in between (``every sum is the supremum of its finite partial sums'').
	(Mind that finitariness ties the given sums to their finite subsums, but supplies neither arbitrary directed suprema nor their preservation, so even finitary complete semirings need not be continuous; see \cite{karner,goldstern} and the references therein.)
	One level up, partial variants of the algebraic notion appear in the partially additive categories and unique decomposition categories of \cite{arbibmanes,haghverdi}.
	Whether there are interesting non-thin \emph{complete but not continuous} rig categories, where the required coherence becomes a genuine constraint and does not come from a filtered colimit, we do not know, and we leave to future work.
\end{remark}

Let's now state some basic lemmas about infinite sums in our setting. (These might seem obvious, but in this setting all need to be proven.)
The first one says that zero summands never matter: a sum only sees its \emph{support}.

\begin{lemma}[support]\label{collapse}
	Let $(A_i)_{i\in S}$ be a family with $A_i = O$ for all $i\notin S_0$, for some subset $S_0\subseteq S$.
	Then the canonical comparison map $\bigoplus_{i\in S_0} A_i \to \bigoplus_{i\in S} A_i$, induced by the inclusion $\Pfin(S_0)\subseteq\Pfin(S)$, is an isomorphism.
	In particular, if $A_i=O$ for all $i$ outside a finite subset $F_0$, then $\bigoplus_{i\in S} A_i\cong\bigoplus_{i\in F_0}A_i$.
\end{lemma}

\begin{proof}
	Write $D:\Pfin(S)\to\cR$ for the defining diagram of $\bigoplus_S A_i$, and $D_0:\Pfin(S_0)\to\cR$ for that of $\bigoplus_{S_0} A_i$.
	The finite collapse isomorphisms $\bigoplus_{i\in F} A_i\cong\bigoplus_{i\in F\cap S_0} A_i$ (coherence, using $A_i=O$ outside $S_0$, together with initiality, so that parallel morphisms out of null objects agree) assemble into a natural isomorphism $D\cong D_0\circ r$, where $r:\Pfin(S)\to\Pfin(S_0)$ is given by $F\mapsto F\cap S_0$.
	Now $r$ is a right adjoint.
	For $F_0\in\Pfin(S_0)$ we have $F_0\subseteq F$ if and only if $F_0\subseteq F\cap S_0$, so the inclusion $\Pfin(S_0)\into\Pfin(S)$ is left adjoint to $r$.
	Right adjoints are final, so $\colim D \cong \colim (D_0\circ r)\cong\colim D_0$; one checks that this composite is inverse to the stated comparison map, which is therefore an isomorphism.
\end{proof}

The second one says that infinitary sums are associative, or \emph{unconditional}, in the strongest sense: they can be computed in blocks, along any partition of the index set.

\begin{lemma}[generalized associativity]\label{fubini}
	Let $S=\bigsqcup_{t\in T} S_t$ be a decomposition of a set $S$ of cardinality at most $\kappa$ into pairwise disjoint, possibly empty subsets, indexed by a set $T$ of cardinality at most $\kappa$.
	Then there is a canonical isomorphism
	\begin{equation*}
		\bigoplus_{t\in T} \; \bigoplus_{s\in S_t} A_s \;\cong\; \bigoplus_{s\in S} A_s ,
	\end{equation*}
	compatible with further refinements of the decomposition.
	In particular (Fubini), for a family indexed by a product, 
	\begin{equation*}
		\bigoplus_{(y,z)\in Y\times Z} A_{y,z} \;\cong\; \bigoplus_{y\in Y}\bigoplus_{z\in Z} A_{y,z} \;\cong\; \bigoplus_{z\in Z}\bigoplus_{y\in Y} A_{y,z} .
	\end{equation*}
\end{lemma}

\begin{proof}[Proof (sketch; details in \cref{appfubini})]
	First let $T$ be finite.
	Since $\oplus$ preserves filtered colimits in each variable (hence, as $T$ is finite, jointly; the diagonal of a product of filtered categories is final), we get
	\begin{equation*}
		\bigoplus_{t\in T}\;\colim_{F_t\in\Pfin(S_t)}\;\bigoplus_{s\in F_t} A_s
		\;\cong\;
		\colim_{(F_t)_t \,\in\, \prod_t \Pfin(S_t)}\;\bigoplus_{t\in T}\bigoplus_{s\in F_t} A_s .
	\end{equation*}
	The sets of the form $\bigsqcup_t F_t$, with each $F_t\subseteq S_t$ finite, are exactly the finite subsets of $S$, and finite associativity (coherence) identifies the diagram on the right with the defining diagram of $\bigoplus_{s\in S} A_s$ up to canonical isomorphism; the comparison respects the transition maps by the uniqueness principle of \cref{apptransitions}.
	For general $T$, write the outer sum as a colimit over $\Pfin(T)$ and apply the finite case to each $T_0\in\Pfin(T)$: the resulting double colimit is a colimit over pairs $(T_0, (F_t)_{t\in T_0})$, and the assignment $(T_0,(F_t))\mapsto \bigsqcup_{t\in T_0} F_t$ is final onto $\Pfin(S)$.
\end{proof}

Finally, an infinitary distributivity law.

\begin{lemma}[infinitary distributivity]\label{infdistr}
	For every object $A$ and family $(B_i)_{i\in S}$ with $|S|\le\kappa$, there are canonical isomorphisms
	\begin{equation*}
		A\otimes \bigoplus_{i\in S} B_i \;\cong\; \bigoplus_{i\in S}\, (A\otimes B_i),
		\qquad
		\Big(\bigoplus_{i\in S} B_i\Big)\otimes A \;\cong\; \bigoplus_{i\in S}\, (B_i\otimes A).
	\end{equation*}
\end{lemma}

\begin{proof}
	Since $A\otimes-$ preserves filtered colimits,
	$A\otimes\bigoplus_S B_i \cong \colim_F \big(A\otimes\bigoplus_F B_i\big) \cong \colim_F \bigoplus_F (A\otimes B_i) \cong \bigoplus_S (A\otimes B_i)$,
	using finite distributivity in the middle step; absorption ($A\otimes O\cong O$) guarantees that the transition maps match.
	Symmetrically on the other side.
\end{proof}

\begin{remark}\label{sumpreserves}
	By the same argument, the infinitary sum $\bigoplus_S : \cR^S\to\cR$, being a filtered colimit of finite sums, again preserves filtered colimits in each variable.
	It also preserves filtered colimits of \emph{families}, with all summands moving at once: write the sum as a colimit over finite subsets (\cref{constrinfsum}) and interchange the two colimits; at each finite stage, preservation holds one variable at a time, and jointly because the diagonal of a finite product of filtered categories is final (cf.\ Step 1 of \cref{appfubini}).
\end{remark}

Before leaving this section, let us fix some terminology, and record one more property of the isomorphisms constructed above, to be used repeatedly, namely their naturality.
We call an isomorphism \newterm{canonical} if it is a composite of structure isomorphisms of $\cR$ (associators, unitors, symmetries of $\oplus$, distributors, absorbers) and of instances of the isomorphisms of \cref{collapse,fubini,infdistr}, possibly applied inside $\bigoplus_S$ and $\otimes$.

\begin{lemma}[naturality of canonical isomorphisms]\label{cannat}
	Let $u: V\to V'$ be a canonical isomorphism, where $V$ and $V'$ are built from a family of entries by sums and products as above.
	Let morphisms of $\cR$ from these entries to new ones be given, and suppose that the new entries still satisfy the support conditions under which the constituents of $u$ are defined (for \cref{collapse}, this means that the entries outside the designated support remain $O$).
	Then $u$ is defined at the new entries, and the square
	\begin{equation*}
	\begin{tikzcd}[column sep=large]
		V \ar{r}{u} \ar{d}[swap]{\mathrm{induced}} & V' \ar{d}{\mathrm{induced}} \\
		V_{\mathrm{new}} \ar{r}{u} & V'_{\mathrm{new}}
	\end{tikzcd}
	\end{equation*}
	commutes, where the vertical morphisms are the ones induced entrywise.
\end{lemma}

\begin{proof}[Proof (sketch)]
	Each generator is natural.
	The structure isomorphisms of $\cR$ are natural by definition, and the isomorphisms of \cref{collapse,fubini,infdistr} because they are colimits of stage-wise comparison maps whose naturality is an instance of the uniqueness principle (\cref{apptransitions}).
	For the support isomorphism the hypothesis enters. The stage-wise finite collapses are defined on both sides precisely because the entries outside the support stay null, and the comparison squares commute because the only morphism $O\to O$ is the identity.
	Naturality is preserved by composition and by applying $\bigoplus_S$ and $\otimes$.
\end{proof}

\section{\texorpdfstring{$\cR$}{R}-matrices}\label{matrices}

Let's now study the {matrices} with entries in a rig category, generalizing spans of sets and the ordinary (nonnegative) matrices of linear algebra.

Throughout this section, fix an infinite cardinal $\kappa$ and a $\kappa$-summable rig category $\cR$ (\cref{defsummable}).
The reader interested only in finite matrices can take all sets below to be finite, and drop every summability assumption.
Plain rig structure suffices for the matrix calculus, and semicocartesianness itself is needed only where the summand injections enter (\cref{finitedouble} constructs the finite double category over an arbitrary tight base). The path matrices of \cref{secgraphs}, however, will still sum over $\N$.

\subsection{Main constructions}

\begin{definition}\label{defmat}
	The bicategory $\RMat$ is defined as follows.
	\begin{itemize}
		\item Objects are sets of cardinality at most $\kappa$.
		\item A morphism $M: X\profunto Y$ is an \newterm{$\cR$-matrix}, i.e.~a function
		\begin{equation*}
		\begin{tikzcd}[row sep=0]
			X\times Y \ar{r} & \Obj(\cR) \\
			\color{dgray} (x,y) \ar[maps to,dgray]{r} & \color{dgray} M(x,y) .
		\end{tikzcd}
		\end{equation*}
		\item A 2-cell $\alpha: M\Rightarrow N$ between matrices $X\profunto Y$ is a family of morphisms $\alpha_{x,y}: M(x,y)\to N(x,y)$ of $\cR$, with componentwise (vertical) composition.
		\item The identity morphism of $X$ is the \newterm{Kronecker matrix} $\delta_X: X\profunto X$,
		\begin{equation*}
			\delta_X(x,y) \;=\;
			\begin{cases}
				\;I & x=y \\
				\;O & x\neq y .
			\end{cases}
		\end{equation*}
		\item The composite of $M:X\profunto Y$ and $N:Y\profunto Z$ is given by \newterm{matrix multiplication},
		\begin{equation*}
			(N\circ M)(x,z) \;\colonequals\; \bigoplus_{y\in Y} \; M(x,y)\otimes N(y,z) ,
		\end{equation*}
		and similarly for the horizontal composition of 2-cells, $(\beta\circ\alpha)_{x,z} = \bigoplus_y \alpha_{x,y}\otimes\beta_{y,z}$.
		Note the diagrammatic order inside the tensor.
	\end{itemize}
\end{definition}

\begin{example}\label{exmatinstances}
	Here are some instances of the construction.
	\begin{enumerate}
		\item Over the Boolean rig $(\{0,1\},\vee,\wedge)$, with its usual order $0\le 1$: matrices are relations, and composition is relational composition. 
		\item Over the arithmetic rig category: it is the usual matrix multiplication $(N\circ M)(x,z)=\sum_y M(x,y)\cdot N(y,z)$. (For stochastic matrices, this is the Chapman--Kolmogorov formula.)
		\item Over $(\Set,\sqcup,\times)$: a matrix $X\profunto Y$ is a span of sets (equivalently, a profunctor between discrete categories), and composition is span composition.
		\item Over the tropical rig category: composition is min-plus matrix multiplication, $(N\circ M)(x,z)=\inf_y \big(M(x,y)+N(y,z)\big)$, as used in shortest-path algorithms \cite{lehmann,gondranminoux}.
		\item Over $(\Vect,\oplus,\otimes)$, with finite-dimensional complex entries and finite $X$, $Y$: we recover the \emph{2-vector spaces} of Kapranov and Voevodsky \cite{kapranovvoevodsky}. (Thanks to Simon Willerton for pointing this out.)
	\end{enumerate}
\end{example}

\begin{proposition}\label{matbicat}
	$\RMat$ is a bicategory, with associators and unitors induced by those of $\cR$.
\end{proposition}

\begin{proof}
	For $M:X\profunto Y$, $N:Y\profunto Z$, $P:Z\profunto W$, the associator is the composite of canonical isomorphisms
	\begin{align*}
		\big(P\circ (N\circ M)\big)(x,w)
		&= \bigoplus_{z}\Big(\bigoplus_{y} M(x,y)\otimes N(y,z)\Big)\otimes P(z,w) \\
		&\cong \bigoplus_{z}\bigoplus_{y} \big(M(x,y)\otimes N(y,z)\big)\otimes P(z,w)
		 \cong \bigoplus_{(y,z)} M(x,y)\otimes \big(N(y,z)\otimes P(z,w)\big) \\
		&\cong \bigoplus_{y} M(x,y)\otimes\Big(\bigoplus_{z} N(y,z)\otimes P(z,w)\Big)
		= \big((P\circ N)\circ M\big)(x,w),
	\end{align*}
	using infinitary distributivity (\cref{infdistr}), Fubini (\cref{fubini}), and the associator of $\otimes$.
	The unitors use absorption and the support lemma (\cref{collapse}).
	For instance,
	\begin{equation*}
		(M\circ \delta_X)(x,z) = \bigoplus_{y\in X} \delta_X(x,y)\otimes M(y,z) \;\cong\; I\otimes M(x,z) \;\cong\; M(x,z),
	\end{equation*}
	since all the summands with $y\neq x$ are absorbed to $O$.
	These two-cells are natural in $M$, $N$, $P$ by \cref{cannat}.
	The pentagon and triangle equations are proved in the appendix (\cref{matcoherence}), by restricting to finite windows of the index sets, where they reduce to the corresponding identities for finite matrices \cite[8.4.12]{johnsonyau}.
	Finally, the interchange law for 2-cells follows from the functoriality of $\bigoplus$ and $\otimes$.
\end{proof}

The hom-categories of this bicategory moreover carry an additive structure, with respect to which composition is bilinear. (Cf. how, in linear algebra, matrices of fixed dimensions form a vector space, and matrix multiplication is bilinear.)

\begin{definition}
	Given a $\kappa$-summable rig category $\cR$, define sums of parallel matrices entrywise by
	\begin{equation*}
		\left(\bigoplus_{i\in S} M_i\right)(x,y) \colonequals \bigoplus_{i\in S} M_i(x,y) .
	\end{equation*}
\end{definition}

This way, the composition of matrices is $\oplus$-bilinear:

\begin{lemma}\label{matsumbilinear}
	There are canonical isomorphisms
	\begin{equation*}
		\Big(\bigoplus_{i} N_i\Big)\circ M \;\cong\; \bigoplus_{i}\,\big(N_i\circ M\big),
		\qquad
		M'\circ\Big(\bigoplus_{i} N_i\Big) \;\cong\; \bigoplus_{i}\,\big(M'\circ N_i\big),
	\end{equation*}
	natural in each variable.
\end{lemma}

\begin{proof}
	Entrywise, this is infinitary distributivity and Fubini (\cref{infdistr,fubini}); naturality is \cref{cannat}.
\end{proof}

\subsection{Matrices as graphs}\label{secgraphs}

A matrix $M: X\profunto X$ can be interpreted as the adjacency matrix of an ``$\cR$-weighted'' or ``$\cR$-enriched'' graph. These graphs have powers, traces, closures, modules, and homomorphisms, and this simple calculus, in our setting, includes known concepts in graph theory such as reachability, shortest paths, resolvents, and (super)harmonic functions.

Let's start by giving a calculus of \emph{walks}.\footnote{In graph theory, a \emph{walk} is a path which may intersect itself. In category theory, one calls that simply a \emph{path}.}
By \cref{matbicat,matcoherence}, the powers $M^{\circ n}$ are well defined up to coherent canonical isomorphism, and an easy induction gives the \emph{walk formula}
\begin{equation*}
	M^{\circ n}(x,y) \;\cong\; \bigoplus_{x=x_0,\,x_1,\,\dots,\,x_n=y}\ M(x_0,x_1)\otimes\dots\otimes M(x_{n-1},x_n) ,
\end{equation*}
the sum over all walks of length $n$ from $x$ to $y$ in the graph $M$ (with $M^{\circ 0}=\delta_X$).

\begin{example}[automata]\label{exchannel}
	A $\cat{G}$-graph (over the category of \cref{exgraphrig}) is a directed multigraph in which the parallel arrows $x\to y$ are themselves the vertices of an undirected graph $M(x,y)$ (a category theorist might call it a ``locally dagger, locally thin 2-graph'').

	Think of our multigraph as a finite automaton, with the outer vertices as its \emph{states}. Each allowed step from $x$ to $y$ uses a finite channel, with one arrow $x\xrightarrow{a}y$ per input symbol $a$.
	In its \emph{distinguishability graph} $M(x,y)$ two symbols are adjacent if and only if they have no possible output in common. Put $M(x,y)=O$ for forbidden steps.

	The sender encodes \emph{one message} by a labelled walk. The receiver sees the states and the channel outputs.
	For independent channel uses, $B_n=M^{\circ n}(s,s)$ is the distinguishability graph of $n$-step returns to $s$: the join separates different state sequences, while the disjunctive product separates two labellings of the same sequence if and only if they are distinguishable at some step.
	The largest zero-error code has size $\omega(B_n)$, the clique number.

	For instance, a lamp can flash white for two ticks, or red ($R$), blue ($B$) or purple ($P$) for one tick.
	The receiver sees purple as either red or blue, and all other colors correctly. So the graph $G$ of short flashes has just one edge, $R\sim B$. With states $s$ (ready) and $t$ (halfway through a white flash),
	\begin{equation*}
		M=\begin{pmatrix} G&I\\ I&O \end{pmatrix}, \qquad
		B_2\cong \underbrace{G\otimes G}_{\text{two short flashes}} \;\oplus\; \underbrace{I\otimes I}_{\text{one long flash}} .
	\end{equation*}
	The second flash distinguishes $PR$ from $PB$, but $PR$ and $RR$ can both look like $RR$.
	There are $3^2+1=10$ two-step returns but only five possible observations: $RR,RB,BR,BB$ and one white flash. Each can be produced with certainty, so $\omega(B_2)=5$.
\end{example}

\begin{definition}\label{deftrace}
	The \newterm{trace} or \emph{object of loops} of $M: X\profunto X$ is the object $\mathrm{tr}(M) \colonequals \bigoplus_{x\in X} M(x,x)$.
\end{definition}

So $\mathrm{tr}(M^{\circ n})$ is the object of \emph{n-step loops}, i.e.\ \emph{closed walks} of length $n$.

\begin{proposition}\label{tracecyclic}
	If $\cR$ is braided, the trace is cyclic: $\mathrm{tr}(N\circ M)\cong\mathrm{tr}(M\circ N)$ canonically, for $M: X\profunto Y$ and $N: Y\profunto X$.
\end{proposition}

\begin{proof}
	Both sides are $\bigoplus_{x,y} M(x,y)\otimes N(y,x)$ up to Fubini and one braiding per entry.
	(Mind that the two rotations compose to the double braiding, not to the identity, unless the braiding is a symmetry.)
\end{proof}

\begin{example}
	Over the arithmetic rig category, $\mathrm{tr}(M^{\circ n})$ counts the total weight of $n$-step closed walks.
	Over the tropical rig category, it gives the infimum weight of an $n$-step closed walk.
\end{example}

We can also add together all the paths of every length:

\begin{definition}\label{defpathmatrix}
	The \newterm{path matrix} (or \newterm{Kleene star}) of $M: X\profunto X$ is
	\begin{equation*}
		M^{*} \;\colonequals\; \bigoplus_{n\in\N}\ M^{\circ n} \,:\, X\profunto X ,
	\end{equation*}
	the matrix of sums over \emph{all} walks.
\end{definition}

\begin{example}\label{expathmatrix}
	The path matrix specializes to several classical constructions:
	\begin{enumerate}
		\item over $(\Set,\sqcup,\times)$: the matrix of \emph{paths}, i.e.~the free category on a graph;
		\item over the Boolean rig: reachability, the reflexive-transitive closure of a relation;
		\item over the tropical rig category: \emph{shortest-path distances},
		\begin{equation*}
		M^{*}(x,y) \;=\; \inf_{n\in\N}\ \inf_{\substack{\text{walks of length } n \\ x\to y}} \sum \text{weights} ,
		\end{equation*}
		as computed, for finite graphs, by the Floyd--Warshall algorithm; this is the Kleene star of the algebraic path problem \cite{lehmann};
		\item over the arithmetic rig category: the \emph{walk-generating function}, i.e.~the \emph{Neumann series} $\sum_n M^n$, computed entrywise in $[0,\infty]$.
		For a finite matrix with finite entries and spectral radius less than one, and likewise for an operator of norm less than one on a Banach space, the series converges and equals the operator inverse $(1-M)^{-1}$ of resolvent theory \cite{yosida} (in general only the formal identity of \cref{kleeneidentity} remains, which needs no analytic assumptions).
		\item specializing the case above to Markov chain theory, $M^*$ is the \emph{potential kernel} \cite{revuz}; for $M$ (sub)stochastic it is also called the \emph{Green function} of the Markov chain \cite{woess}.
		\item over $\Hilb_1$, with the $\ell^2$-sums of \cref{exsumshilb}: for $X=1$ and $M=H$ a single Hilbert space, $M^{*}=\bigoplus_n H^{\otimes n}$ is the full \emph{Fock space} of $H$. In general, for finite $X$, the matrix $M$ is a \emph{graph correspondence} over the algebra $\C^{X}$, and $M^{*}$ is its \emph{Fock correspondence} \cite{pimsner,raeburn}.
	\end{enumerate}
\end{example}

Mind that the star, unlike a closure operator, need not be idempotent.
Over the arithmetic rig category, $(0)^{*}=(1)$ and $(1)^{*}=(\infty)$.

\begin{proposition}[fixed-point identity]\label{kleeneidentity}
	For every matrix $M: X\profunto X$, there are canonical isomorphisms
	\begin{equation*}
		M^{*} \;\cong\; \delta_X \,\oplus\, \big(M^{*}\circ M\big) \;\cong\; \delta_X\,\oplus\,\big(M\circ M^{*}\big) .
	\end{equation*}
\end{proposition}

\begin{proof}
	Split the index set as $\N=\{0\}\sqcup(\N+1)$ and apply generalized associativity and \cref{matsumbilinear}; the reindexing $n\mapsto n+1$ is injective, so only inclusion-type maps are involved.
\end{proof}

\begin{example}\label{exfixedpoint}
	The fixed-point identity is a classical equation in several different fields:
	\begin{enumerate}
		\item over $(\Set,\sqcup,\times)$ it is the recursive definition of paths, a path being either empty or an edge followed by a path; for $X=1$ and $M=A$ a single set it reads $A^{*}\cong 1\sqcup(A\times A^{*})$, the recursion defining the type of \emph{lists} over $A$;
		\item over the Boolean rig it unfolds reachability, $x$ reaching $z$ precisely if $x=z$ or some edge out of $x$ starts a walk to $z$;
		\item over the arithmetic rig category it reads $G(x,z)=\delta(x,z)+\sum_y M(x,y)\,G(y,z)$, the \emph{first-step analysis} of Markov chain theory \cite{kemenysnell}; the other bracketing decomposes the walks at their last step instead;
		\item over the tropical rig category it is the \emph{Bellman equation} of shortest paths,
		\begin{equation*}
			M^{*}(x,z) \;=\; \min\Big(\,\delta_X(x,z),\ \inf_{y}\,\big(M(x,y)+M^{*}(y,z)\big)\Big),
		\end{equation*}
		whose iteration is the relaxation step of shortest-path algorithms \cite{bellman}.
	\end{enumerate}
\end{example}

\begin{remark}[the star is not always the free category]\label{starnotfree}
	Over $(\Set,\sqcup,\times)$, the path matrix is the classical free category on the graph $M$, and over every base where $\oplus$ is a coproduct, concatenation of walks makes $M^{*}$ a monad in the sense of \cref{rcats}, the free $\cR$-category on $M$.
	Mind that over a general rig category this fails.
	Assembling the concatenations $M^{\circ m}\circ M^{\circ n}\cong M^{\circ(m+n)}$ into a single map $M^{*}\circ M^{*}\to M^{*}$ means reindexing along the addition $\N\times\N\to\N$, which forgets where a walk was cut, and such forgetting requires the fold maps $A\oplus A\to A$ that a non-coproduct $\oplus$ lacks (\cref{whynotcomponentwise}).
	(A detailed study of these objects is deferred to future work.)
\end{remark}

Weighted graphs can have morphisms, and a convenient choice of them is modeled on the \emph{pushforward} of a measure along a function.
Recall that for $f: X\to Y$, the pushforward of a measure $m$ on $X$ is the measure $f_*m$ on $Y$ given by $(f_*m)(y') = m\big(f^{-1}(y')\big)$, aggregating each fiber into a single mass.
The same recipe makes sense for a formal sum, i.e.~a vector $v$ with entries in $\cR$; the pushforward $f_*v$ is the vector with entries 
\begin{equation*}
	(f_*v)(y') = \bigoplus_{y\in f^{-1}(y')} v(y) .
\end{equation*}
A homomorphism of graphs compares each row of $M$, pushed forward along $f$, with the corresponding row of $N$.

\begin{definition}\label{defgraphhom}
	A \newterm{homomorphism of $\cR$-graphs} $(f,\varphi): M\to N$, for $M: X\profunto X$ and $N: Y\profunto Y$, is a function $f: X\to Y$ together with a family of morphisms
	\begin{equation*}
		\varphi_{x,y'} \,:\, \bigoplus_{y\in f^{-1}(y')} M(x,y) \longrightarrow N(fx,\, y'),
		\qquad x\in X,\ y'\in Y .
	\end{equation*}
\end{definition}

An interpretation of this choice of morphism is ``the connections can be aggregated, but cannot disappear.'' If the sum is a coproduct, this recovers the usual (enriched) graph homomorphisms:

\begin{example}\label{exgraphhom}
	Over the Boolean rig, a homomorphism exists if and only if every edge of $M$ is sent to an edge of $N$.
	These are the classical homomorphisms of directed graphs.
\end{example}

\begin{example}\label{exshort}
	Over the tropical rig category the condition is $N(fx,y')\le\inf_{y\in f^{-1}(y')}M(x,y)$.
	Quotient graphs can only shorten distances, just like contractions of metric spaces: things can only become more connected, not less.
\end{example}

For the arithmetic rig category, this recovers the notion of morphism, or \emph{lumping}, or \emph{bisimulation}, of Markov chains:

\begin{example}\label{exmarkovmorphism}
	A \emph{morphism of Markov chains}, in the finite case, between stochastic matrices $k:X\to X$ and $h:Y\to Y$, is a commutative square as follows,
	\begin{equation*}
		\begin{tikzcd}[column sep=large]
			X \ar[r, profunctor, "k"] \ar[d, functor, "f"'] & X \ar[d, functor, "f"] \\
			Y \ar[r, profunctor, "h"'] & Y
		\end{tikzcd}
	\end{equation*}
	where by ``commutative'' we mean one of these two equivalent conditions:
	\begin{itemize}
		\item for every $x\in X$ and $y\in Y$, 
		\begin{equation*}
			k\big(f^{-1}(y)|x\big) = \sum_{x'\in f^{-1}(y)} k(x'|x) = h\big(y|f(x)\big)
		\end{equation*}
		where the first equality is by additivity of measures (the pushforward of the measure $k(-|x)$ along $f$ is precisely the measure $h\big(-|f(x)\big)$);
		\item the diagram commutes in the category of stochastic matrices, if we replace $f$ by its ``companion'' matrix $f_!=\delta_f$, with entries $f_!(y|x)=\delta_{y,f(x)}$.
	\end{itemize}
	If $f$ is the quotient map of a partition of $X$, this equality condition is the \emph{strong lumpability} of Kemeny and Snell \cite{kemenysnell}. In computer science it is known as (functional) \emph{probabilistic bisimulation} \cite{larsenskou}.
	Note that the inputs are never aggregated, only the \emph{target} states are summed over fibers, while the source state enters through its value $f(x)$.
	
	Now, on the nose, our definition of graph homomorphism can be seen as a lax version of this commutativity condition. However, for normalized kernels, \emph{the inequality is in fact an equality}. Indeed, summing the componentwise inequalities $\sum_{x'\in f^{-1}(w)}k(x'|x)\le h\big(w|f(x)\big)$ over all $w$ gives $1\le 1$, so no single inequality can be strict.
\end{example}

Let's now turn from matrices to \emph{vectors}, i.e.\ morphism to or from the multiplicative unit $I$.
In linear algebra, matrices \emph{act} on vectors.
From the graph-theoretical perspective, we can view a column vector $V$ as a 1-cell $I\to X$, and a row vector $Q$ as a 1-cell $X\to I$, with the graphical interpretation of being (weighted) arrows ``into'' or ``out of'' a set $X$, respectively:
\begin{center}
\begin{tikzpicture}[font=\scriptsize]
	\node (s) at (-2,0) {$\bullet$};
	\node (x) at (1.3,0.95) {$x$};
	\node (y) at (1.45,0) {$y$};
	\node (z) at (1.3,-0.95) {$z$};
	\draw[dashed] (1.2,0) ellipse (0.95 and 1.4);
	\node at (1.2,1.65) {$X$};
	\draw[functor] (s) -- (x) node[inner sep=1.5pt, pos=0.62, above=1pt] {$V(x)$};
	\draw[functor] (s) -- (y) node[inner sep=1.5pt, pos=0.75, above=1pt] {$V(y)$};
	\draw[functor] (s) -- (z) node[inner sep=1.5pt, pos=0.62, below=1pt] {$V(z)$};
\end{tikzpicture}
\qquad\qquad
\begin{tikzpicture}[font=\scriptsize]
	\node (x) at (-1.3,0.95) {$x$};
	\node (y) at (-1.45,0) {$y$};
	\node (z) at (-1.3,-0.95) {$z$};
	\node (s) at (2,0) {$\bullet$};
	\draw[dashed] (-1.2,0) ellipse (0.95 and 1.4);
	\node at (-1.2,1.65) {$X$};
	\draw[functor] (x) -- (s) node[inner sep=1.5pt, pos=0.38, above=1pt] {$Q(x)$};
	\draw[functor] (y) -- (s) node[inner sep=1.5pt, pos=0.25, above=1pt] {$Q(y)$};
	\draw[functor] (z) -- (s) node[inner sep=1.5pt, pos=0.38, below=1pt] {$Q(z)$};
\end{tikzpicture}
\end{center}

Now on (say) row vectors, a matrix acts, intuitively, by ``composing these paths'':
\begin{center}
\begin{tikzpicture}[font=\scriptsize]
	\node (x) at (-2.6,0) {$x$};
	\node (y1) at (-0.8,0.7) {$y_1$};
	\node (y2) at (-0.8,-0.7) {$y_2$};
	\draw[dashed] (-1.7,0) ellipse (1.6 and 1.2);
	\node at (-1.7,1.45) {$X$};
	\node (s) at (2.1,0) {$\bullet$};
	\draw[functor] (x) -- (y1) node[inner sep=1.5pt, pos=0.3, above=3pt] {$M(x,y_1)$};
	\draw[functor] (x) -- (y2) node[inner sep=1.5pt, pos=0.3, below=3pt] {$M(x,y_2)$};
	\draw[functor] (y1) -- (s) node[inner sep=1.5pt, pos=0.45, above=1pt] {$Q(y_1)$};
	\draw[functor] (y2) -- (s) node[inner sep=1.5pt, pos=0.45, below=1pt] {$Q(y_2)$};
	\draw[functor, dotted, shorten >=3pt] (x) to[bend right=65] node[inner sep=1.5pt, midway, below=1pt] {$(Q\circ M)(x)$} (s);
\end{tikzpicture}
\end{center}

A \emph{module} is now a vector which is \emph{laxly invariant}, in the sense that we can assign, to the composite arrows of $Q\circ M$, an original arrow of $Q$:
\begin{center}
\begin{tikzpicture}[font=\scriptsize]
	\node (x) at (-2.1,0) {$x$};
	\node (y) at (-0.1,0.95) {$y$};
	\draw[dashed] (-1.1,0.35) ellipse (1.65 and 1.2);
	\node at (-1.1,1.75) {$X$};
	\node (s) at (1.9,0) {$\bullet$};
	\draw[functor] (x) -- (y) node[inner sep=1.5pt, pos=0.4, above=5pt] {$M(x,y)$};
	\draw[functor] (y) -- (s) node[inner sep=1.5pt, midway, above=2pt] {$Q(y)$};
	\draw[functor] (x) -- (s) node[inner sep=1.5pt, midway, below=1pt] {$Q(x)$};
	\node at (-0.1,0.43) {$\Downarrow$};
\end{tikzpicture}
\end{center}

Let's now do this in the $\cR$-world.

\begin{definition}\label{deflaxmodule}
	A \newterm{right module} over a matrix $M: X\profunto X$ is a row vector $Q: X\profunto 1$ together with a 2-cell $Q\circ M\Rightarrow Q$, with no further axioms.

	A \newterm{left module} is defined dually: a column vector $V: 1\profunto X$ with a 2-cell $M\circ V\Rightarrow V$.
\end{definition}

\begin{example}
	Over the tropical rig category, right modules are the functions with $Q(x)\le M(x,y)+Q(y)$ for every edge, the \emph{consistent heuristics} of shortest-path search, estimates that no single edge can contradict (classically one also requires the value $0$ at a specified goal; the module condition is the edgewise part, no goal being singled out).
\end{example}

\begin{example}
	Over the arithmetic rig category, right modules are the \emph{superharmonic functions} of potential theory:
	\begin{equation*}
		\sum_y M(x,y)\,Q(y)\le Q(x) .
	\end{equation*}
	Left modules are instead the \emph{excessive measures}, $\sum_x V(x)\,M(x,y)\le V(y)$.
\end{example}

A notational caution is in order.
Our diagrammatic composition reverses the classical order of arrays, so that, numerically, the action $Q\circ M$ multiplies the matrix by the \emph{column} of the values of $Q$, even though $Q: X\profunto 1$ is categorically a row.

\begin{proposition}\label{hommod}
	Given a homomorphism $(f,\varphi): M\to N$, right modules pull back: if $Q$ is a right module over $N$, then $f^{*}Q\colonequals Q(f-)$ is a right module over $M$.
\end{proposition}

\begin{proof}[Proof (sketch)]
	Group the action sum over the fibers of $f$ (generalized associativity), apply $\varphi\otimes\id$, then the action of $N$:
	\begin{equation*}
		\big(f^{*}Q\circ M\big)(x)
		\;\cong\; \bigoplus_{y'\in Y}\ \Big(\bigoplus_{y\in f^{-1}(y')} M(x,y)\Big)\otimes Q(y')
		\;\longrightarrow\; \bigoplus_{y'\in Y}\ N(fx,y')\otimes Q(y')
		\;\longrightarrow\; Q(fx) . \qedhere
	\end{equation*}
\end{proof}

\begin{example}\label{exheuristic}
	Over the tropical rig category, \cref{hommod} is the \emph{abstraction method} of heuristic search \cite{pearl,holte}.
	The value function of a coarse-grained network, read back along $f$, is a consistent heuristic for the original network.
	Over the arithmetic rig category, it is a form of lumping (cf.\ \cref{exmarkovmorphism}).
\end{example}

\subsection{Squares and chirality}\label{secsquares}

It seems natural to organize matrices into a double category, with sets, {functions} between them, matrices, and suitable squares.
Given functions $f$ and $g$ and matrices $M$ and $N$ fitting in the following diagram,
\begin{equation*}
	\begin{tikzcd}[column sep=large]
		X \ar[r, profunctor, "M"] \ar[d, functor, "f"'] & Y \ar[d, functor, "g"] \\
		X' \ar[r, profunctor, "N"'] & Y'
	\end{tikzcd}
\end{equation*}
a classical choice of square would be a family of morphisms $M(x,y)\to N(fx,gy)$.
Over a general rig category, however, such families do not compose. We explain the failure in \cref{whynotcomponentwise} below.

Inspired by our choice of graph homomorphisms, we instead \emph{sum over fibers}. A square compares the rows of $M$, pushed forward along $g$, with the corresponding rows $N(fx,-)$ of $N$.

\begin{definition}\label{defsquare}
	Let $f:X\to X'$ and $g:Y\to Y'$ be functions, and let $M: X\profunto Y$ and $N: X'\profunto Y'$ be matrices.
	A \newterm{square}
	\begin{equation*}
	\begin{tikzcd}[column sep=large]
		X \ar[r, profunctor, "M"] \ar[d, functor, "f"'] \ar[dr, phantom, "\scriptstyle\varphi"] & Y \ar[d, functor, "g"] \\
		X' \ar[r, profunctor, "N"'] & Y'
	\end{tikzcd}
	\end{equation*}
	is a family of morphisms of $\cR$
	\begin{equation*}
		\varphi_{x,w} \,:\, \bigoplus_{y\in g^{-1}(w)} M(x,y) \longrightarrow N(f x, w),
		\qquad x\in X, \ w\in Y' .
	\end{equation*}
\end{definition}

(Note, as for graph homomorphisms the asymmetry: \emph{fibers} of $g$ but \emph{values} of $f$.)
Equivalently, by the support lemma, a square is a 2-cell $g_!\circ M \Rightarrow N\circ f_!$ in $\RMat$, where for a function $f$ we write $f_!$ for its \newterm{companion matrix}\footnote{See \cref{seccompanions} for why we call it this way.}
\begin{equation*}
	f_!(x,w) \,\colonequals\, \delta(f x, w) ,
\end{equation*}
since $(g_!\circ M)(x,w)\cong \bigoplus_{y\in g^{-1}(w)}M(x,y)$ and $(N\circ f_!)(x,w)\cong N(fx,w)$ (by \cref{collapse} and absorption).
In other words, postcomposition with the companion $g_!$ implements the pushforward row by row.
In particular, the graph homomorphisms of \cref{defgraphhom} are exactly the squares along $(f,f)$ between endo-matrices.

\cref{defsquare} makes a choice: fibers of $g$, values of $f$.
The mirror choice is equally consistent:

\begin{definition}\label{defmirrorsquare}
	With the notation of \cref{defsquare}, a \newterm{mirror square} from $M$ to $N$ along $(f,g)$ is a family of morphisms of $\cR$
	\begin{equation*}
		\psi_{x',y} \,:\, \bigoplus_{x\in f^{-1}(x')} M(x,y) \longrightarrow N(x',\, gy),
		\qquad x'\in X',\ y\in Y .
	\end{equation*}
	That is, fibers of $f$ and values of $g$.
\end{definition}

\begin{example}[exact lumpability]\label{exexactlumping}
	For a stochastic matrix $k$ as in \cref{exmarkovmorphism}, with $f=g$ the quotient map of a partition, a mirror square with equalities into a matrix $l$ on the blocks says that for every state $x'$ and every block $y$,
	\begin{equation*}
		\sum_{x\in g^{-1}(y)} k(x'|x) \;=\; l\big(g x'\,\big|\, y\big) ,
	\end{equation*}
	the mass flowing from a block into a state may depend only on the block of that state.
	This condition is also known classically, namely as \emph{exact lumpability} \cite{buchholz}.
	Note that $l$ is a matrix of \emph{per-state} quantities, and it need not be stochastic; its mass balance is $\sum_{y'}\lvert g^{-1}(y')\rvert\; l(y'|y)=\lvert g^{-1}(y)\rvert$.
	The stochastic kernel on blocks, describing the chain started uniformly within a block, is the rescaling $\widehat k(y'|y)=\tfrac{\lvert g^{-1}(y')\rvert}{\lvert g^{-1}(y)\rvert}\, l(y'|y)$ \cite[Theorem~3]{buchholz}; for blocks of equal sizes the two agree.
	So both chiralities are represented in the Markov chain literature, with outputs aggregated and inputs by value (strong lumpability), or inputs aggregated and outputs by value (exact lumpability).
\end{example}

\begin{remark}\label{twodirections}
	As we saw, there are two possible directions for squares, and the symmetric componentwise definition is not one of them (see also \cref{whynotcomponentwise}).
	Each kind composes with itself, as we will see (\cref{doublecat,mirrordouble}), but squares and mirror squares do not, in general, compose with each other.
	Along injective $f$ and $g$ all fibers are empty or singletons, the empty ones carrying no data, and both kinds reduce to the naive componentwise families.
\end{remark}

Throughout the paper we work with the squares of \cref{defsquare}; every construction has a mirror image, which we will occasionally point out.

We can also define a version of square with fibers on \emph{both} sides.
A matrix is itself a formal sum, indexed by a product of sets, and formal sums push forward.

\begin{definition}\label{defpushforward}
	Let $f: X\to X'$ and $g: Y\to Y'$ be functions and let $M: X\profunto Y$ be a matrix.
	The \newterm{pushforward matrix}
	\begin{equation*}
		(f\times g)_{*}M \,:\, X'\profunto Y',
		\qquad\qquad
		\big((f\times g)_{*}M\big)(x',w) \,\colonequals\, \bigoplus_{\substack{x\in f^{-1}(x')\\ y\in g^{-1}(w)}} M(x,y),
	\end{equation*}
	is the pushforward of $M$, viewed as a formal sum indexed by $X\times Y$, along the function $f\times g$; its entries are the \emph{block sums} of $M$.
\end{definition}

\begin{example}[aggregation]\label{exaggregation}
	Over the arithmetic rig category, for $f=g$ the quotient map of a partition, the pushforward matrix is the \emph{aggregation} of a matrix along the partition: its entries are the total flows from block to block, as when merging both the parallel roads and the junctions of a road network.
	Aggregation, however, breaks normalization.
	For a stochastic matrix $k$, the row of $(g\times g)_{*}k$ at a block $y$ has total mass $|g^{-1}(y)|$.
	Accordingly, there is no two-sided counterpart of the lumpability conditions of \cref{exmarkovmorphism,exexactlumping}.
\end{example}

\begin{remark}[tautological squares]\label{tautsquares}
	The pushforward matrix is a \emph{common refinement} of the two chiralities.
	Indeed, there is a \emph{tautological square} 
	\begin{equation*}
	\begin{tikzcd}[column sep=large]
		X \ar[r, profunctor, "M"] \ar[d, functor, "f"'] \ar[dr, phantom, "\Downarrow"] & Y \ar[d, functor, "g"] \\
		X' \ar[r, profunctor, "(f\times g)_{*}M"'] & Y'
	\end{tikzcd}
	\end{equation*}
	whose components
	\begin{equation*}
		\bigoplus_{y\in g^{-1}(w)} M(x,y) \;\lhook\joinrel\longrightarrow\; \bigoplus_{\substack{x'\in f^{-1}(fx)\\ y\in g^{-1}(w)}} M(x',y)
	\end{equation*}
	are the injections of the block $x'=x$ (\cref{oinitial}), and dually a tautological mirror square.
	Composing with them turns every 2-cell $(f\times g)_{*}M\Rightarrow N$ of $\RMat$ into both a square and a mirror square $M\Rightarrow N$ along $(f,g)$.
	The converse fails, for the usual reason: reassembling a square into a 2-cell out of the pushforward would require folds.
	A 2-cell out of the pushforward is therefore the strongest of the three kinds of comparison along $(f,g)$; along injective $f$ and $g$, all three reduce to the componentwise families, as in \cref{twodirections}.
\end{remark}

\subsection{Double category structure}\label{secdouble}

Let's define the composition of squares.
The key observation is that the companion matrices themselves compose, up to canonical isomorphism.

\begin{proposition}[the companion pseudofunctor]\label{companionfunctor}
	The assignment $X\mapsto X$, $f\mapsto f_!$ extends to an identity-on-objects pseudofunctor
	\begin{equation*}
		(-)_! \,:\, \cat{Set}_\kappa \longrightarrow \RMat
	\end{equation*}
	on the category of sets of cardinality at most $\kappa$: the unit comparisons are the equalities $(\mathrm{id}_X)_! = \delta_X$, and the compositors are the canonical isomorphisms
	\begin{equation*}
		\gamma_{g,f} \,:\, (g_!\circ f_!)(x,z) \;=\; \bigoplus_{y\in Y}\,\delta(fx,y)\otimes\delta(gy,z) \;\cong\; \delta(gfx,z) \;=\; (gf)_!(x,z)
	\end{equation*}
	given by the support lemma and the unitors of $\otimes$.
\end{proposition}

\begin{proof}[Proof (sketch)]
	The coherence axioms of a pseudofunctor are equalities of canonical isomorphisms between matrix entries, each of which is a sum of tensor words in $I$ and $O$ with at most one non-null summand.
	Where no summand survives, both sides are morphisms out of a null object, hence equal.
	Where one does, conjugating by the collapse isomorphisms onto that summand (\cref{collapse,cannat}), both sides become parallel composites of associators and unitors of $(\cR,\otimes,I)$ between bracketed words in $I$, and these agree by the usual coherence theorem for monoidal categories.
\end{proof}

Since a square is exactly a 2-cell $g_!\circ M\Rightarrow N\circ f_!$ in $\RMat$, as noted after \cref{defsquare}, squares can now be composed by \emph{pasting}: vertically along the compositors of \cref{companionfunctor}, and horizontally along the associators of $\RMat$.
The general construction, together with the verification of the double category axioms, is carried out in \cref{appdouble}; here we record the componentwise formulas, which are how squares are used in practice.

\begin{proposition}[componentwise pastings]\label{doubleconstruction}
	The pastings of squares (\cref{quintets}) have the following components (\cref{pastingcomponents}).
	\begin{itemize}
		\item \emph{Vertically:} for $\varphi: M\Rightarrow N$ over $(f,g)$ and $\psi: N\Rightarrow P$ over $(f',g')$, the composite over $(f'f, g'g)$ has components
		\begin{align*}
			\bigoplus_{y\in (g'g)^{-1}(v)} M(x,y)
			&\;\cong\; \bigoplus_{w\in g'^{-1}(v)}\,\bigoplus_{y\in g^{-1}(w)} M(x,y) \\
			&\;\xrightarrow{\ \bigoplus_w \varphi_{x,w}\ }\; \bigoplus_{w\in g'^{-1}(v)} N(fx, w)
			\;\xrightarrow{\ \psi_{fx,v}\ }\; P(f'f x, v),
		\end{align*}
		using generalized associativity (\cref{fubini}) along the partition of $(g'g)^{-1}(v)$ into the fibers $g^{-1}(w)$, for $w\in g'^{-1}(v)$.
		\item \emph{Horizontally:} for $\varphi: M\Rightarrow N$ over $(f,g)$ and $\psi: M'\Rightarrow N'$ over $(g,h)$, where $M': Y\profunto Z$ and $N': Y'\profunto Z'$, the composite $\psi\mid\varphi : M'\circ M\Rightarrow N'\circ N$ over $(f,h)$ has components
		\begin{align*}
			\bigoplus_{z\in h^{-1}(v)}\, \bigoplus_{y\in Y}\, M(x,y)\otimes M'(y,z)
			&\;\cong\; \bigoplus_{y\in Y}\, M(x,y)\otimes\Big(\bigoplus_{z\in h^{-1}(v)} M'(y,z)\Big) \\
			&\;\xrightarrow{\ \bigoplus(\id\otimes\psi_{y,v})\ }\; \bigoplus_{y\in Y}\, M(x,y)\otimes N'(g y, v) \\
			&\;\cong\; \bigoplus_{w\in Y'}\, \Big(\bigoplus_{y\in g^{-1}(w)} M(x,y)\Big)\otimes N'(w, v) \\
			&\;\xrightarrow{\ \bigoplus(\varphi_{x,w}\otimes\id)\ }\; \bigoplus_{w\in Y'}\, N(f x, w)\otimes N'(w,v),
		\end{align*}
		using Fubini and distributivity in the first step, and, in the third, generalized associativity along the (possibly empty) fibers of $g$ together with distributivity again.
	\end{itemize}
	The identity square of a matrix $M$ (over identity functions) has identity components, and the \emph{unit square} $U_f: \delta_X\Rightarrow\delta_Y$ of a function $f$ (over $(f,f)$) has as components the canonical isomorphisms $\bigoplus_{x'\in f^{-1}(w)}\delta_X(x,x')\cong\delta_Y(fx,w)$ of \cref{collapse}.
\end{proposition}

\begin{proposition}\label{doublecat}
	With these structures, sets of cardinality at most $\kappa$, functions, $\cR$-matrices and squares form a pseudo double category $\DMat$, whose loose bicategory is $\RMat$.
\end{proposition}

\begin{proof}
	Squares are exactly the 2-cells $g_!\circ M\Rightarrow N\circ f_!$ of $\RMat$, so the general construction of \cref{quintets}, applied to the bicategory $\RMat$ (\cref{matbicat,matcoherence}) and to the identity-on-objects pseudofunctor $(-)_!$ of \cref{companionfunctor}, yields a pseudo double category; its pastings have the components of \cref{doubleconstruction} by \cref{pastingcomponents}.
	Finally, squares over identity functions have singleton fibers, so they are exactly the 2-cells of \cref{defmat}; the loose bicategory is $\RMat$.
\end{proof}

\begin{remark}[failure of componentwise composition]\label{whynotcomponentwise}
	Here is what goes wrong if one makes the classical choice of squares instead, with componentwise composition.
	Suppose given componentwise families $\alpha_{x,y}: M(x,y)\to N(fx,gy)$ and $\beta_{y,z}: M'(y,z)\to N'(gy,hz)$, for matrices $M: X\profunto Y$, $M': Y\profunto Z$, $N: X'\profunto Y'$, $N': Y'\profunto Z'$ and functions $f,g,h$.
	Their horizontal composite should be a family
	\begin{equation*}
		\bigoplus_{y\in Y}\, M(x,y)\otimes M'(y,z) \longrightarrow \bigoplus_{w\in Y'}\, N(fx,w)\otimes N'(w,hz) ,
	\end{equation*}
	and each summand $y$ on the left maps, via $\alpha_{x,y}\otimes\beta_{y,z}$, into the summand $w=gy$ on the right.
	When $g$ identifies $y_1\neq y_2$, the two corresponding summands must be assembled into the \emph{same} target summand.
	This is copairing, and it requires exactly the fold maps $A\oplus A\to A$ that a non-coproduct $\oplus$ lacks.
	Concretely, over the arithmetic rig category, entrywise inequalities $M(x,y)\le N(fx,gy)$ only yield
	\begin{equation*}
		\sum_{y\in g^{-1}(w)} M(x,y) \;\le\; \big|g^{-1}(w)\big|\cdot N(fx,w) ,
	\end{equation*}
	the multiplicity $|g^{-1}(w)|$ is the missing fold.
	The fiberwise components of \cref{defsquare} pre-assemble each fiber into a single morphism, so that horizontal composition (\cref{doubleconstruction}) only reindexes along injections; and along \emph{injective} $g$ the fibers are empty or singletons (the empty ones carrying no data, as $O$ is initial), so the two notions agree.
	This is, crucially, not an artifact of the definition: as we will see in \cref{noconjoints}, the missing folds have a structural meaning---the double category has all companions but, in general, not all conjoints.
\end{remark}

The mirror squares of \cref{defmirrorsquare} assemble in exactly the same way.

\begin{proposition}\label{mirrordouble}
	Sets, functions, matrices, and mirror squares form a pseudo double category $\DMat^{\mathrm{co}}$, with the same loose bicategory $\RMat$.
\end{proposition}

\begin{proof}[Proof (sketch)]
	The composition formulas of \cref{doubleconstruction} apply verbatim with the roles of the two sides exchanged, and the axioms follow as in \cref{doublecat}.
	Equivalently, a mirror square along $(f,g)$ is the same thing as a square between the transposed matrices $M^{\mathrm{T}}(y,x)\colonequals M(x,y)$ along $(g,f)$.
\end{proof}

The transposition used in this last argument deserves to be made explicit; note that it reverses the multiplication of $\cR$.

\begin{definition}\label{defrev}
	The \newterm{reversed} rig category $\cR^{\mathrm{rev}}$ has the same underlying category, the same additive structure $(\oplus,O)$, and the reversed multiplication $A\otimes^{\mathrm{rev}}B \colonequals B\otimes A$ (the two distributors swap roles).
	It is $\kappa$-summable if $\cR$ is.
\end{definition}

\begin{proposition}[transposition]\label{transposeprop}
	Transposition, $M^{\mathrm{T}}(y,x)\colonequals M(x,y)$ with the identity on objects and on components of 2-cells, defines an isomorphism of bicategories
	\begin{equation*}
		(-)^{\mathrm{T}} \,:\, \RMat^{\mathrm{op}} \xrightarrow{\ \cong\ } \cR^{\mathrm{rev}}\text{-}\cat{Mat}
	\end{equation*}
	(where $\mathrm{op}$ reverses the 1-cells), under which the squares of \cref{defsquare} (fibers in the second argument) correspond to the mirror squares (fibers in the first argument).
\end{proposition}

\begin{proof}
	On entries,
	\begin{equation*}
		(N\circ M)(x,z) \;=\; \bigoplus_y M(x,y)\otimes N(y,z)
		\;=\; \bigoplus_y N^{\mathrm{T}}(z,y)\otimes^{\mathrm{rev}} M^{\mathrm{T}}(y,x)
		\;=\; \big(M^{\mathrm{T}}\circ N^{\mathrm{T}}\big)(z,x),
	\end{equation*}
	naturally in $M$ and $N$; the matrices $\delta_X$ are symmetric; and the coherence data transports along these identifications.
	For the squares, a family $\bigoplus_{y\in g^{-1}(w)} M(x,y)\to N(fx,w)$ is the same thing as a family $\bigoplus_{y\in g^{-1}(w)} M^{\mathrm{T}}(y,x)\to N^{\mathrm{T}}(w,fx)$, which has the fibers of $g$ in the \emph{first} argument of the transposed matrices.
\end{proof}

In particular, for a function $f$, we write
\begin{equation*}
	f^{*} \,\colonequals\, (f_{!})^{\mathrm{T}} \,:\, Y\profunto X,
	\qquad\qquad
	f^{*}(w,x) \,=\, \delta(w,fx),
\end{equation*}
for the transpose of its companion. (It will reappear as a would-be conjoint in \cref{noconjoints}).

As a first use of our pastings, let's see how graph homomorphisms (\cref{defgraphhom}) act on walks.

\begin{proposition}\label{homwalks}
	A homomorphism $(f,\varphi): M\to N$ induces homomorphisms $M^{\circ n}\to N^{\circ n}$ for every $n$, and a homomorphism of path matrices $M^{*}\to N^{*}$ compatible with the fixed-point isomorphisms of \cref{kleeneidentity}.
\end{proposition}

\begin{proof}[Proof (sketch)]
	For the powers, compose $\varphi$ with itself horizontally in $\DMat$ (\cref{doublecat}); the identity square $\delta_X\to\delta_Y$ along $(f,f)$ is the unit square of \cref{doubleconstruction}.
	For the path matrices, the fiber sum interchanges with the sum over lengths (\cref{fubini,matsumbilinear}), giving $\bigoplus_{y\in f^{-1}(y')} M^{*}(x,y)\cong\bigoplus_{n}\bigoplus_{y\in f^{-1}(y')} M^{\circ n}(x,y)$; applying the squares on the powers, $\bigoplus_n \varphi^{(n)}$, lands in $\bigoplus_n N^{\circ n}(fx,y')=N^{*}(fx,y')$.
	(No copairing is involved.)
\end{proof}

Over the arithmetic rig category, the square on the path matrices bounds the fiber-summed potentials of a chain by the potential kernel of its coarse-graining, with equality for strong lumpings of stochastic chains (\cref{exmarkovmorphism}).

\subsection{Companions and conjoints}\label{seccompanions}

Recall \cite{shulman-framed} that a \emph{companion} of a tight morphism $f: X\to Y$ in a double category is a loose morphism $\widehat{f}: X\profunto Y$ together with squares
\begin{equation*}
\begin{tikzcd}[column sep=large]
	X \ar[r, profunctor, "\delta_X"] \ar[d, functor, "1_X"'] \ar[dr, phantom, "\scriptstyle q"] & X \ar[d, functor, "f"] \\
	X \ar[r, profunctor, "\widehat{f}"'] & Y
\end{tikzcd}
\qquad\qquad
\begin{tikzcd}[column sep=large]
	X \ar[r, profunctor, "\widehat{f}"] \ar[d, functor, "f"'] \ar[dr, phantom, "\scriptstyle p"] & Y \ar[d, functor, "1_Y"] \\
	Y \ar[r, profunctor, "\delta_Y"'] & Y
\end{tikzcd}
\end{equation*}
whose two pastings (vertical and horizontal) are identity squares; and that a \emph{conjoint} of $f$ is a loose morphism $\check{f}: Y\profunto X$ with squares
\begin{equation*}
\begin{tikzcd}[column sep=large]
	X \ar[r, profunctor, "\delta_X"] \ar[d, functor, "f"'] \ar[dr, phantom, "\scriptstyle \beta"] & X \ar[d, functor, "1_X"] \\
	Y \ar[r, profunctor, "\check{f}"'] & X
\end{tikzcd}
\qquad\qquad
\begin{tikzcd}[column sep=large]
	Y \ar[r, profunctor, "\check{f}"] \ar[d, functor, "1_Y"'] \ar[dr, phantom, "\scriptstyle \alpha"] & X \ar[d, functor, "f"] \\
	Y \ar[r, profunctor, "\delta_Y"'] & Y
\end{tikzcd}
\end{equation*}
subject to the dual pasting identities.
A double category is a \emph{framed bicategory}, or \emph{(proarrow) equipment} \cite{shulman-framed,wood-proarrows}, precisely when all companions and all conjoints exist.

\begin{proposition}[companions]\label{companionsprop}
	In $\DMat$, every function $f:X\to Y$ has a companion, namely the matrix $f_!$, with $q$ given by the canonical isomorphisms $\bigoplus_{x'\in f^{-1}(w)}\delta_X(x,x')\cong\delta_Y(fx,w)$ and $p$ given by identities.
\end{proposition}

\begin{proof}[Proof (sketch)]
	By \cref{quintets}, the companion exists, with structure cells built from unitors and unit comparisons; by \cref{pastingcomponents}, these cells have exactly the stated components.
\end{proof}

For conjoints the situation is different, due again to the difference between $\oplus$ and $\sqcup$.

\begin{proposition}[not all conjoints]\label{noconjoints}
	Over the arithmetic rig category $([0,\infty],\le,+,\cdot\,)$, a function has a conjoint in $\DMat$ if and only if it is injective.
	In fact, for non-injective $f$ the two structure squares $\alpha$ and $\beta$ cannot even coexist, regardless of the pasting identities.
\end{proposition}

\begin{proof}
	Let $f: X\to Y$ and let $x_1\neq x_2$ with $f(x_1)=f(x_2)=w_0$, and suppose $\check{f}: Y\profunto X$ carries the two structure squares
	\begin{equation*}
	\begin{tikzcd}[column sep=large]
		X \ar[r, profunctor, "\delta_X"] \ar[d, functor, "f"'] \ar[dr, phantom, "\scriptstyle \beta"] & X \ar[d, functor, "1_X"] \\
		Y \ar[r, profunctor, "\check{f}"'] & X
	\end{tikzcd}
	\qquad\qquad
	\begin{tikzcd}[column sep=large]
		Y \ar[r, profunctor, "\check{f}"] \ar[d, functor, "1_Y"'] \ar[dr, phantom, "\scriptstyle \alpha"] & X \ar[d, functor, "f"] \\
		Y \ar[r, profunctor, "\delta_Y"'] & Y
	\end{tikzcd}
	\end{equation*}
	The square $\beta$ has singleton fibers on its right boundary, so its components are morphisms $\delta_X(x,x')\to\check{f}(fx,x')$; at $(x_i,x_i)$ they read $1\le \check{f}(w_0,x_i)$.
	The square $\alpha$ sums over the fibers of its right boundary $f$: its components are morphisms $\bigoplus_{x\in f^{-1}(w)}\check{f}(y,x)\to\delta_Y(y,w)$, and at $y=w=w_0$ this reads
	\begin{equation*}
		\sum_{x\in f^{-1}(w_0)} \check{f}(w_0,x) \;\le\; 1 .
	\end{equation*}
	But the left-hand side is at least $\check{f}(w_0,x_1)+\check{f}(w_0,x_2)\ge 2$: contradiction.
	Conversely, for injective $f$ the transpose companion $f^{*}$ is a conjoint, with structure squares given by canonical isomorphisms and pointings (this works over any $\cR$).
\end{proof}

This calculation is an instance of a general dichotomy: \emph{conjoints measure exactly the failure of $\oplus$ to be a coproduct.}

\begin{theorem}[conjoint dichotomy]\label{conjointdichotomy}
	For a $\kappa$-summable rig category $\cR$, the following are equivalent:
	\begin{enumerate}
		\item some non-injective function has a conjoint in $\DMat$;
		\item every function has a conjoint, i.e.~$\DMat$ is an equipment;
		\item $\oplus$ is a coproduct in $\cR$.
	\end{enumerate}
\end{theorem}

\begin{proof}
	(iii)$\Rightarrow$(ii) is the classical construction: the transpose companion $f^{*}$ is a conjoint, with $\beta$ given componentwise by identities and pointings, and $\alpha$ given by copairing the fibers \cite{shulman-framed,wood-proarrows}.
	(ii)$\Rightarrow$(i) is immediate.

	(i)$\Rightarrow$(iii).
	Let $f(x_1)=f(x_2)=w$ with $x_1\neq x_2$, and let $\check f$ be a conjoint of $f$, with structure squares $\alpha$ and $\beta$ as above.
	The components of $\beta$ at $(x_i,x_i)$ are morphisms $j_i: I\to\check f(w,x_i)$, and the component of $\alpha$ at $(w,w)$ is a morphism $c:\bigoplus_{x\in f^{-1}(w)}\check f(w,x)\to I$.
	One of the two pasting identities says that the vertical composite of $\beta$ and $\alpha$ is the unit square $U_f$; restricting its component at $(x_i,w)$ along the injection of the summand $x_i$ shows that the composite
	\begin{equation*}
		d \,:\, I\oplus I \xrightarrow{\ j_1\oplus j_2\ } \check f(w,x_1)\oplus\check f(w,x_2) \lhook\joinrel\longrightarrow \bigoplus_{x\in f^{-1}(w)}\check f(w,x) \xrightarrow{\ c\ } I
	\end{equation*}
	restricts to the identity of $I$ along both injections.
	Now define, for every object $A$,
	\begin{equation*}
		\nabla_A \,:\, A\oplus A \;\cong\; (I\oplus I)\otimes A \xrightarrow{\ d\otimes 1\ } I\otimes A \;\cong\; A ,
	\end{equation*}
	a family natural in $A$ and satisfying $\nabla_A\circ\iota_i=\mathrm{id}_A$ for both injections.
	By naturality of the distributors and the two-by-two distributivity coherence, $\nabla_{A\oplus B}$ agrees with $\nabla_A\oplus\nabla_B$ after the middle shuffle $(A\oplus B)\oplus(A\oplus B)\cong(A\oplus A)\oplus(B\oplus B)$; in particular $\nabla_{A\oplus B}\circ(\iota_A\oplus\iota_B)=\mathrm{id}_{A\oplus B}$.
	Given $u: A\to C$ and $v: B\to C$, the morphism $\nabla_C\circ(u\oplus v)$ restricts to $u$ and $v$ along the injections; conversely, any $h: A\oplus B\to C$ with these restrictions satisfies, by naturality of $\nabla$,
	\begin{equation*}
		h \;=\; h\circ\nabla_{A\oplus B}\circ(\iota_A\oplus\iota_B) \;=\; \nabla_C\circ\big(h\,\iota_A\oplus h\,\iota_B\big) \;=\; \nabla_C\circ(u\oplus v) .
	\end{equation*}
	So $A\oplus B$, with the canonical injections, is a coproduct; and passing to filtered colimits, the infinitary sums are coproducts as well.
\end{proof}

\section{\texorpdfstring{$\cR$}{R}-categories}\label{rcats}

Let's now give the main definition of this work.

\subsection{Definition}

Recall that a \emph{monad} on an object $X$ in a bicategory consists of a morphism $M:X\profunto X$ together with 2-cells $\eta:\delta_X\Rightarrow M$ (unit) and $\mu: M\circ M\Rightarrow M$ (multiplication), satisfying the ``usual'' unitality and associativity equations \cite{benabou,street-ftm}.

\begin{definition}\label{defrcat}
	An \newterm{$\cR$-category} is a monad in $\RMat$.
\end{definition}

Let us unpack this definition.
An $\cR$-category consists of a set $X$ (of \emph{objects}), a matrix $M:X\profunto X$ (of \emph{hom-objects}, cf.~\cref{secgraphs}), and:
\begin{itemize}
	\item a unit $\eta:\delta_X\Rightarrow M$, i.e.~morphisms of $\cR$
	\begin{equation*}
		j_x \,\colonequals\, \eta_{x,x} : I\to M(x,x)
		\qquad\text{and}\qquad
		\eta_{x,y} : O \to M(x,y) \quad (x\neq y),
	\end{equation*}
	the former ``picking out the identities'', the latter the unique ones since $O$ is initial (see however \cref{offdiagonal});
	\item a multiplication $\mu: M\circ M\Rightarrow M$, i.e.~for all $x,z\in X$ a morphism
	\begin{equation*}
		\mu_{x,z} \,:\, \bigoplus_{y\in X} \; M(x,y)\otimes M(y,z) \longrightarrow M(x,z),
	\end{equation*}
	the \emph{composition law}.
\end{itemize}
The monad axioms say that the two composites
\begin{equation}\label{unitaxioms}
\begin{tikzcd}[row sep=tiny]
	M(x,z) \ar{r}{\cong} & \displaystyle\bigoplus_{y} \delta_X(x,y)\otimes M(y,z) \ar{rr}{\bigoplus (\eta\otimes\id)} && \displaystyle\bigoplus_{y} M(x,y)\otimes M(y,z) \ar{r}{\mu_{x,z}} & M(x,z) \\
	M(x,z) \ar{r}{\cong} & \displaystyle\bigoplus_{y} M(x,y)\otimes \delta_X(y,z) \ar{rr}{\bigoplus (\id\otimes\eta)} && \displaystyle\bigoplus_{y} M(x,y)\otimes M(y,z) \ar{r}{\mu_{x,z}} & M(x,z)
\end{tikzcd}
\end{equation}
are identities, where the first isomorphism is the unitor of \cref{matbicat}, and that the square
\begin{equation}\label{assocaxiom}
\begin{tikzcd}[column sep=huge]
	\displaystyle\bigoplus_{y'}\Big(\bigoplus_{y} M(x,y)\otimes M(y,y')\Big)\otimes M(y',z) \ar{r}{\bigoplus(\mu\otimes\id)} \ar{d}[swap]{\cong} & \displaystyle\bigoplus_{y'} M(x,y')\otimes M(y',z) \ar{dd}{\mu_{x,z}} \\
	\displaystyle\bigoplus_{y} M(x,y)\otimes\Big(\bigoplus_{y'} M(y,y')\otimes M(y',z)\Big) \ar{d}[swap]{\bigoplus(\id\otimes\mu)} & \\
	\displaystyle\bigoplus_{y} M(x,y)\otimes M(y,z) \ar{r}{\mu_{x,z}} & M(x,z)
\end{tikzcd}
\end{equation}
commutes for all $x,z$, where the left isomorphism is the associator of \cref{matbicat}.

\begin{remark}\label{offdiagonal}
	By \cref{oinitial}, the off-diagonal components $\eta_{x,y}: O\to M(x,y)$ (for $x\neq y$) of the unit are {unique}.
	So the unit of an $\cR$-category carries exactly the same information as the unit of an enriched category, namely the identity elements $j_x$.
	The initiality assumption is doing real work here: the unit of a given $\cR$-category requests morphisms out of $O$ into the off-diagonal {entries} of its matrix, and over a non-semicocartesian base such morphisms can carry genuine information (see e.g.\ \cref{exnoninitialmonads}).
\end{remark}

As an example, let's look at monads in the arithmetic rig of nonnegative numbers. 
Recall that there, a 2-cell is an inequality, so an $\cR$-category is a matrix $M: X\times X\to[0,\infty]$ with $1\le M(x,x)$ for all $x$, and
\begin{equation}\label{subinvariance}
	\sum_{y\in X} M(x,y)\cdot M(y,z) \;\le\; M(x,z)
	\qquad \text{for all } x,z .
\end{equation}
This turns out to be quite a strong requirement:

\begin{proposition}\label{trivialrplus}
	An $([0,\infty],\le,+,\cdot\,)$-category structure on a set $X$ is exactly a matrix of the form
	\begin{equation*}
		M(x,z) \;=\;
		\begin{cases}
			\;\infty & (x,z)\in T \\
			\;1 & x=z \text{ and } (x,x)\notin T \\
			\;0 & \text{otherwise}
		\end{cases}
	\end{equation*}
	for some transitive relation $T\subseteq X\times X$.
\end{proposition}

In particular, the only $([0,\infty],\le,+,\cdot\,)$-category with finite entries is the Kronecker matrix $\delta_X$, ``just the identities''. 

\begin{proof}
	The unit says $1\le M(x,x)$.
	Keeping only the summand $y=x$ in \eqref{subinvariance} with $z=x$,
	\begin{equation*}
		M(x,x)^2 \;\le\; \sum_{y} M(x,y)\,M(y,x) \;\le\; M(x,x),
	\end{equation*}
	so $M(x,x)\in\{1,\infty\}$.
	For $x\neq z$, keeping the two summands $y=x$ and $y=z$, and using $M(x,x), M(z,z)\geq 1$,
	\begin{equation*}
		2\, M(x,z) \;\le\; M(x,x)M(x,z) + M(x,z)M(z,z) \;\le\; M(x,z),
	\end{equation*}
	so $M(x,z)\in\{0,\infty\}$.
	Let $T$ be the set of pairs $(x,z)$ with $M(x,z)=\infty$.
	If $(x,y)$ and $(y,z)$ are in $T$, the summand $M(x,y)M(y,z)=\infty$ in \eqref{subinvariance} forces $M(x,z)=\infty$, so $T$ is transitive.
	Conversely, for $M$ of this form, each summand $M(x,y)\,M(y,z)$ is either $0$, or $1$ (only in the case $x=y=z$, where it equals $M(x,z)$), or $\infty$, and the latter happens only when transitivity puts $(x,z)$ in $T$; in all cases \eqref{subinvariance} holds.
\end{proof}

\begin{remark}[from the tropical point of view]\label{tropicallimit}
	It is instructive to compare with the tropical case through the Maslov dequantization point of view of \cref{maslovdeq}.
	Applying the transformation $a=e^{-u/h}$, we get that at every finite $h$, hom-costs live in the set $\{+\infty,0,-\infty\}$, and Lawvere metric spaces, with their continuum of distances, appear only \emph{at} $h=0$, where $\oplus_h\to\min$ dissolves the divergence in the sum which enforces the rigidity.
	In physics terminology, one would call this a \emph{phase transition}.\footnote{%
	What does converge at finite $h$ are \emph{approximate} category structures, satisfying the composition inequality \eqref{subinvariance} to leading order only.
	(There is likely more to say about these ``approximate categories'', we hope to address that in future work.)}
\end{remark}

\begin{proposition}[categories over graphs]\label{graphmonads}
	A $\cat{G}$-category (\cref{exgraphrig}) on $X$ is an ordinary category $\cat{C}$ on $X$ with a graph on each hom-set, subject to the following conditions:
	\begin{enumerate}
		\item For $x\ne z$, all pairs in $\cat{C}(x,z)$ are adjacent, including equal pairs.
		\item In $A_x=\cat{C}(x,x)$ every arrow factoring through some $y\ne x$ is adjacent to every endomorphism, and
		\begin{equation*}
			a\sim b \quad\Longrightarrow\quad uav\sim u'bv' \qquad (u,u',v,v'\in A_x).
		\end{equation*}
	\end{enumerate}
\end{proposition}

\begin{proof}
	On vertices we have an ordinary category. For $f,g:x\to z$ with $x\ne z$, the paths $(1_x,f)$ and $(g,1_z)$ lie in different summands of the join, so $f\sim g$, even for $f=g$.
	Likewise, compare a round trip through $y\ne x$ with $(1_x,a)$ for any $a\in A_x$.
	Finally, multiplication $A_x\otimes A_x\to A_x$ preserves adjacency precisely when we can multiply adjacent elements independently on either side, by the disjunctive product rule.
	Conversely, this checks composition through $x$ for endomorphisms, and all other composites are adjacent to every parallel arrow, which also takes care of the edges between summands. The axioms hold on vertices, hence as graph maps.
\end{proof}

In other words, adjacency on $A_x$ is a symmetric, possibly empty, two-sided ideal of $A_x\times A_x$.
If $D_x\subseteq A_x$ consists of the arrows factoring through another object, the least such relation allowed by \cref{graphmonads} is $(D_x\times A_x)\cup(A_x\times D_x)$, since $D_x$ is itself an ideal.
For a preorder the only hom-graphs are $O,I$ and the looped singleton $T$. Under $O,I,T\leftrightarrow 0,1,\infty$ we recover exactly \cref{trivialrplus}: the pairs carrying $T$ form a transitive relation, and conversely we take its reflexive closure as the underlying preorder.

\subsection{Comparison with enriched categories}\label{pathintegrals}

$\cR$-categories generalize enriched categories (or at least those for which the base is distributive) in the following sense.

\begin{theorem}\label{thmcoproduct}
	Suppose that $\oplus=\sqcup$ is a coproduct in $\cR$.
	Then an $\cR$-category is exactly a (small) category enriched in the monoidal category $(\cR,\otimes,I)$, with object set of cardinality at most $\kappa$.
\end{theorem}

\begin{proof}
	By the universal property of the coproduct, a morphism
	$\mu_{x,z}:\bigsqcup_{y} M(x,y)\otimes M(y,z)\to M(x,z)$
	is the same thing as a family of morphisms
	\begin{equation*}
		\circ_{x,y,z} \,:\, M(x,y)\otimes M(y,z)\longrightarrow M(x,z),
		\qquad y\in X,
	\end{equation*}
	and the off-diagonal unit components are unique since $O$ is initial.
	Under this correspondence, the unit axioms \eqref{unitaxioms} say precisely that $j$ is a two-sided unit for $\circ$, and the associativity axiom \eqref{assocaxiom}, read off summand by summand, says precisely that $\circ$ is associative.
	These are the axioms of an enriched category \cite{kelly}, minding that we compose in diagrammatic order, while much of the literature puts the later hom first in the tensor; see \cite{benabou,bcsw} for this classical correspondence.
\end{proof}

\begin{example}
	Over $(\Set,\sqcup,\times)$ we get ordinary (small) categories: a monad in $\Set$-matrices, i.e.~in spans, is a category, as already observed by B\'enabou \cite{benabou}.
	Over $(\Vect,\oplus,\otimes)$, since the direct sum of vector spaces \emph{is} a coproduct, we get $\Vect$-enriched categories, i.e.~linear categories (``algebroids'').
	Over the tropical rig category, where $\min$ is a coproduct, we get Lawvere metric spaces \cite{lawvere-metric}: the unit says $0\ge M(x,x)$, and composition says $M(x,y)+M(y,z)\ge M(x,z)$ for all $y$, i.e.~the triangle inequality.
\end{example}

\begin{example}[monoids remain the same]\label{exoneobject}
	For any $\cR$, an $\cR$-category with a single object is precisely a monoid in $(\cR,\otimes,I)$: the sum over intermediate objects has a single summand.
	So the difference between enrichment and $\cR$-enrichment is invisible for monoids: it only appears in the presence of several objects, that is, when the ``sum over intermediate objects'' is a nontrivial sum.
\end{example}

Suppose now that $\oplus$ is \emph{not} a coproduct.
Thanks to the injections (\cref{secinjections}), every $\cR$-category still has \emph{single-path composites}: for all $x,y,z$, define
\begin{equation}\label{singlepath}
	c_{x,y,z} \,:\,
	\begin{tikzcd}[column sep=large]
		M(x,y)\otimes M(y,z) \ar[hook]{r}{\iota_y} & \displaystyle\bigoplus_{y'} M(x,y')\otimes M(y',z) \ar{r}{\mu_{x,z}} & M(x,z) .
	\end{tikzcd}
\end{equation}
These composites are unital along identities:

\begin{lemma}[unit and associativity along single paths]\label{singlepathunits}
	For all $x,y\in X$, the composites
	\begin{equation*}
		M(x,y) \cong I\otimes M(x,y) \xrightarrow{\ j_x\otimes 1\ } M(x,x)\otimes M(x,y) \xrightarrow{\ c_{x,x,y}\ } M(x,y),
	\end{equation*}
	\begin{equation*}
		M(x,y) \cong M(x,y)\otimes I \xrightarrow{\ 1\otimes j_y\ } M(x,y)\otimes M(y,y) \xrightarrow{\ c_{x,y,y}\ } M(x,y)
	\end{equation*}
	are identities, and for all $x,y,y',z\in X$,
	\begin{equation*}
		c_{x,y',z}\circ\big(c_{x,y,y'}\otimes 1\big) \;=\; c_{x,y,z}\circ\big(1\otimes c_{y,y',z}\big)
		\,:\, \big(M(x,y)\otimes M(y,y')\big)\otimes M(y',z)\longrightarrow M(x,z)
	\end{equation*}
	(modulo the associator of $\otimes$).
\end{lemma}

\begin{proof}
	Restrict the unit laws \eqref{unitaxioms}, respectively the associativity law \eqref{assocaxiom}, along the injections of the relevant summands, i.e.~precompose with the inclusion maps of \cref{infinclusion}.
	By the support lemma, the compatibilities of \cref{infinclusioncompat}, and the uniqueness principle at the finite stages (\cref{uniquenessprinciple}), the restricted composites are exactly the displayed maps.
\end{proof}

In other words, the single-path composites make the hom-objects into a category enriched in $(\cR,\otimes,I)$ in the classical sense, with the same objects: every $\cR$-category has an underlying enriched category.
In particular, taking global elements, single paths form an ordinary category:

\begin{proposition}[underlying category]\label{underlyingcat}
	Let $(X,M)$ be an $\cR$-category.
	Then there is an ordinary category $UM$ with objects $X$, hom-sets $UM(x,y) \colonequals \cR\big(I, M(x,y)\big)$, identities $j_x$, and composition
	\begin{equation*}
		g\bullet f \,:\, I\cong I\otimes I \xrightarrow{\ f\otimes g\ } M(x,y)\otimes M(y,z)\xrightarrow{\ c_{x,y,z}\ } M(x,z) ,
	\end{equation*}
	called the \newterm{underlying category} of $M$.
\end{proposition}

\begin{proof}
	Unitality and associativity are \cref{singlepathunits}, tensored with elements.
\end{proof}

In general, however, these single-path composites need not determine $\mu$.
The composition law of an $\cR$-category genuinely maps through all intermediate steps at once,
\begin{equation*}
\begin{tikzcd}[row sep=tiny, column sep=large]
	& y_1 \ar{dr} & \\
	x \ar{ur} \ar{r} \ar{dr}[swap]{\vdots} & y_2 \ar{r} & z \\
	& y_3 \ar{ur} &
\end{tikzcd}
\qquad\text{instead of}\qquad
\begin{tikzcd}[column sep=large]
	x \ar{r} & y \ar{r} & z \; ,
\end{tikzcd}
\end{equation*}
and the total law can contain information invisible on each individual path.
Compare with how, in an enriched category, single morphisms $I\to M(x,y)$ do not determine the hom-objects: traditional enrichment makes \emph{single morphisms} insufficient, and enrichment in the additive direction makes \emph{single compositions} insufficient.

\begin{remark}
	This is reminiscent of path integrals, where amplitudes are assigned to total superpositions of paths rather than to individual trajectories.
	Over discrete rigs of ``{amplitudes}'', such as $(\C,+,\cdot\,)$ and other rings with negatives, this analogy can be made literal (but there our \cref{oinitial} fails, and infinitary sums, as we have defined them, are not available).
	We will not pursue this idea in rigor here, but the path integral intuition can be useful as a guiding analogy throughout.
\end{remark}

It is worth distinguishing \emph{existence} from \emph{uniqueness}.
In $\cat{G}$ (\cref{exgraphrig}), maps on the summands extend over the join if and only if vertices in different summands have adjacent images. The extension is unique if it exists, since the summands cover all vertices.

\begin{example}[what single paths forget]\label{exmulticomp}
	Passing from graphs to multigraphs (\cref{exmultirig}) we can lose uniqueness too.
	Over either base, consider the matrix on $\{0,1\}$ and its only nontrivial composition map
	\begin{equation*}
		M_A=\begin{pmatrix}I&A\\ O&I\end{pmatrix},
		\qquad d=\mu_{0,1}:A\oplus A\longrightarrow A .
	\end{equation*}
	The unit laws make $d$ the identity on both copies. For $A=I$ these single-path composites define an enriched category but no such $d$ exists. For the looped singleton $T$ the fold $T\oplus T\to T$ is unique, giving the walking arrow $M_T$ used in \cref{exsideinfo}.

	In $\cat{MG}$ a monad structure on $M_A$ amounts to choosing $d_{uv}\in E_A(u,v)$ for every \emph{ordered} pair of vertices, namely the image of the edge joining $u$ in the first copy to $v$ in the second.
	Every choice is associative. Indeed $M_A^{\circ 3}(0,1)\cong A\oplus A\oplus A$, indexed in order by the paths $0001,0011,0111$. Whether we fold the first two copies or the last two first, we fix the edges within each copy and send the edge joining $u$ in an earlier copy to $v$ in a later one to $d_{uv}$.

	Take $A$ with two vertices $p,q$, one loop at each and two parallel edges $a,b$ between them.
	The choices $(d_{pq},d_{qp})=(a,a)$ and $(a,b)$ give \emph{identical} single-path composites. Yet the resulting $\cat{MG}$-categories are not even isomorphic: an isomorphism must fix the two objects and intertwine the folds, and only the first fold is invariant under switching summands.
\end{example}

\subsection{\texorpdfstring{$\cR$}{R}-functors and natural transformations}

Since $\cR$-categories are the monads in $\RMat$, and $\RMat$ is the loose bicategory of the double category $\DMat$ (\cref{secdouble}), there is a canonical notion of morphism between them: \emph{vertical monad morphisms}, in the sense of monads in double categories \cite{fgk}.
Let us unpack it.

\begin{definition}\label{defrfunctor}
	Let $(X,M)$ and $(Y,N)$ be $\cR$-categories.
	An \newterm{$\cR$-functor} $F:M\to N$ consists of
	\begin{itemize}
		\item a function $F:X\to Y$;
		\item a square $\varphi: M\Rightarrow N$ over $(F,F)$ in $\DMat$ (\cref{defsquare}), i.e.~a family of morphisms
		\begin{equation*}
			\varphi_{x,w} \,:\, \bigoplus_{y\in F^{-1}(w)} M(x,y) \longrightarrow N(Fx,w),
			\qquad x\in X,\ w\in Y,
		\end{equation*}
	\end{itemize}
	compatible with units and multiplications: the following diagrams commute for all $x\in X$ and $w,v\in Y$, where the unlabeled isomorphism is the unit square of $F$ (\cref{doubleconstruction}), and $\varphi\mid\varphi$ is the horizontal composite of \cref{doubleconstruction}.
	\begin{equation}\label{functoraxioms}
	\begin{tikzcd}[column sep=large]
		\displaystyle\bigoplus_{y\in F^{-1}(w)} \delta_X(x,y) \ar{r}{\bigoplus \eta^M} \ar{d}[swap]{\cong} & \displaystyle\bigoplus_{y\in F^{-1}(w)} M(x,y) \ar{d}{\varphi_{x,w}} \\
		\delta_Y(Fx,w) \ar{r}{\eta^N} & N(Fx,w)
	\end{tikzcd}
	\quad
	\begin{tikzcd}[column sep=normal]
		\displaystyle\bigoplus_{z\in F^{-1}(v)} (M\circ M)(x,z) \ar{r}{\bigoplus \mu^M} \ar{d}[swap]{(\varphi\mid\varphi)_{x,v}} & \displaystyle\bigoplus_{z\in F^{-1}(v)} M(x,z) \ar{d}{\varphi_{x,v}} \\
		(N\circ N)(Fx,v) \ar{r}{\mu^N} & N(Fx,v)
	\end{tikzcd}
	\end{equation}
\end{definition}

\begin{proposition}\label{rcatcategory}
	$\cR$-categories and $\cR$-functors form a category $\cR\text{-}\cat{Cat}$: composition is given by composing the functions and pasting the squares vertically (\cref{doubleconstruction}), and identities are the identity squares.
\end{proposition}

\begin{proof}[Proof (sketch)]
	Vertical pasting preserves the compatibilities \eqref{functoraxioms} (a diagram chase, using the axioms of $\DMat$), and it is associative and unital because vertical composition in $\DMat$ is.
	This is an instance of the general theory of monads in double categories \cite{fgk}.
\end{proof}

\begin{proposition}\label{functorscoproduct}
	If $\oplus=\sqcup$ is a coproduct, an $\cR$-functor is exactly an enriched functor between the corresponding $(\cR,\otimes,I)$-categories (\cref{thmcoproduct}): by the universal property of $\sqcup$, the fiberwise maps $\varphi_{x,w}$ amount to families of components
	\begin{equation*}
		F_{x,y} \,:\, M(x,y)\longrightarrow N(Fx,Fy), \qquad x,y\in X,
	\end{equation*}
	and the axioms \eqref{functoraxioms} become, summand by summand, the usual identity and composition conditions.
\end{proposition}

\begin{remark}[componentwise data]\label{componentwisedata}
	Over a general rig category, every $\cR$-functor still has underlying \emph{components}
	\begin{equation*}
		F_{x,y} \,\colonequals\, \Big(\, M(x,y) \xrightarrow{\ \iota_y\ } \bigoplus_{y'\in F^{-1}(Fy)} M(x,y') \xrightarrow{\ \varphi_{x,Fy}\ } N(Fx,Fy) \,\Big),
	\end{equation*}
	and these satisfy the conditions that the diagrams of enriched category theory would suggest: the identity triangle $F_{x,x}\circ j_x = j_{Fx}$, and compatibility with the single-path composites \eqref{singlepath},
	\begin{equation*}
	\begin{tikzcd}[row sep=large, column sep=huge]
		M(x,y)\otimes M(y,z) \ar{r}{c_{x,y,z}} \ar{d}[swap]{F_{x,y}\otimes F_{y,z}} & M(x,z) \ar{d}{F_{x,z}} \\
		N(Fx,Fy)\otimes N(Fy,Fz) \ar{r}{c_{Fx,Fy,Fz}} & N(Fx,Fz) .
	\end{tikzcd}
	\end{equation*}
	If $F$ is injective on objects, the components determine $\varphi$, and the multiplication axiom amounts to the commutativity of the \emph{summed} square
	\begin{equation}\label{summedsquare}
	\begin{tikzcd}[row sep=large, column sep=huge]
		\displaystyle\bigoplus_{y\in X} M(x,y)\otimes M(y,z) \ar{r}{\mu^M_{x,z}} \ar{d}[swap]{\text{reindex}\,\circ \bigoplus (F_{x,y}\otimes F_{y,z})} & M(x,z) \ar{d}{F_{x,z}} \\
		\displaystyle\bigoplus_{w\in Y} N(Fx,w)\otimes N(w,Fz) \ar{r}{\mu^N_{Fx,Fz}} & N(Fx,Fz)
	\end{tikzcd}
	\end{equation}
	where the reindexing (a permutation of summands followed by an injection) exists because $F$ is injective.
	Even here the summed square is strictly stronger: the identity components between the two structures of \cref{exmulticomp} respect single paths, but \eqref{summedsquare} would say that the folds agree.
	In any case, the componentwise data makes $U$ functorial.
	Every $\cR$-functor induces an ordinary functor $UF: UM\to UN$ between the underlying categories of \cref{underlyingcat}.
\end{remark}

\begin{remark}[the two flavors of functors]\label{secflavors}
	The squares of \cref{defsquare} take fibers in the second argument of the hom-matrices, and this chirality propagates to functors.
	A \newterm{co-flavored $\cR$-functor} $M\to N$ is a function $F:X\to Y$ together with a \emph{mirror} square (\cref{defmirrorsquare}) along $(F,F)$, i.e.~morphisms
	\begin{equation*}
		\psi_{w,y} \,:\, \bigoplus_{x\in F^{-1}(w)} M(x,y) \longrightarrow N(w,Fy),
		\qquad w\in Y,\ y\in X,
	\end{equation*}
	compatible with units and multiplications; equivalently, a 2-cell $M\circ F^{*}\Rightarrow F^{*}\circ N$ in $\RMat$, for $F^{*}$ the transpose companion.
	Under the transposition of \cref{transposeprop}, which preserves monads, a co-flavored functor is precisely an $\cR^{\mathrm{rev}}$-functor $M^{\mathrm{op}}\to N^{\mathrm{op}}$ between the \newterm{opposite} categories $M^{\mathrm{op}}\colonequals M^{\mathrm{T}}$ (same objects, $M^{\mathrm{op}}(y,x)=M(x,y)$).
	So everything proved above for $\cR$-functors dualizes automatically.
	For braided $\cR$ one has $\cR^{\mathrm{rev}}\simeq\cR$, so opposites are again $\cR$-categories; forming opposites requires a braiding already in enriched category theory.
	Along an \emph{injective} $F$ the two flavors agree.
	The matrix $F^{*}$ is then a conjoint of $F$ (\cref{noconjoints}), and the structure cells $F_{!}\circ M\Rightarrow N\circ F_{!}$ and $M\circ F^{*}\Rightarrow F^{*}\circ N$ determine each other as \emph{mates} under $F_{!}\dashv F^{*}$, compatibly with the axioms.
	For non-injective $F$ over a base where $\oplus$ is not a coproduct, the mate correspondence is obstructed by exactly the missing conjoints (\cref{conjointdichotomy}), and the two flavors can diverge, although they induce the same \emph{type} of componentwise data (\cref{componentwisedata}).
	Over a coproduct base the two flavors agree for every $F$, as in classical enriched category theory, and over the arithmetic rig category they coincide as well.
	By the rigidity of \cref{trivialrplus}, both amount to the condition that $x\,T\,y$ implies $Fx\,S\,Fy$, a finite positive contribution to a fiber sum necessarily being a single diagonal $1$.
	Finally, as in \cref{tautsquares}, the pushforward matrix $F_{\sharp}M\colonequals (F\times F)_{*}M\cong F_{!}\circ M\circ F^{*}$ is the common refinement.
	A 2-cell $\Theta: F_{\sharp}M\Rightarrow N$ induces data of both flavors by composition with the tautological squares, and we call $(F,\Theta)$ a \newterm{two-sided $\cR$-functor} when its induced one-sided squares satisfy the two unit axioms and $\Theta$ is compatible with the multiplications, in the sense that composing the diagonal inclusion $F_{\sharp}(M\circ M)\Rightarrow F_{\sharp}M\circ F_{\sharp}M$ with $\Theta\circ\Theta$ and $\mu^{N}$ agrees with $F_{\sharp}\mu^{M}$ followed by $\Theta$.
\end{remark}

\begin{example}[functors over graphs]\label{exgraphfunctors}
	For $\cat{G}$-categories the two flavors agree. A functor $F$ between their underlying enriched categories lifts to either flavor iff
	\begin{equation*}
		f:x\to y,\quad x\ne y,\quad Fx=Fy \qquad\Longrightarrow\qquad Ff\sim 1_{Fx}.
	\end{equation*}
	Indeed, compare $f$ with $1_x$ in the same fiber (or $1_y$ for the mirror square). Conversely, $Ff$ is then adjacent to every endomorphism by \cref{graphmonads}. This suffices for all edges between summands: of two arrows with common source but different targets at least one is not an endomorphism, and dually. The lift is unique and the axioms hold on vertices.

	For instance, in the path category of a directed graph, declare parallel paths adjacent if at least one is nonempty. This satisfies \cref{graphmonads}. The $\cat{G}$-functors between such categories are exactly the substitutions sending edges to \emph{nonempty} paths: nonempty paths carry loops and identities do not.
\end{example}

\begin{example}[the two flavors can differ]\label{exmultifork}
	Over $\cat{MG}$ take the fork $x\xrightarrow{u}y$, $x\xrightarrow{v}z$ with homs $T$ on the two arms, $I$ on the diagonal and $O$ elsewhere.
	Send $x$ to $0$, both $y,z$ to $1$, and $u,v$ to $p,q$ respectively in the asymmetric $M_A$ of \cref{exmulticomp}.
	This gives a co-flavored functor: for each fixed target at most one arm enters, so the two factorizations of that arm go to the same vertex and the edge between them to its unique loop.

	In the other flavor the map $T\oplus T\to A$ must choose an image for the edge joining $u$ and $v$. In the multiplication square of \eqref{functoraxioms} at $(x,1)$, consider the edges joining the following pairs of paths:
	\begin{equation*}
		(1_x,u)\ \text{ and }\ (v,1_z), \qquad\qquad (1_x,v)\ \text{ and }\ (u,1_y).
	\end{equation*}
	Composing in the fork first sends both to that same edge. But the intermediate objects map to $0$ and $1$, respectively, in each pair, so composing in $M_A$ sends them to $d_{pq}=a$ and $d_{qp}=b$. No choice works.
\end{example}

Let's now turn to natural transformations. Notice that the double category provides the right recipe for the components: a square
\begin{equation*}
\begin{tikzcd}[column sep=large, row sep=large]
	X \ar[r, profunctor, "\delta_X"] \ar[d, functor, "F"'] \ar[dr, phantom, "\scriptstyle\alpha"] & X \ar[d, functor, "G"] \\
	Y \ar[r, profunctor, "N"'] & Y
\end{tikzcd}
\end{equation*}
has components $\bigoplus_{y\in G^{-1}(w)}\delta_X(x,y)\to N(Fx,w)$, which by the support lemma amount exactly to morphisms $I\to N(Fx,Gx)$.

\begin{definition}\label{defnattransf}
	Let $(F,\varphi^F)$ and $(G,\varphi^G)$ be $\cR$-functors $M\to N$.
	A \newterm{natural transformation} $\alpha: F\Rightarrow G$ is a square $\alpha: \delta_X\Rightarrow N$ over $(F,G)$, i.e.~a family
	\begin{equation*}
		\alpha_x \,:\, I \longrightarrow N(Fx,Gx), \qquad x\in X,
	\end{equation*}
	such that the two pastings
	\begin{equation*}
		\mu^N\cdot\big(\alpha\mid\varphi^F\big) \,:\, M\cong\delta_X\circ M\Longrightarrow N\circ N\Longrightarrow N,
		\qquad
		\mu^N\cdot\big(\varphi^G\mid\alpha\big) \,:\, M\cong M\circ\delta_X\Longrightarrow N\circ N\Longrightarrow N,
	\end{equation*}
	both squares over $(F,G)$, agree.
	On each hom $M(x,y)$ this says that applying $F$ and postcomposing with $\alpha_y$ agrees with applying $G$ and precomposing with $\alpha_x$. The full condition can be stronger (\cref{exmultinat}).
\end{definition}

As usual in enriched category theory, single natural transformations don't encode everything ``between'' two functors.
Over the tropical rig category, for instance, an element $I=0\to N(Fx,Gx)$ exists only when $N(Fx,Gx)=0$.
Natural transformations can only witness functors at distance zero.
What we are really after is an \emph{object} $\mathrm{Nat}(F,G)$ of $\cR$ measuring how $F$ and $G$ relate; in the tropical case, a number.
The ``correct'' way, categorically, is to ask what $A\to\mathrm{Nat}(F,G)$ should be for every ``probe'' $A$, and look for a representing object.

\begin{definition}\label{defweighted}
	Let $(F,\varphi^F)$ and $(G,\varphi^G)$ be $\cR$-functors $M\to N$, with $\cR$ braided, and let $A$ be an object of $\cR$; write $A\delta_X$ for the \newterm{scalar matrix} with entry $A$ on the diagonal and $O$ elsewhere.
	An \newterm{$A$-weighted transformation} $F\Rightarrow G$ is a square $\alpha: A\delta_X\Rightarrow N$ over $(F,G)$, i.e.~by the support lemma a family of morphisms
	\begin{equation*}
		\alpha_x \,:\, A \longrightarrow N(Fx,Gx), \qquad x\in X,
	\end{equation*}
	such that the two pastings of \cref{defnattransf}, formed with $A\delta_X$ in place of $\delta_X$,
	\begin{equation*}
		\mu^N\cdot\big(\alpha\mid\varphi^F\big) \,:\, A\delta_X\circ M\Longrightarrow N\circ N\Longrightarrow N,
		\qquad
		\mu^N\cdot\big(\varphi^G\mid\alpha\big) \,:\, M\circ A\delta_X\Longrightarrow N\circ N\Longrightarrow N,
	\end{equation*}
	agree after identifying their domains along the braid cell $M\circ A\delta_X\Rightarrow A\delta_X\circ M$.
	An \newterm{object of natural transformations} $\mathrm{Nat}(F,G)$ is a representing object for these:
	\begin{equation*}
		\cR\big(A,\ \mathrm{Nat}(F,G)\big) \;\cong\; \big\{\text{$A$-weighted transformations } F\Rightarrow G\big\},
		\qquad\text{naturally in }A.
	\end{equation*}
\end{definition}

For $A=I$ the scalar matrix is $\delta_X$ and the braid cell is, modulo unitors, the identity.
The global elements of $\mathrm{Nat}(F,G)$ are exactly the natural transformations of \cref{defnattransf}.

Let us record the components of the two pastings, which is how the condition is checked in practice.
Both are morphisms out of the \emph{whole} fiber sums
\begin{equation*}
	A\otimes S_{x,w}\,,
	\qquad\qquad
	S_{x,w} \,\colonequals\, \bigoplus_{z\in G^{-1}(w)} M(x,z),
	\qquad\qquad x\in X,\ w\in Y,
\end{equation*}
and mind that the comparison is made on the \emph{whole} fiber sums.
The injections are not assumed jointly epic, so agreement on the single summands would be a weaker requirement.
The $\varphi^G$-side pasting is the single-path composite
\begin{equation*}
	A\otimes S_{x,w}
	\;\xrightarrow{\ \alpha_x\otimes\varphi^G_{x,w}\ }\; N(Fx,Gx)\otimes N(Gx,w)
	\;\xrightarrow{\ c^N_{Fx,Gx,w}\ }\; N(Fx,w) ,
\end{equation*}
and the $\varphi^F$-side pasting is the composite
\begin{equation*}
\begin{aligned}
	A\otimes S_{x,w}
	\;\xrightarrow{\ \beta\ }\; S_{x,w}\otimes A
	\;&\cong\; \bigoplus_{z\in G^{-1}(w)} M(x,z)\otimes A
	\;\xrightarrow{\ \bigoplus(1\otimes\alpha_z)\ }\; \bigoplus_{z\in G^{-1}(w)} M(x,z)\otimes N(Fz,w) \\
	&\lhook\joinrel\longrightarrow\; \bigoplus_{y\in X}\, M(x,y)\otimes N(Fy,w)
	\;\cong\; \bigoplus_{v\in Y}\,\Big(\bigoplus_{y\in F^{-1}(v)} M(x,y)\Big)\otimes N(v,w) \\
	&\xrightarrow{\ \bigoplus(\varphi^F_{x,v}\otimes 1)\ }\; \big(N\circ N\big)(Fx,w)
	\;\xrightarrow{\ \mu^N_{Fx,w}\ }\; N(Fx,w) ,
\end{aligned}
\end{equation*}
where each $\alpha_z$ lands in $N(Fz,w)$ because $Gz=w$ on the fiber, the hooked arrow \emph{inserts} the missing summands along the injections (no folds are involved), and the remaining isomorphisms are distributivity and regrouping along the fibers of $F$.

\begin{example}[two functors with the same components]\label{exmultinat}
	Take the one-object $\cat{MG}$-category with hom $H$ on vertices $e,t$, unit $e$, $t^2=t$, a single loop at $t$, none at $e$, and two edges $a,b$ between them.
	In $H\otimes H$, multiplication preserves the edge labels from $(e,e)$ to $(e,t)$ or $(t,e)$, and sends the unique edge from $(e,e)$ to $(t,t)$ to $a$. All other edges go to the loop.
	This is associative: comparing $(e,e,e)$ with a word containing $t$, either bracketing preserves the label for a single $t$ and selects $a$ for two or more.

	Collapse the walking arrow $M_T$ of \cref{exmulticomp} to this object, sending its arrow to $t$. The row map $I\oplus T\to H$ at $0$ can send the edge between summands to either $a$ or $b$.
	Both choices satisfy \eqref{functoraxioms}: writing $u:0\to 1$ for the arrow, the edges from $(1_0,1_0)$ to $(1_0,u)$ and $(u,1_1)$ both give the chosen label, and all remaining edges land in the unique loop.
	The identity components $e,e$ are therefore natural on single paths, since the functors agree on every hom. But by the unit laws the two pastings in \cref{defnattransf} at $0$ are precisely the two different row maps.
\end{example}

\begin{example}\label{exnatfunctors}
	Over thin rig categories the pasting conditions are automatic.
	Over the arithmetic rig category, an $A$-weighted transformation is a bound $A\le N(Fx,Gx)$ for all $x$, so $\mathrm{Nat}(F,G)=\inf_{x\in X} N(Fx,Gx)$; over the tropical rig category, dually, $\mathrm{Nat}(F,G)=\sup_{x\in X} N(Fx,Gx)$: the \emph{uniform distance} between the two functors.
\end{example}

\begin{proposition}\label{endformulafunctors}
	Suppose that $\cR$ is braided and closed (each $-\otimes A$ has a right adjoint $[A,-]$), and has products of size at most $\kappa$ and equalizers. Then $\mathrm{Nat}(F,G)$ exists for all $\cR$-functors $F,G: M\to N$, namely the equalizer
	\begin{equation*}
		\mathrm{Nat}(F,G) \;\cong\; \mathrm{eq}\,\Big(
		\prod_{x\in X}\, N(Fx,Gx)
		\ \rightrightarrows\
		\prod_{(x,w)\in X\times Y}\,\Big[\ \bigoplus_{z\in G^{-1}(w)} M(x,z),\ N(Fx,w)\Big]
		\Big).
	\end{equation*}
\end{proposition}

For $\oplus=\sqcup$ this is the classical end $\End{x\in M} N(Fx,Gx)$, with the caveat that naturality is imposed \emph{fiberwise}.

\begin{proof}
	A family of morphisms $\alpha_x: A\to N(Fx,Gx)$ is the same thing as a single morphism $A\to\prod_{x} N(Fx,Gx)$; and by closedness, morphisms $A\otimes S_{x,w}\to N(Fx,w)$ out of the fiber sums of \cref{defweighted} transpose to morphisms $A\to\big[S_{x,w},\,N(Fx,w)\big]$, along $-\otimes S_{x,w}\dashv[S_{x,w},-]$.
	Under these correspondences, the two componentwise pastings recorded after \cref{defweighted} become composition with two maps into $\prod_{(x,w)}\big[S_{x,w},\, N(Fx,w)\big]$, as follows.
	The $\varphi^G$-side pasting transposes to the map whose component at $(x,w)$ projects onto $N(Fx,Gx)$ and then applies the adjunct of
	\begin{equation*}
		N(Fx,Gx)\otimes S_{x,w}
		\xrightarrow{\ \id\otimes\varphi^G_{x,w}\ } N(Fx,Gx)\otimes N(Gx,w)
		\xrightarrow{\ c^N_{Fx,Gx,w}\ } N(Fx,w) ,
	\end{equation*}
	with $c^N$ the single-path composite \eqref{singlepath}.
	The $\varphi^F$-side pasting transposes to the map whose component at $(x,w)$ is, writing $B\colonequals\prod_{x'} N(Fx',Gx')$, the adjunct of
	\begin{equation*}
		B\otimes S_{x,w}
		\,\longrightarrow\, \bigoplus_{z\in G^{-1}(w)} M(x,z)\otimes N(Fz,Gz)
		\,\lhook\joinrel\longrightarrow\, \bigoplus_{y\in X} M(x,y)\otimes N(Fy,w),
	\end{equation*}
	followed by regrouping along the fibers of $F$, the fiberwise $\varphi^F\otimes\id$, and $\mu^N$, as in the horizontal composition of \cref{doubleconstruction}. Here the first map is infinitary distributivity and the braiding, moving $B$ past each $M(x,z)$ (the compatibility of the braiding with the distributors, \cite[Definition~2.1.29]{johnsonyau2} at the finite stages of \cref{constrinfsum}, matches this with the single braiding of the pasting), followed by the projections $B\to N(Fz,Gz)$; and the hooked arrow inserts the missing summands along the injections, as before.
	So a morphism $A\to\prod_x N(Fx,Gx)$ equalizes the two maps if and only if the corresponding family is an $A$-weighted transformation, and the equalizer represents them, naturally in $A$.
\end{proof}

\section{Presheaves and the Yoneda lemma}\label{presheaves}

Let's now present a version of Yoneda theory for $\cR$-categories, complete with universal properties.
As we will see, thanks to this, our structures behave quite similarly to ordinary enriched categories.

\subsection{Construction}

Recall (\cref{secgraphs}) that matrices into and out of the singleton set $1$ are \emph{row vectors} $P: X\profunto 1$ and \emph{column vectors} $V: 1\profunto X$.
We can now define presheaves and copresheaves on an $\cR$-category as vectors which are {laxly invariant} under the action of $M$, just as in \cref{secgraphs}, but compatibly with identity and composition. 
Equivalently, they are modules (algebras) for the monad $M$ in the bicategory $\RMat$.

Note that, this way, presheaves are not defined as enriched functors into $\cR$ (indeed, $\cR$ might not even be self-enriched). Rather, presheaves and enriched functors are both special cases of the same structure, see \cref{unifiedremark}. Still, universal properties can be defined in terms of them, and there \emph{is} a Yoneda lemma (\cref{yonedathm}).
This reflects how functors are used in category theory for two different purposes, in principle: as \emph{mappings} between categories and as \emph{generalized spaces} or modules over a category (see e.g.~the discussion in \cite{wdiagrams}). Over a general rig category, these two roles come apart: the mappings are the $\cR$-functors of \cref{defrfunctor}, and the generalized spaces are the (co)presheaves.

\begin{definition}\label{defpresheaf}
	Let $(X,M)$ be an $\cR$-category.
	A \newterm{presheaf} on $M$ consists of
	\begin{itemize}
		\item a function $P: X\to\Obj(\cR)$;
		\item for each $x\in X$, a morphism (the \emph{action})
		\begin{equation*}
			p_x \,:\, \bigoplus_{y\in X}\; M(x,y)\otimes P(y) \longrightarrow P(x),
		\end{equation*}
	\end{itemize}
	such that the following \emph{unit} and \emph{action} diagrams commute for all $x$:
	\begin{equation}\label{presheafunit}
	\begin{tikzcd}[column sep=large]
		I\otimes P(x) \ar{r}{\cong} \ar{d}[swap]{j_x\otimes\id} & P(x) \\
		M(x,x)\otimes P(x) \ar[hook]{r}{\iota_x} & \displaystyle\bigoplus_{y} M(x,y)\otimes P(y) \ar{u}[swap]{p_x}
	\end{tikzcd}
	\end{equation}
	\begin{equation}\label{presheafassoc}
	\begin{tikzcd}[column sep=large]
		\displaystyle\bigoplus_{z}\Big(\bigoplus_{y} M(x,y)\otimes M(y,z)\Big)\otimes P(z) \ar{r}{\bigoplus(\mu\otimes\id)} \ar{d}[swap]{\cong} & \displaystyle\bigoplus_{z} M(x,z)\otimes P(z) \ar{dd}{p_x} \\
		\displaystyle\bigoplus_{y} M(x,y)\otimes\Big(\bigoplus_{z} M(y,z)\otimes P(z)\Big) \ar{d}[swap]{\bigoplus(\id\otimes p_y)} & \\
		\displaystyle\bigoplus_{y} M(x,y)\otimes P(y) \ar{r}{p_x} & P(x)
	\end{tikzcd}
	\end{equation}
	where the isomorphisms are the canonical ones of \cref{rigcats}.
	
	Dually, a \newterm{copresheaf} on $M$ is a function $V:X\to\Obj(\cR)$ with actions
	\begin{equation*}
		v_y \,:\, \bigoplus_{x\in X}\; V(x)\otimes M(x,y) \longrightarrow V(y)
	\end{equation*}
	satisfying the analogous conditions.
\end{definition}

In other words, a presheaf is a right module $P: X\profunto 1$ with action $P\circ M\Rightarrow P$, and a copresheaf is a left module $V: 1\profunto X$ with action $M\circ V\Rightarrow V$ (in the composition order of \cref{defmat}).
When $\oplus=\sqcup$ and $\cR$ is braided monoidal closed, these are the usual presheaves $M^\op\to\cR$ and copresheaves $M\to\cR$ of enriched category theory, in module form (the braiding is what forms the opposite category, cf.~\cref{secflavors}).

\begin{remark}[presheaves are not functors]\label{notfunctors}
	Notice that, if $\oplus\neq\sqcup$, presheaves and copresheaves on $M$ are not, in general, functors into the base in the rig sense.
	An $\cR$-functor acts on the fibers of an underlying function (\cref{defrfunctor}), while the action of a presheaf mixes \emph{all} the summands. (See however \cref{unifiedremark} below to see how both fit into a common framework.)
	Now, restricting the action to single paths makes the components $M(x,y)\otimes P(y)\to P(x)$ into an enriched presheaf on the underlying enriched category of \cref{singlepathunits}, in enriched-functor form $M^{\mathrm{op}}\to\cR$ when $\cR$ is braided and closed.
	As usual, the restriction forgets information in general. Over the arithmetic rig category it happens to forget nothing, see \cref{exsubinvariant}.
\end{remark}

\begin{example}[two actions with the same restrictions]\label{exmultiactions}
	On the walking arrow $M_T$ over $\cat{MG}$ take $P(1)=I$ and $P(0)=A$ as in \cref{exmulticomp}.
	Let the action $A\oplus T\to A$ at $0$ fix $A$ and send the vertex of $T$ to $p$. The edge joining $q$ to that vertex can go to either $a$ or $b$.
	Indeed, in \eqref{presheafassoc} on $A\oplus T\oplus T$ both routes send the edges from $q$ to either copy of $T$ to the chosen edge, and the edge between the two copies to the loop at $p$. All other images are forced by the restrictions.
\end{example}

\begin{remark}[common unification]\label{unifiedremark}
	While $\cR$-presheaves are not functors, we have that functors, co-flavored functors, presheaves and copresheaves are all instances of a single pattern, \emph{monad morphisms along a 1-cell} of $\RMat$, in the sense of the formal theory of monads \cite{street-ftm}.
	Given $\cR$-categories $(X,M)$ and $(Y,N)$, such a morphism is a matrix $E$ together with a 2-cell
	\begin{equation*}
		\varphi \,:\, E\circ M \Longrightarrow N\circ E
		\qquad\text{(\emph{lax}, for $E: X\profunto Y$)}
	\end{equation*}
	or
	\begin{equation*}
		\varphi' \,:\, M\circ E' \Longrightarrow E'\circ N
		\qquad\text{(\emph{colax}, for $E': Y\profunto X$)},
	\end{equation*}
	compatible with units and multiplications.
	Writing $\mathbb{I}$ for the one-point $\cR$-category (one object, hom-object $I$), whose unit and multiplication are unitors:
	\begin{itemize}
		\item for $E=F_!$ a companion, lax morphisms are exactly the $\cR$-functors of \cref{defrfunctor};
		\item for $E=P: X\profunto 1$ with target $\mathbb{I}$, the lax axioms specialize to \eqref{presheafunit} and \eqref{presheafassoc}: lax morphisms $M\to\mathbb{I}$ are exactly the presheaves on $M$;
		\item for $E'=F^*$, colax morphisms are exactly the co-flavored functors of \cref{secflavors};
		\item for $E'=V: 1\profunto X$ with source $\mathbb{I}$, colax morphisms $\mathbb{I}\to M$ are exactly the copresheaves on $M$.
	\end{itemize}
	Lax morphisms compose (paste the 2-cells along $E'\circ E$), and so do colax ones; the two chiralities are exchanged by the transposition of \cref{transposeprop}, which is the formal content of ``copresheaves on $M$ are presheaves on $M^{\mathrm{op}}$''.
	They do not mix into a single 1-category, in general.
	In the language of monads in double categories \cite{fgk}, the lax morphisms along companions are the vertical monad maps of $\DMat$, and the general ones are the oppositely oriented analogues of their horizontal (module-like) morphisms.
\end{remark}

\begin{example}[representables]\label{exrepresentable}
	Every object $x_0\in X$ gives a presheaf $M(-,x_0)$, with action
	\begin{equation*}
		\mu_{x,x_0} \,:\, \bigoplus_{y} M(x,y)\otimes M(y,x_0)\longrightarrow M(x,x_0),
	\end{equation*}
	and the axioms \eqref{presheafunit}, \eqref{presheafassoc} are instances of the monad axioms \eqref{unitaxioms}, \eqref{assocaxiom}.
	Dually, $M(x_0,-)$ is a copresheaf.
	So, even over a general rig category, every $\cR$-category has its \emph{representable} (co)presheaves. (One can think of them as the rows and columns of the matrix.)
\end{example}

\begin{example}[short maps]\label{exlipschitz}
	Over the tropical rig category, let $(X,M)$ be a Lawvere metric space.
	A presheaf is a function $P:X\to[0,\infty]$ such that for all $x$
	\begin{equation*}
		\inf_{y}\, \big( M(x,y)+P(y) \big) \;\ge\; P(x),
		\qquad\text{i.e.}\qquad
		P(x) \,\le\, M(x,y) + P(y) \quad\text{for all } y,
	\end{equation*}
	i.e.~exactly a short (1-Lipschitz) function, as in Lawvere's analysis \cite{lawvere-metric}, a ``distance to a virtual point''.
\end{example}

\begin{example}[arithmetic presheaves]\label{exsubinvariant}
	Over the arithmetic rig category, the action morphism is the inequality
	\begin{equation*}
		\sum_{y} M(x,y)\, P(y) \;\le\; P(x),
	\end{equation*}
	which, as we saw in \cref{secgraphs}, is a ``superharmonic'' condition. 
	By \cref{trivialrplus}, $M$ is of the form $\delta_X+\infty T$, where $T$ is the matrix of a transitive relation.
	Now since $M(x,x)\ge 1$ we have 
	\begin{equation*}
		P(x)\;\le\; M(x,x) \, P(x) \;\le \;\sum_{y} M(x,y)\, P(y) \;\le\; P(x),
	\end{equation*}
	i.e.\ equality holds, and $P$ is exactly invariant, or harmonic. 
	The condition becomes 
	\begin{equation*}
		P(x) + \sum_{y:\,xTy}\infty\cdot P(y) = P(x),
	\end{equation*}
	so $P$ is a presheaf if and only if, for every $x$,
	\begin{equation*}
		P(y)>0 \ \text{ for some $y$ with } xTy
		\qquad\Longrightarrow\qquad
		P(x)=\infty .
	\end{equation*}
	That is, a positive value anywhere downstream forces the value $\infty$.
	In particular the zero set of $P$ is an upper set for $T$, and the set where $P=\infty$ is a lower set; but \emph{non-zero finite values are allowed}, exactly at those $x$, necessarily not $T$-related to themselves, all of whose successors carry the value $0$ (the predecessors of such an $x$ then carry $\infty$).
	The representables of \cref{exrepresentable} illustrate this: for $x_0$ not related to itself, $M(-,x_0)$ takes the value $\infty$ on the predecessors of $x_0$ and $0$ elsewhere, except for the finite value $1$ at $x_0$ itself.
\end{example}

Thanks to the fiberwise structure of $\cR$-functors (\cref{defrfunctor}), presheaves are functorial in the category:

\begin{proposition}[restriction]\label{restriction}
	An $\cR$-functor $(F,\varphi): M\to N$ induces a functor\footnote{The symbol $F^{*}$ is also used for the transpose companion matrix of \cref{transposeprop}; the restriction functor is computed by composing with the companion $F_{!}$, as the proof shows, and context hopefully disambiguates.}
	\begin{equation*}
		F^* \,:\, \cat{PSh}(N) \longrightarrow \cat{PSh}(M),
	\end{equation*}
	given on a presheaf $(P,p)$ by $(F^*P)(x) \colonequals P(Fx)$, with action the composite
	\begin{align*}
		\bigoplus_{y\in X} M(x,y)\otimes P(Fy)
		&\;\cong\; \bigoplus_{w\in Y}\Big(\bigoplus_{y\in F^{-1}(w)} M(x,y)\Big)\otimes P(w) \\
		&\;\xrightarrow{\ \bigoplus(\varphi\otimes\id)\ }\; \bigoplus_{w\in Y} N(Fx,w)\otimes P(w)
		\;\xrightarrow{\ p_{Fx}\ }\; P(Fx),
	\end{align*}
	where the first isomorphism groups the summands along the fibers of $F$ (\cref{fubini,infdistr}), and given componentwise on morphisms of presheaves.
\end{proposition}

\begin{proof}[Proof (sketch)]
	In module language, $F^*P = P\circ F_!$, with action induced by $p$ and $\varphi$; the unit and action axioms follow from the compatibilities \eqref{functoraxioms} by pasting in the bicategory $\RMat$ (\cref{matbicat,matcoherence}).
	In the language of \cref{unifiedremark}, this is simply the composition of the lax morphisms $(F_!,\varphi): M\to N$ and $(P,p): N\to\mathbb{I}$.
	Functoriality in $P$ is immediate from the componentwise definition on morphisms.
\end{proof}

Notice that the fiberwise structure of $\varphi$ is exactly what makes the middle map above possible.
With componentwise data alone, the displayed composite would again require folds.
Dually, co-flavored $\cR$-functors restrict \emph{co}presheaves: copresheaves on $M$ are presheaves on the opposite category $M^{\mathrm{op}}$ (\cref{secflavors}).

\subsection{Objects of natural transformations}\label{secnat}

While presheaves are not functors, we can still define morphisms (``natural transformations'') between them, once again using the double-categorical recipe.

\begin{definition}\label{defpresheafmorphism}
	A \newterm{morphism of presheaves} $\alpha: P\to Q$ is a family of morphisms $\alpha_x: P(x)\to Q(x)$ of $\cR$ such that for all $x$ the following square commutes.
	\begin{equation*}
	\begin{tikzcd}[column sep=large]
		\displaystyle\bigoplus_{y} M(x,y)\otimes P(y) \ar{r}{p_x} \ar{d}[swap]{\bigoplus(\id\otimes\alpha_y)} & P(x) \ar{d}{\alpha_x} \\
		\displaystyle\bigoplus_{y} M(x,y)\otimes Q(y) \ar{r}{q_x} & Q(x)
	\end{tikzcd}
	\end{equation*}
	Presheaves on $M$ and their morphisms form a category, which we denote by $\cat{PSh}(M)$; similarly copresheaves form a category $\cat{CoPSh}(M)$.
\end{definition}

As for $\cR$-functors (\cref{defweighted}), we want to upgrade morphisms of presheaves from a \emph{set} to an \emph{object} of $\cR$. We will use the same ideas as for functors, the only new point is that here the weight can be absorbed into the presheaf itself.

\begin{construction}[tensoring of presheaves]\label{pshtensor}
	Let $(P,p)$ be a presheaf on $M$, and let $A$ be an object of $\cR$.
	Then $(P\otimes A)(x) \colonequals P(x)\otimes A$ is again a presheaf, with action
	\begin{equation*}
		\bigoplus_{y} M(x,y)\otimes\big(P(y)\otimes A\big)
		\;\cong\; \Big(\bigoplus_{y} M(x,y)\otimes P(y)\Big)\otimes A
		\;\xrightarrow{\ p_x\otimes A\ }\; P(x)\otimes A .
	\end{equation*}
	(The presheaf axioms follow by pasting in $\RMat$: viewing $A$ as a matrix $1\profunto 1$, we have $P\otimes A = A\circ P$, the displayed action is the whiskering $A\circ p$ composed with the associator, and whiskering preserves the module axioms by the bicategory axioms of $\RMat$ (\cref{matbicat,matcoherence}).)
\end{construction}

\begin{definition}\label{defnatobject}
	Let $P,Q$ be presheaves on $M$.
	An \newterm{object of natural transformations} $\mathrm{Nat}(P,Q)$ is a representing object for morphisms out of the tensorings:
	\begin{equation*}
		\cR\big(A,\ \mathrm{Nat}(P,Q)\big) \;\cong\; \cat{PSh}(M)\big(P\otimes A,\ Q\big)
		\qquad \text{naturally in } A.
	\end{equation*}
\end{definition}

When it exists, its global elements $I\to\mathrm{Nat}(P,Q)$ are exactly the morphisms of presheaves $P\to Q$.

\begin{proposition}[end formula]\label{endformula}
	Suppose that $\cR$ is braided and closed (each $-\otimes A$ has a right adjoint $[A,-]$), and has products of size at most $\kappa$ and equalizers.
	Then $\mathrm{Nat}(P,Q)$ exists for all $P$ and $Q$, namely the equalizer
	\begin{equation*}
		\mathrm{Nat}(P,Q) \;\cong\; \mathrm{eq}\,\Big(
		\prod_{x\in X}\,\big[P(x),\,Q(x)\big]
		\ \rightrightarrows\
		\prod_{x\in X}\,\big[(P\circ M)(x),\,Q(x)\big]
		\Big),
	\end{equation*}
	where $(P\circ M)(x)=\bigoplus_y M(x,y)\otimes P(y)$, the first map precomposes with the action $p_x$ in each component, and the second one is transposed from the composites
	\begin{equation*}
	\begin{aligned}
		\Big(\prod_{x'}\big[P(x'),Q(x')\big]\Big)\otimes (P\circ M)(x)
		&\;\longrightarrow\; \bigoplus_{y}\, M(x,y)\otimes\big[P(y),Q(y)\big]\otimes P(y) \\
		&\;\xrightarrow{\ \bigoplus\,(1\otimes\mathrm{ev})\ }\; \bigoplus_{y}\, M(x,y)\otimes Q(y)
		\;\xrightarrow{\ q_x\ }\; Q(x),
	\end{aligned}
	\end{equation*}
	where the first map is infinitary distributivity and the braiding (to move the product past $M(x,y)$), followed by the projections.
\end{proposition}

\begin{proof}
	Morphisms $\alpha_x: P(x)\otimes A\to Q(x)$ correspond to morphisms $A\to\big[P(x),Q(x)\big]$, by precomposing with the braiding $\beta_{A,P(x)}$ and transposing along $-\otimes P(x)\dashv[P(x),-]$; families of them then correspond to morphisms $A\to\prod_x\big[P(x),Q(x)\big]$.
	Under this correspondence, the two sides of the compatibility square of \cref{defpresheafmorphism} for $\alpha: P\otimes A\to Q$ become the composites of $A\to\prod_x[P(x),Q(x)]$ with the two displayed maps: the side ``act, then apply $\alpha$'' transposes to precomposition with $p_x$, and the side ``apply $\alpha$ on each summand, then act'' transposes to the second map, the compatibility of $\beta$ with the distributors (\cite[Definition~2.1.29]{johnsonyau2}, at the finite stages of \cref{constrinfsum}) matching the entrywise braidings with the braiding past the whole sum; crossing a tensor factor, by contrast, uses the hexagon.
	So presheaf morphisms $P\otimes A\to Q$ correspond to morphisms from $A$ into the equalizer, naturally in $A$.
\end{proof}

\begin{remark}\label{endremark}
	For $\oplus=\sqcup$ and $\cR$ closed symmetric monoidal, this is the usual object of natural transformations of enriched category theory, the end $\int_{x}[P(x),Q(x)]$.
	Notice which structures of $\cR$ are involved, namely products, equalizers, and internal homs; the additive structure appears only through the object $(P\circ M)(x)$ in the codomain of the naturality maps.
\end{remark}

\begin{example}\label{exnatobjects}
	Two instances:
	\begin{enumerate}
		\item Over the arithmetic rig category: internal homs are the \newterm{residuals} $[a,b] = \max\{c : c\cdot a\le b\}$, products are infima, and (the poset being thin) the equalizer condition is vacuous:
		\begin{equation}\label{multconst}
			\mathrm{Nat}(P,Q) \;=\; \inf_{x\in X}\ \big[P(x),\,Q(x)\big],
		\end{equation}
		the \emph{best multiplicative constant} $c$ such that $c\cdot P(x)\le Q(x)$ for all $x$.
		\item Over the tropical rig category: $[a,b]$ is the truncated difference $b\mathbin{\dot-}a$, and products (in the reversed order) are suprema:
		\begin{equation*}
			\mathrm{Nat}(P,Q) \;=\; \sup_{x\in X}\ \big(Q(x)\mathbin{\dot-}P(x)\big),
		\end{equation*}
		the asymmetric sup-distance between short maps, as in Lawvere's treatment of metric spaces \cite{lawvere-metric}.
	\end{enumerate}
\end{example}

The multiplicative constant in \cref{multconst} also suggests that it may be possible to form \emph{projective} spaces of some kind, such as with the Hilbert projective metric \cite{birkhoff1957,lemmensnussbaum}. We leave a detailed exploration of this idea to future work.

\subsection{The Yoneda lemma}\label{secyoneda}

Now comes the main statement of this work, a Yoneda lemma for $\cR$-categories.
Remarkably, it holds in full generality, with no closedness, no completeness, and no assumption that $\oplus$ be a coproduct.

\begin{theorem}[Yoneda lemma]\label{yonedathm}
	Let $(X,M)$ be an $\cR$-category, let $x_0\in X$, and let $(P,p)$ be a presheaf on $M$.
	Then there is a bijection
	\begin{equation*}
		\cat{PSh}(M)\big(M(-,x_0)\otimes A,\ P\big) \;\cong\; \cR\big(A,\ P(x_0)\big),
	\end{equation*}
	natural in $A$ and $P$.
	In other words, the object of natural transformations out of a representable presheaf exists over any $\kappa$-summable rig category, and
	\begin{equation*}
		\mathrm{Nat}\big(M(-,x_0),\ P\big) \;\cong\; P(x_0) .
	\end{equation*}
	In particular, morphisms of presheaves $M(-,x_0)\to P$ correspond to elements $I\to P(x_0)$.
\end{theorem}

\begin{example}[the enriched case]\label{exyonedaenriched}
	For $\oplus=\sqcup$ and $\cR$ closed symmetric monoidal, presheaves are the enriched presheaves $M^{\op}\to\cR$, the $\mathrm{Nat}$ objects are the ends of \cref{endremark}, and \cref{yonedathm} becomes the \emph{strong Yoneda lemma} of enriched category theory \cite{kelly}:
	\begin{equation*}
		\End{x\in M}\ \big[M(x,x_0),\,P(x)\big] \;\cong\; P(x_0) .
	\end{equation*}
	Its global elements ($A=I$) give the weak form, the bijection between natural transformations $M(-,x_0)\Rightarrow P$ and elements $I\to P(x_0)$.
	Note that representability holds even when $\cR$ is not closed and the end formula is unavailable.
\end{example}

\begin{example}[the arithmetic case]\label{exyonedaarithmetic}
	Over the arithmetic rig category, by \cref{exnatobjects} the Yoneda lemma says that for every harmonic function $P$ (\cref{exsubinvariant})
	\begin{equation*}
		\inf_{x\in X}\ \big[M(x,x_0),\,P(x)\big] \;=\; P(x_0) .
	\end{equation*}
	That is, the best constant $c$ such that $c\cdot M(x,x_0)\le P(x)$ for every $x$ is $P(x_0)$ itself.
\end{example}

We will now give two proofs of the Yoneda lemma.
First directly, in parallel with Kelly's. Then, using a free-algebra argument.

\begin{proof}[Proof of \cref{yonedathm}, direct]
	Given $\xi: A\to P(x_0)$, define $\Psi(\xi)$ with components
	\begin{equation*}
		\Psi(\xi)_x \,:\, M(x,x_0)\otimes A \xrightarrow{\ 1\otimes\xi\ } M(x,x_0)\otimes P(x_0) \xrightarrow{\ \iota_{x_0}\ } \bigoplus_y M(x,y)\otimes P(y) \xrightarrow{\ p_x\ } P(x) .
	\end{equation*}
	Given a morphism of presheaves $\alpha: M(-,x_0)\otimes A\to P$, define
	\begin{equation*}
		\Phi(\alpha) \,:\, A \cong I\otimes A \xrightarrow{\ j_{x_0}\otimes 1\ } M(x_0,x_0)\otimes A \xrightarrow{\ \alpha_{x_0}\ } P(x_0) .
	\end{equation*}
	There are three things to check.
	
	\emph{$\Psi(\xi)$ is a morphism of presheaves.}
	Its compatibility square is an equality of morphisms out of $\big(\bigoplus_y M(x,y)\otimes M(y,x_0)\big)\otimes A$.
	It is obtained from the associativity axiom \eqref{presheafassoc} of $P$ by restricting along the injection of the $z=x_0$ summand and precomposing with $\xi$ in the last slot: after commuting $\xi$ and the injections past the canonical isomorphisms (\cref{cannat}, with \cref{infinclusion,infinclusioncompat} governing the restriction along the injection), the restricted axiom reads precisely
	\begin{equation*}
		\Psi(\xi)_x\circ(\mu_{x,x_0}\otimes 1_A) \;=\; p_x\circ\bigoplus_y\big(1\otimes\Psi(\xi)_y\big)\circ(\text{canonical}) .
	\end{equation*}
	
	\emph{$\Phi\Psi=\id$.}
	The composite $\Phi(\Psi(\xi))$ is
	$A \to M(x_0,x_0)\otimes A\to M(x_0,x_0)\otimes P(x_0)\to\bigoplus_y M(x_0,y)\otimes P(y)\to P(x_0)$;
	moving $\xi$ to the front (bifunctoriality) and applying the unit axiom \eqref{presheafunit} of $P$, this is $\xi$.
	
	\emph{$\Psi\Phi=\id$.}
	Let $\alpha: M(-,x_0)\otimes A\to P$ be a morphism.
	By \cref{singlepathunits}, tensored with $A$,
	\begin{equation*}
		\alpha_x \;=\; \alpha_x\circ\Big(\big(c_{x,x_0,x_0}\circ(1\otimes j_{x_0})\big)\otimes 1_A\Big) .
	\end{equation*}
	Expanding $c_{x,x_0,x_0} = \mu_{x,x_0}\circ\iota_{x_0}$, and using the compatibility square of $\alpha$ restricted along the injection $\iota_{x_0}$ (together with naturality of the injections, $O$ being initial, and the restriction calculus of \cref{infinclusion,infinclusioncompat}), the right-hand side becomes
	\begin{equation*}
		p_x\circ\iota_{x_0}\circ\Big(1\otimes\big(\alpha_{x_0}\circ(j_{x_0}\otimes 1_A)\big)\Big)
		\;=\; \Psi\big(\Phi(\alpha)\big)_x .
	\end{equation*}
	
	Naturality in $A$ and $P$ is a routine check.
\end{proof}

\begin{proof}[Proof of \cref{yonedathm}, using free algebras]
	\emph{Step 1: presheaves are algebras.}
	Whiskering on the right makes the assignment $Q\mapsto Q\circ M$ a monad $T$ on the ordinary category $\RMat(X,1)$ of row vectors and 2-cells, with unit and multiplication
	\begin{equation*}
		Q \;\cong\; Q\circ\delta_X \xRightarrow{\ Q\circ\eta\ } Q\circ M,
		\qquad\qquad
		(Q\circ M)\circ M \;\cong\; Q\circ(M\circ M) \xRightarrow{\ Q\circ\mu\ } Q\circ M,
	\end{equation*}
	built from the unit and multiplication of $M$, the unitor, and the associator of $\RMat$.
	The monad axioms for $T$ follow from the monad axioms of $M$ together with the coherence of \cref{matbicat,matcoherence}.
	Comparing with \cref{defpresheaf}, an algebra for $T$ is exactly a presheaf on $M$.
	An algebra structure on a vector $P$ is an action $p: P\circ M\Rightarrow P$, its unit axiom is \eqref{presheafunit}, and its associativity axiom is \eqref{presheafassoc}; algebra morphisms are morphisms of presheaves.
	So $\cat{PSh}(M)$ is the Eilenberg--Moore category of $T$, and, as for any monad on an ordinary category, the free algebra on a vector $V$ is $V\circ M$ with action the whiskered multiplication, giving
	\begin{equation*}
		\cat{PSh}(M)\big(V\circ M,\ P\big) \;\cong\; \RMat(X,1)\big(V,\ P\big),
		\qquad\text{naturally in $V$ and $P$,}
	\end{equation*}
	where $P$ on the right stands for its underlying vector.

	\emph{Step 2: concentrated vectors.}
	For $A$ in $\cR$, write $L_{x_0}A$ for the vector with entry $A$ at $x_0$ and $O$ elsewhere.
	Since $O$ is initial, a 2-cell $L_{x_0}A\Rightarrow V$ is exactly a morphism $A\to V(x_0)$, all its other components being the unique pointings; so $L_{x_0}$ is left adjoint to evaluation at $x_0$,
	\begin{equation*}
		\RMat(X,1)\big(L_{x_0}A,\ V\big) \;\cong\; \cR\big(A,\ V(x_0)\big),
		\qquad\text{naturally in $A$ and $V$.}
	\end{equation*}

	\emph{Step 3: tensored representables are free.}
	By the support lemma and absorption (\cref{collapse}),
	\begin{equation*}
		\big(L_{x_0}A\circ M\big)(x) \;=\; \bigoplus_{y\in X} M(x,y)\otimes (L_{x_0}A)(y) \;\cong\; M(x,x_0)\otimes A ,
	\end{equation*}
	and these collapses identify the free algebra on $L_{x_0}A$ with the tensored representable $M(-,x_0)\otimes A$ of \cref{exrepresentable,pshtensor}.
	Indeed, on each entry both actions are $\mu_{x,x_0}\otimes 1_A$ preceded by a regrouping of the summands; the whiskered multiplication uses the associator of \cref{matbicat}, which the collapses carry to the regrouping of \cref{pshtensor} by \cref{cannat}.

	\emph{Step 4: composing the adjunctions.}
	Chaining Steps 1 to 3,
	\begin{equation*}
		\cat{PSh}(M)\big(M(-,x_0)\otimes A,\ P\big)
		\;\cong\; \RMat(X,1)\big(L_{x_0}A,\ P\big)
		\;\cong\; \cR\big(A,\ P(x_0)\big),
	\end{equation*}
	naturally in $A$ and $P$, with no closedness and no coproducts.
	Unwinding, the composite sends a morphism of presheaves $\alpha$ to the component at $x_0$ of its precomposition with the unit of $T$, i.e.~to
	\begin{equation*}
		A \;\cong\; I\otimes A \;\xrightarrow{\ j_{x_0}\otimes 1\ }\; M(x_0,x_0)\otimes A \;\xrightarrow{\ \alpha_{x_0}\ }\; P(x_0),
	\end{equation*}
	which is exactly the map $\Phi(\alpha)$ of the first proof: the two proofs produce the same bijection.
\end{proof}

\begin{corollary}[Yoneda embedding]\label{yonedacor}
	For all $x_0,x_1\in X$, the object of natural transformations between representables is the hom-object
	\begin{equation*}
		\mathrm{Nat}\big(M(-,x_0),\ M(-,x_1)\big) \;\cong\; M(x_0,x_1),
	\end{equation*}
	and, taking global elements, morphisms between representable presheaves are elements of the hom-objects:
	\begin{equation*}
		\cat{PSh}(M)\big(M(-,x_0),\ M(-,x_1)\big) \;\cong\; \cR\big(I,\ M(x_0,x_1)\big) .
	\end{equation*}
\end{corollary}

\begin{proof}
	Take $P = M(-,x_1)$ in \cref{yonedathm}: the two displayed bijections follow, and the inverse bijection $\Psi$, at $A=I$, sends $u$ exactly to $u_{*}$ (the action of the representable being $\mu$).
	Functoriality of $u\mapsto u_{*}$ is \cref{singlepathunits}.
	The unit law gives $(j_{x_0})_{*}=\mathrm{id}$, and associativity along single paths gives $(v\bullet u)_{*}=v_{*}\circ u_{*}$.
\end{proof}

\begin{example}[Yoneda embedding in the arithmetic case]\label{exarithembedding}
	Over the arithmetic rig category, the representable $M(-,x_0)$ is the \emph{potential of a unit charge} at $x_0$ for the graph $\infty T$, whose path matrix is exactly $M$ by transitivity.
	It is $\infty$ on the predecessors of $x_0$, and (for $x_0$ not related to itself) $1$ at $x_0$ and $0$ elsewhere (\cref{exsubinvariant}).
	The embedding theorem then says that the best constant $c$ such that $c\cdot M(x,x_0)\le M(x,x_1)$ for every $x$ is exactly $M(x_0,x_1)$.
	The constraint at $x=x_0$ cuts $c$ at $M(x_0,x_1)$, and all the other constraints are instances of the composition inequality $M(x,x_0)\cdot M(x_0,x_1)\le M(x,x_1)$, i.e.~of the transitivity of $T$.
	Note what is gained over the weak form: a morphism of presheaves $M(-,x_0)\to M(-,x_1)$ merely exists or not, namely iff $M(x_0,x_1)\ge 1$, iff $x_0=x_1$ or $x_0\,T\,x_1$, while the $\mathrm{Nat}$ object recovers the hom-object on the nose, distinguishing the values $0$, $1$, and $\infty$.
\end{example}

\begin{example}[automata with side information]\label{exsideinfo}
	Over $\cat{G}$ take the walking arrow $M=M_T$ of \cref{exmulticomp}, with $T$ the looped singleton.
	Write $U_X$ for the graph on $X$ with all pairs adjacent, including loops.
	A presheaf consists of graphs $P_0,P_1$ and a function $r:V(P_1)\to V(P_0)$ whose values are adjacent to every vertex of $P_0$, including themselves.
	Indeed the action at $0$ is $(\id,r):P_0\oplus U_{V(P_1)}\to P_0$ since $T\otimes P_1\cong U_{V(P_1)}$, and the axioms hold on vertices.

	The tensored representable $J(G)=M(-,1)\otimes G$ has $P_1=G$, $P_0=U_{V(G)}$ and $r=\id$.
	Let $LP$ have vertex set $V(P_0)$ and edges $(r(u),r(v))$ for $u\sim v$ in $P_1$. Then $L\dashv J\dashv\mathrm{ev}_1$:
	\begin{equation*}
		\cat{PSh}(M)(P,J(G))\cong\cat{G}(LP,G), \qquad
		\cat{PSh}(M)(J(G),P)\cong\cat{G}(G,P_1).
	\end{equation*}
	The second bijection is \cref{yonedathm}. For the first, a map $P\to J(G)$ amounts to a function $f:V(P_0)\to V(G)$ such that $f\circ r:P_1\to G$ preserves adjacency.

	Let $S\subseteq X\times Y$ be the support of a joint distribution on finite sets. The sender sees $x$; the receiver knows $y$ and must recover $x$.
	Take $P_0=U_X$, $P_1$ the graph on $S$ joining distinct pairs with the same $y$ (a disjoint union of cliques, \emph{not} their join), and $r(x,y)=x$.
	Then $LP$ is Witsenhausen's \emph{characteristic graph} \cite{witsenhausen}: distinct inputs are adjacent if and only if they can occur with the same $y$.
	Thus maps $P\to J(G)$ are exactly the zero-error encoders for one use of a channel with distinguishability graph $G$ \cite{nayaktuncelrose}.

	For a noiseless alphabet of size $m$, $G=K_m$. The least $m$ admitting $P\to J(K_m)$ is the chromatic number $\chi(LP)$.
	Conversely, by Yoneda the largest $m$ admitting $J(K_m)\to P$ is $\omega(P_1)=\max_y|\{x:(x,y)\in S\}|$, the alphabet size needed if the sender also knows $y$.
	Let $y$ range over the edges of a six-cycle or of two disjoint triangles, with $x$ an endpoint. The graphs $P_0,P_1$ agree up to isomorphism, but changing $r$ changes $\chi(LP)$ from $2$ to $3$.

	Over $\cat{MG}$ the same adjunctions hold, but $LP$ now keeps \emph{all} edges of $P_1$, changing only their endpoints along $r$.
	Here $r$ is the action on vertices. Since $T\otimes G$ still has exactly one edge per pair, compatibility at $0$ need only be checked on vertices. Thus a map $P\to J(G)$ amounts to a vertex function $f:V(P_0)\to V(G)$ and a multigraph map $P_1\to G$ over $f\circ r$.
	Thus for the source above, distinct $x,x'$ have one edge for \emph{each} $y$ compatible with both. Forgetting these witnesses recovers the characteristic graph, and for channels without parallel edges the encoders are unchanged.
\end{example}

\subsection{First universal properties}\label{secuniversal}

Now that we have a Yoneda lemma, we can define universal properties as usual via representability of presheaves.
In this subsection and the two that follow, we record the basic notions and some first examples, leaving their systematic study for future work.

\begin{definition}
	Let $M$ be an $\cR$-category and $x$ an object of $M$. A \newterm{universal property} for $x$ is a presheaf $P$ on $M$ together with an isomorphism of presheaves $M(-,x)\cong P$.
\end{definition}

A first example is given by adjunctions, which we can define for all $\cR$-categories.

\begin{definition}\label{defadjunction}
	Let $F: M\to N$ be an $\cR$-functor and $y\in Y$.
	A \newterm{universal arrow} from $F$ to $y$ is a representation of the presheaf $F^*N(-,y)$, i.e.~an object $x_y\in X$ and an isomorphism of presheaves $M(-,x_y)\cong F^*N(-,y)$.
	A \newterm{right adjoint} of $F$ is a function $G: Y\to X$ together with an isomorphism
	\begin{equation*}
		G^{*}\circ M \;\cong\; N\circ F_{!}
	\end{equation*}
	of right $M$-modules $X\profunto Y$.
\end{definition}

\begin{remark}[adjoints are co-flavored]\label{adjflavor}
	The adjoint $G$ goes in the co-flavored direction of \cref{secflavors}: transporting the left $N$-action of $N\circ F_{!}$ along the isomorphism and precomposing with the unit of $M$ gives a cell
	\begin{equation*}
		\gamma \,:\, N\circ G^{*} \;\cong\; N\circ G^{*}\circ\,\delta_X \Longrightarrow N\circ G^{*}\circ M \;\cong\; N\circ N\circ F_{!} \Longrightarrow N\circ F_{!} \;\cong\; G^{*}\circ M ,
	\end{equation*}
	and this makes $G$ a co-flavored $\cR$-functor $N\to M$, over every base.
\end{remark}

Over the tropical rig category, these are the adjunctions (Galois connections) between Lawvere metric spaces.
Over the arithmetic rig category, a universal arrow is an \emph{equality of cones}, $M(x,x_y)=N(Fx,y)$ for all $x$, a Galois-connection condition for the underlying preorders, refined by a quantitative part (cf.\ the weak/strict distinction of \cref{arithcolimits} below).

\subsection{Weighted colimits}\label{secwcolimits}

Let's now look at weighted colimits. As in traditional enrichments, we will present both an \emph{ordinary} and a \emph{strong} version, similarly to the case of natural transformations.

Throughout, the chirality of \cref{secflavors} appears.
For an $\cR$-functor $D: M\to N$ and $y\in Y$, restriction makes $N(D-,y)$ a presheaf on $M$ (\cref{restriction}), so \emph{presheaf} weights pair with \emph{flavored} functors to give \emph{colimits}; dually, $N(y,D-)$ is a copresheaf when $D$ is co-flavored, so copresheaf weights pair with co-flavored functors to give limits.
We spell out the colimit case.

\begin{definition}\label{defwcolimit}
	Let $D: M\to N$ be an $\cR$-functor and let $W$ be a presheaf on $M$ (the \newterm{weight}).
	An \newterm{ordinary $W$-weighted colimit} of $D$ is an object $c\in Y$ together with bijections
	\begin{equation*}
		UN(c,y) \;=\; \cR\big(I,\ N(c,y)\big) \;\cong\; \cat{PSh}(M)\big(W,\ D^*N(-,y)\big),
	\end{equation*}
	natural in $y\in UN$ (the underlying category of \cref{underlyingcat}).

	A \newterm{strong $W$-weighted colimit} of $D$ is an object $c\in Y$ together with a \newterm{universal cocone}: a morphism of presheaves $\lambda: W\to D^{*}N(-,c)$ such that, for every object $A$ of $\cR$ and every $y\in Y$, the induced comparison map
	\begin{equation*}
		\cR\big(A,\ N(c,y)\big) \longrightarrow \cat{PSh}(M)\big(W\otimes A,\ D^*N(-,y)\big),
		\qquad
		u \longmapsto \Big(\, c^{N}_{Dx,\,c,\,y}\circ(\lambda_x\otimes u) \,\Big)_{x\in X} ,
	\end{equation*}
	is a bijection, natural in $A$ and $y$.
\end{definition}

\begin{remark}
	For strong weighted colimits, naturality in $A$ exhibits $N(c,y)$ as the object of natural transformations $\mathrm{Nat}\big(W,\, D^*N(-,y)\big)$ of \cref{defnatobject}; a universal cocone asks, in addition, that a single $\lambda$ implements all of these representations at once. 
	(Over a symmetric monoidal closed coproduct base, this presentation of weighted colimits by a unit cocone is \cite[\S3.1, (3.5)--(3.6)]{kelly}.)
\end{remark}

Taking $A=I$, every strong colimit is an ordinary one, with the same cocone. The converse fails:

\begin{example}[ordinary does not imply strong]\label{exordstrong}
	Here are two situations in both of which an ordinary colimit exists while a strong one does not.
	\begin{enumerate}
		\item Over the arithmetic rig category, let $M=N=\delta_{\{*\}}$, let $D$ be the identity, and let $W(*)=\tfrac12$.
		Then $*$ is an ordinary $W$-colimit.
		At the only object $y=*$, both $1\le 1$ and $\tfrac12\le 1$ hold, so both sides of the bijection are singletons, and naturality is automatic.
		At the probe $A=2$, however, the strong condition compares $\cR(2,1)=\varnothing$ with the singleton $\cR\big(\tfrac12\cdot 2,\ 1\big)$; since there is no other candidate for $c$, no strong $W$-colimit exists.
		\item Over the tropical rig category, let $N$ be the metric space $\{a,b\}$ with $d(a,b)=d(b,a)=2$, let $D$ select $a$, and let the weight be the radius $W=1$.
		The closed ball $\bar B(a;1)=\{a\}$ is the zero-distance set of $a$, so $a$ is an ordinary colimit; the strong condition instead prescribes the whole distance function $d(c,y)=d(a,y)\mathbin{\dot-}1$, whose value at $b$ is $1$, attained by no point.
	\end{enumerate}
\end{example}

Let's now give a complete characterization of weighted colimits (of both kinds) over the arithmetic rig category.
First a structural check, a version of the classical ``Yoneda reduction'', or ``co-Yoneda lemma''.

\begin{proposition}[representable weights evaluate]\label{repweights}
	For every $\cR$-functor $D: M\to N$ and $x_0\in X$, the strong $M(-,x_0)$-weighted colimit of $D$ exists and is $Dx_0$.
\end{proposition}

\begin{proof}
	Take $c=Dx_0$, and let $\lambda: M(-,x_0)\to D^{*}N(-,Dx_0)$ be the cocone whose components are the components $D_{x,x_0}$ of \cref{componentwisedata}: it is a morphism of presheaves, corresponding to the element $j_{Dx_0}$ under \cref{yonedathm}.
	Unwinding the restriction formula of \cref{restriction} along the injection of the summand $x_0$ shows that the comparison induced by $\lambda$, for the presheaf $D^{*}N(-,y)$, is precisely the inverse bijection $\Psi$ in the first proof of \cref{yonedathm}: so it is bijective for every $A$ and $y$.
\end{proof}

Let's now start with our characterization.

\begin{proposition}[arithmetic ordinary colimits]\label{arithcolimits}
	Let $M=\delta_X+\infty T$ and $N=\delta_Y+\infty S$ be arithmetic $\cR$-categories, let $D: M\to N$ be an $\cR$-functor, and let $W$ be a weight on $M$; write $c\le_S y$ for ``$c=y$ or $c\,S\,y$''.
	Then the set of \newterm{$W$-cocones}
	\begin{equation*}
		\mathrm{Cone}_W \;\colonequals\; \big\{\, y\in Y \,:\, W(x)\le N(Dx,y) \ \text{for all}\ x\in X \,\big\}
	\end{equation*}
	is an up-set for $\le_S$, and the ordinary $W$-weighted colimits of $D$ are exactly its minima.
	Moreover, membership in $\mathrm{Cone}_W$ sees only the trichotomy $W(x)=0$, $0<W(x)\le 1$, $W(x)>1$:
	\begin{equation*}
		y\in\mathrm{Cone}_W
		\qquad\iff\qquad
		\begin{cases}
			Dx\le_S y & \text{for all $x$ with } 0<W(x)\le 1,\\[2pt]
			N(Dx,y)=\infty & \text{for all $x$ with } W(x)>1,
		\end{cases}
	\end{equation*}
	where the second alternative means: $Dx\,S\,y$, or $Dx=y$ with $y\,S\,y$.
\end{proposition}

\begin{proof}
	The arithmetic rig category is thin, so both sides of the ordinary bijection in \cref{defwcolimit} are subsingletons, and naturality is automatic.
	The left-hand side is inhabited precisely when $c\le_S y$, and the right-hand side precisely when $W(x)\le N(Dx,y)$ for all $x$.
	So $c$ is an ordinary $W$-weighted colimit if and only if $\{y : c\le_S y\}=\mathrm{Cone}_W$.
	Now $\mathrm{Cone}_W$ is an up-set, by the composition inequality $N(Dx,y)\cdot N(y,y')\le N(Dx,y')$, and for an up-set $U$, the condition $\{y: c\le_S y\}=U$ says exactly that $c\in U$ and $c\le_S y$ for every $y\in U$, i.e.~that $c$ is a minimum of $U$.
	The trichotomy is immediate from $N(Dx,y)\in\{0,1,\infty\}$.
\end{proof}

Recall moreover from \cref{exsubinvariant} what a weight can look like: its support is a down-set for $T$, it is $\infty$ on every predecessor of the support, and finite positive values occur only on the \emph{top layer} of the support, the points with no successors in it.
So a weight amounts to a down-set with a \emph{strict core} ($W>1$) and a \emph{weak top layer} ($0<W\le 1$), and its ordinary colimit is the least upper bound of the diagram, \emph{strict} over the core and \emph{weak} over the top layer.
Dually, copresheaf weights are $\infty$ on the successors of their up-set supports, and give ordinary weighted \emph{limits}, namely greatest lower bounds, again weak or strict.

\begin{proposition}[arithmetic strong colimits]\label{arithstrong}
	In the situation of \cref{arithcolimits}, set
	\begin{equation*}
		H_W(y) \;\colonequals\; \inf_{x\in X}\ \big[\,W(x),\ N(Dx,y)\,\big] ,
	\end{equation*}
	the object of natural transformations $\mathrm{Nat}\big(W,\ D^{*}N(-,y)\big)$ of \cref{exnatobjects}.
	Then $c$ is a strong $W$-weighted colimit of $D$ if and only if
	\begin{equation*}
		N(c,y) \;=\; H_W(y) \qquad \text{for every } y\in Y .
	\end{equation*}
	Explicitly: $H_W(y)=0$ if some $x$ with $W(x)>0$ has $N(Dx,y)=0$; otherwise
	\begin{equation*}
		H_W(y) \;=\; \frac{1}{\,\sup\{\,W(x) \,:\, N(Dx,y)=1\,\}\,}\ ,
	\end{equation*}
	with the conventions $\sup\varnothing=0$, $1/0=\infty$, and $1/\infty=0$.
	In particular, $y\in\mathrm{Cone}_W$ if and only if $H_W(y)\ge 1$.
	(Note that the ordinary notion sees of $H_W$ only this threshold.)
\end{proposition}

\begin{proof}
	The base is thin, so all the hom-sets involved are subsingletons.
	A cocone, unique if it exists, is the family of inequalities $W(x)\le N(Dx,c)$, and the comparison maps of \cref{defwcolimit} are bijections precisely when their two sides are inhabited together.
	The left-hand side is inhabited precisely when $A\le N(c,y)$, and the right-hand side precisely when $W(x)\,A\le N(Dx,y)$ for all $x$, i.e.~when $A\le H_W(y)$.
	So $c$ is a strong colimit if and only if $N(c,y)$ and $H_W(y)$ have the same lower bounds for every $y$, i.e.~are equal; and when they are, the cocone does exist, since $H_W(c)=N(c,c)\ge 1$.
	For the explicit form, entries $N(Dx,y)=\infty$ impose no constraint, an entry $N(Dx,y)=1$ contributes $[W(x),1]=1/W(x)$, and an entry $N(Dx,y)=0$ contributes $0$ unless $W(x)=0$.
	For the last claim, $y\in\mathrm{Cone}_W$ iff $W(x)\le N(Dx,y)$ for all $x$, iff $1\le H_W(y)$.
\end{proof}

\begin{example}[joins, successors, strict suprema]\label{exarithcolimits}
	Let's see three instances of the colimits in \cref{arithcolimits,arithstrong}.
	\begin{enumerate}
		\item For $T$ and $S$ reflexive (honest preorders), every hom is $0$ or $\infty$, weak and strict coincide, and weights take only the values $0$ and $\infty$.
		The $W$-colimit is the \emph{join} of the $Dx$ over the support of $W$, as in classical order theory.
		Here ordinary and strong agree; $H_W$ takes only the values $0$ and $\infty$, and equals the row $N(c,-)$ of the join.
		\item Over $(\mathbb{N},<)$, with $D$ the identity, the weights supported on $\{0,\dots,k\}$ are $\infty$ below $k$, with a free value at $k$.
		If $0<W(k)\le 1$, the ordinary colimit is $k$ itself, and for $W(k)=1$ the weight is representable and the colimit is strong (\cref{repweights}); if $W(k)>1$, the ordinary colimit is the \emph{successor} $k+1$.
		The successor is an ordinary colimit only.
		We have $H_W(k+1)=\infty$ while $N(k+1,k+1)=1$, so by \cref{arithstrong} no strong colimit exists (and for $0<W(k)<1$ none exists either, since $H_W(k)=1/W(k)$ is neither $0$, $1$, nor $\infty$).
		\item On a set of ordinals $(a_i)$ with the strict order, with $D$ the inclusion into an ordinal containing $\sup_i(a_i+1)$, the weight constantly $\infty$ computes the \emph{strict supremum} $\sup^{+}_i a_i = \sup_i\,(a_i+1)$ of ordinal arithmetic, the least ordinal strictly above all the $a_i$; again an ordinary colimit only, by the same computation.
	\end{enumerate}
\end{example}

\subsection{Absolute weights}\label{secabsolute}

We conclude this section by looking at absolute weights, and characterizing the ones of arithmetic categories. 

\begin{definition}\label{defabsolute}
	An $\cR$-functor $F: N\to N'$ \newterm{preserves} a strong colimit $(c,\lambda)$ of $D: M\to N$ when the transported cocone, with components $F_{Dx,c}\circ\lambda_x$ (\cref{componentwisedata}), exhibits $Fc$ as a strong $W$-weighted colimit of $FD$.
	
	A weight $W$ on $M$ is \newterm{absolute} if every existing strong colimit weighted by $W$ is preserved by every $\cR$-functor out of its codomain.
\end{definition}

Over the tropical rig category, absolute weights are what gives Cauchy completeness in the metric sense (hence the name).
Over the arithmetic rig category we can determine the absolute weights exactly. Recall from \cref{secflavors} that an arithmetic $\cR$-functor is precisely a function preserving the transitive relation, loops included.

\begin{theorem}[arithmetic absolute weights]\label{arithabsolute}
	Let $M=\delta_X+\infty\cdot T$ be an arithmetic $\cR$-category.
	The absolute weights on $M$ are exactly the finite positive rescalings of representables,
	\begin{equation*}
		W \;=\; r\, M(-,s),
		\qquad\quad s\in X,
		\qquad 0<r<\infty .
	\end{equation*}
\end{theorem}

\begin{proof}
	\emph{The listed weights are absolute.}
	For $W=r\,M(-,s)$ and $D: M\to N=\delta_Y+\infty\cdot S$, the comparison object of \cref{arithstrong} is
	\begin{equation*}
		H_W(y) \;=\; \inf_{x}\,\big[\,r\,M(x,s),\ N(Dx,y)\,\big]
		\;=\; \Big[\,r,\ \inf_{x}\big[M(x,s),\ N(Dx,y)\big]\,\Big]
		\;=\; \big[\,r,\ N(Ds,y)\,\big],
	\end{equation*}
	by the exponential law $[ra,b]=[r,[a,b]]$ for \emph{residuals} (see \cref{exnatobjects}) together with the fact that $[r,-]$, being a right adjoint, preserves infima, and then by the Yoneda lemma, in the form of \cref{exyonedaarithmetic} applied to the presheaf $D^{*}N(-,y)$.
	Call an element \emph{looped} if $M(x,x)=\infty$.
	If $s$ is looped, so is $Ds$; a looped point has only zero and infinite outgoing homs, so $H_W=N(Ds,-)$ and the colimit is $Ds$; the same computation applies after every functor, functors preserving loops.
	If $s$ is not looped and $r=1$, again $H_W=N(Ds,-)$, with colimit $Ds$, preserved for the same reason.
	If $s$ is not looped and $r\neq1$, then when $Ds$ is looped the previous case applies verbatim, and when $Ds$ is not looped, $H_W(Ds)=[r,1]=1/r$ is not a hom-value, no strong colimit exists, and there is nothing to preserve.
	Finally, these computations cover every representative.
	Two strong colimits for the same data have equal rows, hence are isomorphic in the underlying category $UN$; functors preserve such isomorphisms (\cref{componentwisedata}), and isomorphic objects of $UN$ have equal rows by the composition inequality, so preservation of the representative $Ds$ gives preservation of them all.

	\emph{Necessity.}
	Let $W$ be absolute with support $U=\{x : W(x)>0\}$.
	First, $U$ must have a greatest element for the reflexive closure $\le_T$.
	Otherwise, let $Y$ be the reflexive poset of subsets $\{\,U\cap\mathord{\downarrow}x : x\in X\,\}\cup\{U\}$, ordered by inclusion, and let $D(x)=U\cap\mathord{\downarrow}x$.
	This preserves $T$, and $H_W$ is $\infty$ exactly on the supersets of $\bigcup_{s\in U}D(s)=U$, i.e.~it is the row of $U$, so $U$ is a strong colimit of $D$.
	Each $D(s)$, for $s$ in the support $U$, is a proper subset of $U$, so the monotone map $F$ to the reflexive two-point chain sending only $U$ to $1$ is a functor which does not preserve the colimit.
	Indeed $(FD)(s)=0$ for every $s\in U$, the remaining indices have weight zero and impose no constraint, so the transported comparison object is constantly $\infty$, the row of $0$, while $F$ sends the chosen colimit $U$ to $1$.
	Let then $s$ be a greatest element of $U$, so that $U=\mathord{\downarrow}s$ and, by \cref{exsubinvariant}, $W=\infty$ on $U\setminus\{s\}$.
	If $s$ is looped, then also $W(s)=\infty$, and $W=M(-,s)$.
	If $s$ is not looped and $W(s)<\infty$, then $W=W(s)\,M(-,s)$.
	The one remaining case, $W(s)=\infty$ with $s$ not looped, is not absolute.
	Map into the chain $a<b<c$ with loops at $a$ and $c$ only, sending $U\setminus\{s\}$ to $a$, the point $s$ to $b$, and the complement of $U$ to $c$ (a functor, by downward closure of $U$ and $s\,\centernot T\,s$); then $H_W=(0,0,\infty)=N(c,-)$, only the support constraining as before, so $c$ is a strong colimit, and the functor to the reflexive two-point chain sending $a,b$ to $0$ and $c$ to $1$ destroys it, as before.
\end{proof}

\begin{remark}\label{absoluteremark}
	In particular, an arithmetic $\cR$-category admits all absolute-weighted colimits if and only if every point is looped.
	Testing the weight on $\delta_1$ with $W(\ast)=2$ against the diagram $\delta_1\to N$ that selects an unlooped point $y$ leaves $H_W(y)=\tfrac12$, not a hom-value.
	Adjoining the missing loops is a reflection, but it changes the diagonal homs from $1$ to $\infty$. In other words, \emph{Cauchy completion is not a fully faithful embedding.}
	(Further work will be needed to fully understand this phenomenon.)
\end{remark}

\appendix

\section{Coherence details}\label{appcoherence}

Throughout this appendix, $\cR$ is a $\kappa$-summable rig category; in particular it is semicocartesian (\cref{oinitial}), so for every object $A$ there is exactly one morphism $\pt_A: O\to A$.
(The only exceptions are \cref{finitedouble,exnoninitialmonads} at the very end, which concern arbitrary tight bases.)
Call an object \newterm{null} if it is isomorphic to $O$ (remember that $O$ is chosen algebraically). Null objects are initial as well, so {any two parallel morphisms out of a null object are equal}.
By absorption and the unitors, any iterated sum of null objects, and any multiplication with a null factor, is null.
This seemingly simple remark helps considerably in what follows.

\subsection{Finite inclusion maps}\label{apptransitions}

\begin{definition}\label{definclusiontype}
	Let $F$ and $G$ be finite sets, $\iota: F\into G$ an injection, $(A_i)_{i\in F}$ and $(B_j)_{j\in G}$ families of objects, and $(f_i: A_i\to B_{\iota(i)})_{i\in F}$ a family of morphisms.
	A morphism $\bigoplus_{i\in F}A_i \to \bigoplus_{j\in G}B_j$ is of \newterm{inclusion type} (relative to $\iota$ and $(f_i)$) if it is a composite
	\begin{equation*}
		\bigoplus_{i\in F} A_i
		\xrightarrow{\ \cong\ } \Big(\bigoplus_{i\in F} A_i\Big)\oplus O
		\xrightarrow{\ \left(\bigoplus_i f_i\right)\,\oplus\, u\ } \Big(\bigoplus_{i\in F} B_{\iota(i)}\Big)\oplus\Big(\bigoplus_{j\notin \iota(F)} B_j\Big)
		\xrightarrow{\ \cong\ } \bigoplus_{j\in G} B_j
	\end{equation*}
	where $u$ is a morphism out of $O$, and the unlabeled maps are coherence isomorphisms of the symmetric monoidal category $(\cR,\oplus,O)$ which match the indexing (the first is a unitor, and the second realizes $\iota$ on the index sets without permuting summands with the same index).
\end{definition}

\begin{lemma}[uniqueness principle]\label{uniquenessprinciple}
	In the situation of \cref{definclusiontype}:
	\begin{enumerate}
		\item there is exactly one inclusion-type morphism relative to $\iota$ and $(f_i)$, which we denote by $t_{\iota}[f]$;
		\item $t_{\iota}[g]\circ t_{\iota'}[f] = t_{\iota\circ\iota'}[g\circ f]$ for composable data, and $t_{\id}[\id]=\id$.
	\end{enumerate}
\end{lemma}

\begin{proof}
	(i) The morphism $u$ is unique because $O$ is initial.
	Any two coherence isomorphisms of $(\cR,\oplus,O)$ between the same unbiased sums which match the indexing in the same way are equal.
	By the coherence theorem for symmetric monoidal categories \cite[Chapter~XI]{maclane}, parallel canonical morphisms agree as soon as they induce the same permutation of the formal summands.
	Different choices of intermediate bracketing are identified by naturality of the coherence isomorphisms.
	
	(ii) Using naturality of the coherence isomorphisms and bifunctoriality of $\oplus$, the composite $t_{\iota}[g]\circ t_{\iota'}[f]$ rearranges into the displayed form of \cref{definclusiontype} relative to $\iota\circ\iota'$, with middle map $\left(\bigoplus (g\circ f)\right)\oplus u$ for \emph{some} $u$ out of $O$; by (i) it equals $t_{\iota\circ\iota'}[g\circ f]$.
	The claim about identities is immediate from (i).
\end{proof}

\begin{corollary}\label{transitionfunctor}
	For every family $(A_i)_{i\in S}$, the assignment $F\mapsto \bigoplus_{i\in F}A_i$, with transition maps the inclusion-type morphisms $t_{F\subseteq G}[\id]$, is a functor $\Pfin(S)\to\cR$, natural in the family.
	In particular, \cref{constrinfsum} is well posed, and its transition maps agree with the ones used in the support lemma (\cref{collapse}).
\end{corollary}

\subsection{Generalized associativity: proof of \texorpdfstring{\cref{fubini}}{generalized associativity}}\label{appfubini}

Let $S=\bigsqcup_{t\in T}S_t$ be a partition and $(A_s)_{s\in S}$ a family.
Write $D:\Pfin(S)\to\cR$ for the defining diagram of $\bigoplus_S A_s$ (\cref{transitionfunctor}).

\begin{proof}[Proof of \cref{fubini}]
	\emph{Step 1: finite sums of filtered colimits.}
	For a finite set $T_0$ and filtered diagrams $D_t: J_t\to \cR$ of size at most $\kappa$ ($t\in T_0$), the canonical comparison
	\begin{equation*}
		\colim_{(j_t)\,\in\,\prod_t J_t}\; \bigoplus_{t\in T_0} D_t(j_t) \longrightarrow \bigoplus_{t\in T_0}\;\colim_{J_t} D_t
	\end{equation*}
	is an isomorphism, by induction on $|T_0|$, using that $\oplus$ preserves filtered colimits in each variable, and that a finite product of filtered categories is filtered, of size at most $\kappa$ again.
	
	\emph{Step 2: the finite case.}
	Let $T$ be finite.
	Consider the poset $P \colonequals \prod_{t\in T} \Pfin(S_t)$ and the monotone map $q: P\to\Pfin(S)$, $(F_t)_t\mapsto \bigsqcup_t F_t$.
	For each $(F_t)\in P$, finite associativity gives an index-preserving coherence isomorphism
	\begin{equation*}
		c_{(F_t)} \,:\, \bigoplus_{t\in T}\,\bigoplus_{s\in F_t} A_s \;\xrightarrow{\ \cong\ }\; \bigoplus_{s\in \bigsqcup_t F_t} A_s \;=\; (D\circ q)\big((F_t)\big).
	\end{equation*}
	These are natural with respect to the transition maps.
	In each naturality square, both composites are inclusion-type morphisms relative to the same injection and the identity family, so they agree by the uniqueness principle (\cref{uniquenessprinciple}).
	Moreover $q$ is final.
	For $G\in\Pfin(S)$, the comma poset $\{(F_t): G\subseteq \bigsqcup_t F_t\}$ is nonempty (take $F_t = G\cap S_t$) and directed, hence connected.
	Therefore
	\begin{equation*}
		\bigoplus_{t\in T}\,\bigoplus_{s\in S_t} A_s
		\;\underset{\text{Step 1}}{\cong}\; \colim_{P}\, \bigoplus_{t}\bigoplus_{F_t} A_s
		\;\underset{c}{\cong}\; \colim_{P}\, (D\circ q)
		\;\underset{q \text{ final}}{\cong}\; \colim_{\Pfin(S)} D
		\;=\; \bigoplus_{s\in S} A_s .
	\end{equation*}
	
	\emph{Step 3: the general case.}
	For arbitrary $T$, let $\widetilde{P}$ be the poset of pairs $\big(T_0, (F_t)_{t\in T_0}\big)$ with $T_0\in\Pfin(T)$ and $F_t\in\Pfin(S_t)$, ordered by containment in both components, a block newly added to $T_0$ entering with the empty inner set, i.e.~as a null summand; it is the Grothendieck construction of the diagram of posets $T_0\mapsto \prod_{t\in T_0}\Pfin(S_t)$, so colimits over $\widetilde{P}$ compute the corresponding iterated colimits.
	Then, combining the definition of the outer sum, Step 1 applied to each $T_0$, the stage-wise isomorphisms $c$ (natural by \cref{uniquenessprinciple}), and the finality of $\widetilde{q}: (T_0,(F_t))\mapsto\bigsqcup_{t\in T_0}F_t$ (same comma-poset argument as in Step 2),
	\begin{equation*}
		\bigoplus_{t\in T}\,\bigoplus_{s\in S_t} A_s
		\;\cong\; \colim_{T_0\in\Pfin(T)}\;\colim_{(F_t)}\; \bigoplus_{t\in T_0}\bigoplus_{F_t} A_s
		\;\cong\; \colim_{\widetilde{P}}\,(D\circ\widetilde{q})
		\;\cong\; \colim_{\Pfin(S)} D
		\;=\; \bigoplus_{s\in S} A_s .
	\end{equation*}
	
	\emph{Step 4: compatibility with refinements.}
	Let $T=\bigsqcup_{r\in R} T_r$ be a decomposition of the index set, and set $S_r\colonequals\bigsqcup_{t\in T_r}S_t$.
	The claim is that the two composites
	\begin{equation*}
		\bigoplus_{r\in R}\,\bigoplus_{t\in T_r}\,\bigoplus_{s\in S_t} A_s
		\;\longrightarrow\;
		\bigoplus_{s\in S} A_s ,
	\end{equation*}
	one passing through $\bigoplus_{t\in T}\bigoplus_{s\in S_t}A_s$ and one through $\bigoplus_{r\in R}\bigoplus_{s\in S_r}A_s$, agree.
	All the comparison isomorphisms involved are constructed, as above, as colimits of stage-wise finite coherence maps, and all the functors involved preserve filtered colimits; hence both composites are compatible with the directed family of \emph{common} stages, indexed by finite subsets $R_0\subseteq R$, $T^0_r\subseteq T_r$, and $F_t\subseteq S_t$.
	On such a stage, both composites restrict to canonical isomorphisms
	\begin{equation*}
		\bigoplus_{r\in R_0}\,\bigoplus_{t\in T^0_r}\,\bigoplus_{s\in F_t} A_s
		\;\longrightarrow\;
		\bigoplus_{s\in G} A_s ,
		\qquad G=\bigsqcup\nolimits_{t} F_t ,
	\end{equation*}
	of the symmetric monoidal category $(\cR,\oplus,O)$, in which each summand is tagged by its index $s\in G$ and occurs exactly once on both sides.
	Both restrictions induce the identity matching of tags, so they are equal by the coherence theorem for symmetric monoidal categories \cite[Chapter~XI]{maclane}, as in the proof of \cref{uniquenessprinciple}.
	Since the stage inclusions are jointly epic, the two composites agree.
	The Fubini statement is the special case of the two decompositions of $Y\times Z$ into rows and into columns.
\end{proof}

\subsection{Infinitary inclusion maps}\label{appinclusions}

Let's now generalize the inclusion maps of \cref{apptransitions} to the infinite case.

\begin{lemma}[infinitary inclusion maps]\label{infinclusion}
	Let $\iota: S\into T$ be an injection of sets of cardinality at most $\kappa$, let $(A_s)_{s\in S}$ and $(B_t)_{t\in T}$ be families, and let $(f_s: A_s\to B_{\iota(s)})_{s\in S}$ be morphisms.
	Write $j^A_F: \bigoplus_{s\in F}A_s\to\bigoplus_{s\in S}A_s$, for $F\in\Pfin(S)$, and similarly $j^B_G$, for the cocone maps of \cref{constrinfsum}.
	\begin{enumerate}
		\item There is exactly one morphism
		\begin{equation*}
			J_{\iota}[f] \,:\, \bigoplus_{s\in S} A_s \longrightarrow \bigoplus_{t\in T} B_t
			\qquad\text{with}\qquad
			J_{\iota}[f]\circ j^A_F \;=\; j^B_{\iota F}\circ t_{\iota|_F}[f|_F]
			\quad\text{for every } F\in\Pfin(S),
		\end{equation*}
		where $t_{\iota|_F}[f|_F]$ is the finite inclusion-type morphism of \cref{definclusiontype}.
		\item $J_{\iota'}[g]\circ J_{\iota}[f] = J_{\iota'\circ\iota}[g\circ f]$ for composable data, and $J_{\id}[\id]=\id$.
		\item For an inclusion $S\subseteq T$ and identity entries, $J$ is the canonical comparison map induced by $\Pfin(S)\subseteq\Pfin(T)$, as in the support lemma (\cref{collapse}); and for finite $S$ it is the composite $j^B_{\iota S}\circ t_{\iota}[f]$.
	\end{enumerate}
\end{lemma}

\begin{proof}
	(i) The prescribed composites form a cocone.
	Around each comparison square, both routes are finite inclusion-type morphisms relative to the same injection and family, so they agree by \cref{uniquenessprinciple}; existence and uniqueness then follow from the universal property of the colimit.

	(ii), (iii) In each equation, both sides satisfy the defining stage identities of the same map $J$, by the composition law of \cref{uniquenessprinciple} and the compatibility of the cocone maps; they agree by the uniqueness in (i).
\end{proof}

We call the maps $J_{\iota}[f]$ the \newterm{infinitary inclusion maps}.
Mind that each is attached to a specified injection and family of morphisms.
No claim is made that two unrelated canonical maps with the same boundary agree.

\begin{lemma}[compatibilities]\label{infinclusioncompat}
	The maps of \cref{infinclusion} interact as expected with the canonical isomorphisms of \cref{secinfsums}.
	\begin{enumerate}
		\item \emph{Flattening.} Let $\iota: T\into U$ be an injection, let $(S_t)_{t\in T}$ and $(B_u)_{u\in U}$ be families of sets with injections $k_t: S_t\into B_{\iota(t)}$, and write $S=\bigsqcup_{t}S_t$ and $B=\bigsqcup_{u}B_u$ for the disjoint unions and $k: S\into B$ for the induced injection.
		Then, for every family of entry morphisms $(f_s: A_s\to C_{k(s)})_{s\in S}$ into a family $(C_b)_{b\in B}$, the generalized associativity isomorphisms of \cref{fubini} intertwine the nested inclusion maps with the flattened ones:
		\begin{equation*}
		\begin{tikzcd}[column sep=large]
			\displaystyle\bigoplus_{t\in T}\,\bigoplus_{s\in S_t} A_s \ar{r}{\cong} \ar{d}[swap]{J_{\iota}[J_{k_t}[f]]} & \displaystyle\bigoplus_{s\in S} A_s \ar{d}{J_k[f]} \\
			\displaystyle\bigoplus_{u\in U}\,\bigoplus_{b\in B_u} C_b \ar{r}{\cong} & \displaystyle\bigoplus_{b\in B} C_b
		\end{tikzcd}
		\end{equation*}
		where the left-hand map is the inclusion map of the outer sums whose entries are the inner inclusion maps.
		(Both the outer and the inner index sets may grow; nested subsets $S'_t\subseteq S_t$ of a fixed partition are the case of an identity $\iota$ and identity entries.)
		\item \emph{Distributors.} For every object $C$, writing $d$ for the isomorphisms of \cref{infdistr},
		\begin{equation*}
			d\circ\big(1_C\otimes J_{\iota}[f]\big) \;=\; J_{\iota}\big[1_C\otimes f\big]\circ d,
		\end{equation*}
		and likewise on the other side.
	\end{enumerate}
\end{lemma}

\begin{proof}
	(i) Precompose both routes with the stage of the top-left corner given by a finite set of blocks $T_0\in\Pfin(T)$ and finite subsets $F_t\in\Pfin(S_t)$ for $t\in T_0$; these stages are jointly epic, computing the top-left corner as an iterated filtered colimit (Steps 1--3 of \cref{appfubini}).
	Put $G=\bigsqcup_{t\in T_0}F_t$ and $H=k(G)$, both finite.
	By construction (\cref{constrinfsum,infinclusion}, and Step 4 of \cref{appfubini} for the horizontal isomorphisms), writing $a_F$ for the finite associativity isomorphism flattening the nested stage onto the unbiased sum over $G$, both routes restrict on this stage to composites $j^{C}_{H}\circ(\text{finite morphism})\circ a_F$, with the \emph{same} cocone map $j^{C}_{H}$ of the bottom-right colimit; and both finite morphisms are inclusion-type (\cref{definclusiontype}), relative to the same injection $G\into H$ of \emph{finite} sets and the same entries $f|_G$.
	They agree by the uniqueness principle (\cref{uniquenessprinciple}), so the two routes agree on every stage, hence altogether.
	Mind that the argument factors through $j^{C}_{H}$ without ever cancelling it; cocone maps need not be monic.

	(ii) Test on the morphisms $1_C\otimes j^A_F$, which are jointly epic because $C\otimes-$ preserves the defining filtered colimit.
	By construction (\cref{infdistr}), $d$ restricts on each finite stage to the finite distributor, so both routes, precomposed with $1_C\otimes j^A_F$, take the form $j^{C\otimes B}_{\iota F}\circ(\text{finite map})$, the finite maps being $d\circ\big(1_C\otimes t_{\iota|_F}[f|_F]\big)$ and $t_{\iota|_F}[1_C\otimes f|_F]\circ d$ with finite distributors; these agree by naturality of the finite distributor in the entries and its coherence with the additive structure maps, the summands being labelled by pairwise distinct indices.
\end{proof}

These two statements also enable the summand-restriction arguments used in the main text: restricting a morphism along the injection of a summand is precomposing with the map $J$ of a one-element inclusion, and \cref{infinclusioncompat} slides such restrictions past the canonical isomorphisms.

\subsection{Windowed coherence for matrix composition}\label{appwindows}

In this subsection we prove the coherence identities needed for \cref{matbicat}, the pentagon and the triangle.
The strategy is finitary.
Every iterated matrix product is the filtered colimit of its \emph{finite windows} (defined below); the structure maps of \cref{matbicat} are computed window by window; and at each window the identities hold because they hold for \emph{finite} matrices over a tight bimonoidal category \cite[8.4.12]{johnsonyau}.
Passing to the colimit then proves them in $\RMat$.

Throughout, fix composable matrices $M_i: X_{i-1}\profunto X_i$ for $1\le i\le n$, and endpoints $x_0\in X_0$ and $x_n\in X_n$.
By a \newterm{bracketing} $b$ of the composite $M_n\circ\dots\circ M_1$ we mean a parenthesization of the word; its entry at $(x_0,x_n)$ is an iterated expression in $\oplus$ and $\otimes$, with the sum nodes evaluated by \cref{constrinfsum}.

\begin{definition}[windows]\label{defwindow}
	A \newterm{window} is a tuple $F=(F_1,\dots,F_{n-1})$ of finite subsets $F_i\subseteq X_i$ of the intermediate index sets; windows form a directed poset $D\colonequals\prod_{i=1}^{n-1}\Pfin(X_i)$ under componentwise inclusion.
	The \newterm{windowed product} $C_b(F)$ is the entry at $(x_0,x_n)$ of the bracketing $b$ with every intermediate index $y_i$ restricted to $F_i$: equivalently, the $b$-composite of the finite matrices obtained by restricting each $M_i$ to $F_{i-1}\times F_i$, where $F_0=\{x_0\}$ and $F_n=\{x_n\}$.
	We write $C_b$ for the entry with the full index sets, which is the entry of the composite in $\RMat$.
\end{definition}

\begin{construction}[window transitions]\label{windowtransitions}
	For $F\subseteq F'$ in $D$, define $t_{F\subseteq F'}: C_b(F)\to C_b(F')$ by recursion on the bracketing.
	At the outermost composition node, splitting the string at $X_j$,
	\begin{equation*}
		C_b(F) \;=\; \bigoplus_{y\in F_j}\, L_y(F)\otimes R_y(F),
	\end{equation*}
	where $L_y$ and $R_y$ denote the windowed products of the two substrings, with endpoints $(x_0,y)$ and $(y,x_n)$ respectively; take the inclusion-type morphism (\cref{definclusiontype}) relative to the inclusion $F_j\subseteq F'_j$ and the family of the recursively defined transitions $t\otimes t$ on the old summands.
	By the uniqueness principle (\cref{uniquenessprinciple}) and bifunctoriality of $\otimes$, these morphisms compose, making $C_b(-)$ a functor $D\to\cR$; the same recursion, with the infinitary inclusion maps $J$ of \cref{infinclusion} at the outermost sum, defines cocone maps $t_F: C_b(F)\to C_b$.
\end{construction}

\begin{lemma}[window exhaustion]\label{windowcolim}
	For every bracketing $b$, the maps $t_F$ exhibit
	\begin{equation*}
		C_b \;\cong\; \colim_{F\in D}\, C_b(F) .
	\end{equation*}
\end{lemma}

\begin{proof}
	Induction on the bracketing; for a single letter there is nothing to prove.
	At the outermost node, splitting at $X_j$, \cref{constrinfsum} gives
	$C_b \cong \colim_{G\in\Pfin(X_j)} \bigoplus_{y\in G} L_y\otimes R_y$.
	By the inductive hypothesis, $L_y$ and $R_y$ are the colimits of their windowed stages; since $\otimes$ preserves filtered colimits in each variable, $L_y\otimes R_y$ is the colimit of $L_y(F)\otimes R_y(F)$: the two factors are windowed over disjoint groups of coordinates, so this is a colimit over their product poset.
	By Step~1 of \cref{appfubini}, the finite sum over $G$ commutes with these filtered colimits; Step 1 produces a colimit over a product of copies of the window poset, one for each $y\in G$, on which the diagonal, where the finitely many terms share the same windows, is final.
	Altogether this gives a colimit over the directed poset $\Pfin(X_j)\times\prod_{i\neq j}\Pfin(X_i)=D$.
	Stage by stage, the resulting comparison maps are the maps $J$ of \cref{infinclusion} relative to the same index data as the cocone maps of \cref{windowtransitions}, so the two cocones agree by the uniqueness in \cref{infinclusion}.
\end{proof}

Call two bracketings $b$, $b'$ of the same string \newterm{adjacent} if they differ by a single application of associativity, and write $\alpha_{b,b'}: C_b\to C_{b'}$ for the corresponding structure map of $\RMat$: the associator of \cref{matbicat} for the three sub-composites involved, whiskered with the identities of the remaining letters.
Analogously, when one letter of the string is a Kronecker matrix $\delta$, write $\upsilon: C_b\to C_{b_0}$ for the whiskered unitor of \cref{matbicat}, where $b_0$ brackets the string with the letter $\delta$ deleted.

\begin{lemma}[structure maps are windowed]\label{windowstructure}
	In the situation above:
	\begin{enumerate}
		\item For adjacent bracketings there are isomorphisms $\alpha_F: C_b(F)\to C_{b'}(F)$, namely the corresponding associators of finite matrices, which commute with the transition maps and satisfy the identity $\alpha_{b,b'}\circ t_F = t_F\circ\alpha_F$.
		\item For a string containing a Kronecker letter in an \emph{internal} position, the analogous statement holds for $\upsilon$ and the finite unitors $\upsilon_F$, on the cofinal family of windows whose two components adjacent to the Kronecker letter are equal.
	\end{enumerate}
\end{lemma}

\begin{proof}
	\emph{Step 1: finite path forms.}
	Fix a window $F$ and induct on the bracketing.
	At a composition node splitting the string at $X_j$, apply the inductive identifications in the two tensor factors, then finite distributivity on both sides of the sum over $F_j$, then finite generalized associativity.
	This produces an isomorphism
	\begin{equation*}
		P_b(F) \,:\, C_b(F) \;\xrightarrow{\ \cong\ }\; \bigoplus_{p\,\in\,\prod_i F_i} m_b(p)
	\end{equation*}
	onto the \newterm{path form} of the window, the finite sum, over the paths $p=(y_1,\dots,y_{n-1})$, of the $b$-bracketed products $m_b(p)$ of the entries along $p$.
	Label the $i$-th entry of a path by the triple $(i,y_{i-1},y_i)$ {before} specializing to the actual objects.
	Distinct paths, and distinct positions along a path, then carry pairwise distinct formal monomials, even when the letters of the string repeat, as for the powers of a single matrix.
	This is the regularity hypothesis of the coherence theorem for tight bimonoidal categories, so any two composites of structure isomorphisms inducing this matching of summands are equal \cite[3.10.7]{johnsonyau}, the multiplicative braiding not being involved.
	In particular $P_b(F)$ does not depend on the order of distribution, and it is natural in the entries, each constituent being natural.

	\emph{Step 2: the full path form.}
	The same induction, with the infinitary isomorphisms of \cref{infdistr,fubini} in place of the finite ones, produces an isomorphism $P_b$ of the full entry $C_b$ onto the \emph{full path form} $\bigoplus_{p\in\prod_i X_i} m_b(p)$, the walk formula of \cref{secgraphs}.

	\emph{Step 3: window maps become tagged inclusions.}
	We claim that the path forms intertwine the window maps with inclusion maps along the rectangle inclusions $\rho:\prod_i F_i\into\prod_i F'_i$ and $\rho_F:\prod_i F_i\into\prod_i X_i$, with identity entries on the tensor words:
	\begin{equation*}
		P_b(F')\circ t_{F\subseteq F'} \;=\; t_{\rho}[\id]\circ P_b(F),
		\qquad\qquad
		P_b\circ t_F \;=\; J_{\rho_F}[\id]\circ P_b(F) .
	\end{equation*}
	Induct again on the bracketing; for a single letter all the maps involved are identities.
	At the outermost node, $t_{F\subseteq F'}$ is, by \cref{windowtransitions}, the inclusion-type morphism of the sum over $F_j\subseteq F'_j$ whose entries are the transitions of the two substrings, tensored together; by the inductive hypothesis and bifunctoriality, the path forms of the factors turn each entry into a tensor product of two inclusion maps with identity entries.
	The distributor identity of \cref{infinclusioncompat}(ii) moves these maps out of the tensor factors, and the flattening identity of \cref{infinclusioncompat}(i) transports the resulting nested inclusion map onto the flattened path sums, leaving the tensor words untouched; mind that a window inclusion enlarges the outer index set and the inner ones at once, which is exactly what \cref{infinclusioncompat}(i) allows.
	At the finite stages the same two identities hold with $t$ in place of $J$, by the uniqueness principle (\cref{uniquenessprinciple}) together with the naturality of the finite distributors and their coherence with the additive structure.
	The composite is then an inclusion map along $\rho$ with identity entries, by \cref{uniquenessprinciple} again, and the same computation with the maps $J$ at the outermost node proves the claim for the cocone maps $t_F$.

	\emph{Step 4: the whiskered associator in path form.}
	Let $b$ and $b'$ be adjacent.
	We claim that
	\begin{equation*}
		P_{b'}\circ \alpha_{b,b'} \;=\; J_{\id}[a]\circ P_b,
	\end{equation*}
	where $a_p: m_b(p)\to m_{b'}(p)$ is the associator of $(\cR,\otimes,I)$ rebracketing the tensor word of each path.
	By \cref{matbicat}, $\alpha_{b,b'}$ is a composite of instances of infinitary distributivity, generalized associativity, and the associator of $\otimes$, whiskered with the identities of the remaining letters.
	Each instance is compatible with the finite stages of the sums involved.
	The isomorphisms of \cref{infdistr} restrict to the finite distributors by construction, those of \cref{fubini} are built in \cref{appfubini} as colimits of stage-wise finite coherence maps, and the associator of $\otimes$ is natural.
	The identities of Step 3 propagate these stage restrictions through the whiskering and through the passage to the path forms, so $P_{b'}\circ\alpha_{b,b'}$ agrees, on every rectangle stage $G=\prod_i F_i$ of the full path form, with the stage map of $J_{\id}[a]$, both being the cocone map at $G$ composed with the finite rebracketing $t_{\id}[a|_G]$.
	The rectangle stages are jointly epic, being cofinal among the finite stages; every finite set of paths is contained in the rectangle of its coordinate projections.
	So the two maps of the claim agree.

	\emph{Step 5: proof of (i).}
	In path form, $\alpha_F$ is the finite rebracketing $t_{\id}[a|_F]$; indeed $P_{b'}(F)\circ\alpha_F$ and $t_{\id}[a|_F]\circ P_b(F)$ are parallel composites of structure isomorphisms inducing the identity matching of the path tags, equal by the coherence of Step 1.
	Conjugating by the invertible path forms, the two sides of $\alpha_{b,b'}\circ t_F=t_F\circ\alpha_F$ become $J_{\id}[a]\circ J_{\rho_F}[\id]$ and $J_{\rho_F}[\id]\circ t_{\id}[a|_F]$, and both equal $J_{\rho_F}[a|_F]$ by the composition law and the finite case of \cref{infinclusion}.
	The commutation of the $\alpha_F$ with the transition maps is the finite instance of the same computation (\cref{uniquenessprinciple}).

	\emph{Step 6: proof of (ii).}
	Let the letter in position $k$, with $1<k<n$, be the Kronecker matrix $\delta$, and restrict to the windows with $F_{k-1}=F_k$; these are cofinal, as one can enlarge both components to their union, and on them the restricted Kronecker matrix is the square Kronecker matrix of the window.
	In the path form of such a window, a path taking an off-diagonal step through $\delta$ has a null tensor word, by absorption, and the support lemma (\cref{collapse}) collapses the sum onto the \emph{diagonal} paths, those with $y_{k-1}=y_k$.
	Deleting the repeated index is a bijection from the diagonal paths of the window onto the paths of the shortened string with window $\overline F$, and deleting the corresponding unit factor is an isomorphism $u_p: m_b(p)\to m_{b_0}(\overline p)$ of tensor words, a composite of unitors.
	By \cref{matbicat}, the unitors of $\RMat$ are built from absorption, the support collapse, and the unitors of $\otimes$; conjugated by the path forms and by the finite and infinitary support collapses, $\upsilon_F$ becomes the finite inclusion map $t[u]$ along this bijection, by the coherence of Step 1, and $\upsilon$ becomes the map $J[u]$, stage by stage as in Step 4.
	Mind that the rectangle stages with equal components in positions $k-1$ and $k$ are still jointly epic, and that their inclusions preserve diagonal paths.
	The identity $\upsilon\circ t_F = t_F\circ\upsilon_F$ then follows as in Step 5.
	(At an endpoint of the string the anchored windows do not match across the letter, and the corresponding maps are support collapses rather than square-matrix unitors; the triangle identity of \cref{matcoherence} only needs the internal case.)
\end{proof}

\begin{proposition}[pentagon and triangle]\label{matcoherence}
	The associators and unitors of \cref{matbicat} satisfy the pentagon and triangle identities.
\end{proposition}

\begin{proof}
	\emph{Pentagon.}
	Fix a fourfold composite and an entry.
	The two sides of the pentagon are composites of whiskered associators between bracketings of the same string, so by \cref{windowstructure}(i) their restrictions along $t_F$ are the corresponding composites of finite associators.
	These agree at every window, being the pentagon for finite matrices over a tight bimonoidal category \cite[Definition~8.4.11 and Theorem~8.4.12]{johnsonyau}; the multiplicative braiding is not needed there, entering only the further monoidal structure on the matrix bicategory.
	(One translation is needed.
	The composition formula there \cite[(8.1.4)]{johnsonyau} tensors in the classical order, $B_{kj}\otimes A_{ji}$; applying the theorem to the reversed rig category $\cR^{\mathrm{rev}}$ of \cref{defrev}, with $A_{ji}=M(i,j)$ and $B_{kj}=N(j,k)$, yields exactly our diagrammatic products $M(i,j)\otimes N(j,k)$, with no braiding involved; and $\cR^{\mathrm{rev}}$ is tight bimonoidal exactly when $\cR$ is.)
	Since the cocone maps $t_F$ are jointly epic (\cref{windowcolim}), the two sides agree.

	\emph{Triangle.}
	The same argument for the string $(M,\delta_Y,N)$, restricting to the cofinal windows of \cref{windowstructure}(ii), on which the restricted Kronecker matrix is the finite Kronecker matrix of the window and the finite triangle identity applies.
\end{proof}

\subsection{Construction of the double category of matrices}\label{appdouble}

In this subsection we construct the double category of \cref{doublecat} by pasting in the bicategory $\RMat$, and we identify the resulting operations with the componentwise formulas of \cref{doubleconstruction}.
The following construction is that of Buckley and Garner \cite[Definition~9.6]{buckleygarner}, with the direction of the 2-cells filling the squares reversed.
For a strict 2-category and the inclusion of its underlying 1-category, it gives the classical double category of quintets.
(Closely related mechanisms, the folding and holonomy structures on double categories, for which quintets are also the motivating example, appear in \cite[Definitions~6.5--6.6]{fiore}.)

\begin{lemma}[double categories from pseudofunctors]\label{quintets}
	Let $\cat{B}$ be a bicategory, let $\cat{C}$ be a category with the same objects, and let $F:\cat{C}\to\cat{B}$ be an identity-on-objects pseudofunctor, with compositors $\gamma_{g,f}: Fg\circ Ff\Rightarrow F(gf)$ and unit comparisons $\iota_X: 1_X\Rightarrow F(\mathrm{id}_X)$.
	Then the following data form a pseudo double category.
	\begin{itemize}
		\item Objects and loose morphisms are those of $\cat{B}$; tight morphisms are those of $\cat{C}$.
		\item A square from $M: X\profunto Y$ to $N: X'\profunto Y'$ over $(f: X\to X',\ g: Y\to Y')$ is a 2-cell $\hat\varphi: Fg\circ M \Rightarrow N\circ Ff$ of $\cat{B}$.
		\item The vertical composite of $\hat\varphi$ with $\hat\psi: Fg'\circ N\Rightarrow P\circ Ff'$ is the pasting
		\begin{equation*}
		\begin{aligned}
			F(g'g)\circ M \;&\Rightarrow\; Fg'\circ(Fg\circ M) \xRightarrow{\ \hat\varphi\ } Fg'\circ(N\circ Ff) \;\Rightarrow\; (Fg'\circ N)\circ Ff \\
			&\xRightarrow{\ \hat\psi\ } (P\circ Ff')\circ Ff \;\Rightarrow\; P\circ F(f'f),
		\end{aligned}
		\end{equation*}
		where the unlabelled 2-cells are composites of associators and of (inverses of) compositors, and $\hat\varphi$ and $\hat\psi$ act by whiskering.
		\item The horizontal composite of $\hat\varphi$ with $\hat\psi: Fh\circ M'\Rightarrow N'\circ Fg$, for $M': Y\profunto Z$ and $N': Y'\profunto Z'$, is the pasting
		\begin{equation*}
		\begin{aligned}
			Fh\circ(M'\circ M) \;&\Rightarrow\; (Fh\circ M')\circ M \xRightarrow{\ \hat\psi\ } (N'\circ Fg)\circ M \;\Rightarrow\; N'\circ(Fg\circ M) \\
			&\xRightarrow{\ \hat\varphi\ } N'\circ(N\circ Ff) \;\Rightarrow\; (N'\circ N)\circ Ff .
		\end{aligned}
		\end{equation*}
		\item The identity square of $M$ and the unit square of a tight morphism $f$ are the evident composites of unitors and unit comparisons.
	\end{itemize}
	Its loose bicategory is $\cat{B}$, and every tight morphism $f$ has a companion, namely $Ff$, with structure cells built from unitors and unit comparisons.
\end{lemma}

\begin{proof}
	\emph{Step 1: the axioms.}
	We must check that squares form a category under vertical composition; that horizontal composition is functorial with respect to vertical composition and preserves identity squares; that the unit squares are functorial in the tight morphism; and that the associators and unitors of $\cat{B}$, conjugated by unit comparisons into globular squares, are natural with respect to horizontal composition and satisfy the pentagon and triangle identities.
	Each axiom asserts an equality between two composite 2-cells of $\cat{B}$ with the same boundary.
	On either side, the composite alternates \emph{canonical} cells, composites of associators and unitors of $\cat{B}$, compositors, unit comparisons, and their inverses, with whiskerings of the \emph{given} cells $\hat\varphi,\hat\psi,\dots$ entering the axiom; and both sides involve the same given cells in the same planar order, except in the interchange axiom, treated in Step 3.

	\emph{Step 2: normal form.}
	In the pastings at hand, a canonical cell standing next to a whiskered given cell either rebrackets the boundary of that cell, and then the two slide past each other by the naturality of the associators and unitors, or acts on letters disjoint from its boundary, and then they slide past each other by the interchange law of $\cat{B}$.
	Sliding all given cells together, each side becomes $c'\circ m\circ c$, where $m$ composes the given cells, each whiskered by identities on a common fully unpacked boundary, in their planar order, and $c$, $c'$ are canonical.
	For the axioms whose two sides carry the given cells in the same order, the middles agree, and the comparison reduces to the outer canonical cells.

	\emph{Step 3: interchange.}
	Write $\varphi,\psi$ for the left column of the interchange axiom and $\varphi',\psi'$ for the right one.
	The normal form of the horizontal composite of the two vertical composites carries the given cells in the order $\hat\varphi',\hat\psi',\hat\varphi,\hat\psi$, while that of the vertical composite of the two horizontal ones carries them in the order $\hat\varphi',\hat\varphi,\hat\psi',\hat\psi$.
	The two differ by one exchange of the adjacent cells $\hat\psi'$ and $\hat\varphi$, which are whiskered on disjoint letters; exchanging them is one more instance of the interchange law of $\cat{B}$, and the comparison again reduces to the outer canonical cells.

	\emph{Step 4: the canonical residue.}
	The remaining comparisons are between parallel composites of canonical cells arising from one \emph{fixed labelled pasting diagram}, the same word of tight and loose letters on both sides, with the canonical cells reassociating it or comparing two decompositions of the same vertical word; they are evaluations of parallel formal composites.
	All \emph{formal} diagrams for a pseudofunctor commute \cite[Theorems~7.18 and~7.21]{malkiewichponto}, see also \cite{gurski}, so the two sides agree.
	This settles the axioms of Steps 2 and 3; it also settles the unit laws of vertical composition, the preservation of identity squares, and the functoriality of the unit squares, where the squares involved are themselves canonical, with the unit axioms of the pseudofunctor entering as formal diagrams.

	\emph{Step 5: companions.}
	For a tight morphism $f$, take $\widehat f = Ff$, with structure cells
	\begin{equation*}
		q \,\colonequals\, 1_{Ff}\circ\iota_X \,:\, Ff\circ 1_X\Longrightarrow Ff\circ F(\mathrm{id}_X),
		\qquad\quad
		p \,\colonequals\, \iota_Y^{-1}\circ 1_{Ff} \,:\, F(\mathrm{id}_Y)\circ Ff\Longrightarrow 1_Y\circ Ff,
	\end{equation*}
	squares from $1_X$ to $Ff$ over $(\mathrm{id}_X,f)$ and from $Ff$ to $1_Y$ over $(f,\mathrm{id}_Y)$.
	Both are canonical, so the two companion identities, the vertical composite of $q$ and $p$ being the unit square of $f$ and their horizontal composite being the identity square of $Ff$ modulo unitors, are again comparisons of parallel canonical composites over a fixed labelled diagram, and hold by Step 4.

	\emph{Step 6: the loose bicategory.}
	A square over identity tight morphisms is a 2-cell $F(\mathrm{id})\circ M\Rightarrow N\circ F(\mathrm{id})$, and conjugation by the invertible cells $\iota$ and the unitors identifies these squares with the 2-cells $M\Rightarrow N$ of $\cat{B}$.
	By Steps 2 and 4, this identification matches vertical and horizontal composition of squares with vertical and horizontal composition in $\cat{B}$, and the globular structure squares with the associators and unitors of $\cat{B}$.
	The loose bicategory is therefore $\cat{B}$, and in particular its pentagon and triangle identities hold.
\end{proof}

\begin{proposition}[components of the pastings]\label{pastingcomponents}
	Apply \cref{quintets} to the bicategory $\RMat$ and to the pseudofunctor $(-)_!$ of \cref{companionfunctor}, and identify squares with fiberwise families as after \cref{defsquare}, via the canonical isomorphisms
	\begin{equation*}
		(g_!\circ M)(x,w)\;\cong\;\bigoplus_{y\in g^{-1}(w)} M(x,y),
		\qquad\qquad
		(N\circ f_!)(x,w)\;\cong\; N(fx,w) .
	\end{equation*}
	Then the vertical and horizontal pastings, the identity and unit squares, and the companion cells of \cref{quintets} have exactly the components stated in \cref{doubleconstruction,companionsprop}.
\end{proposition}

\begin{proof}
	\emph{Vertical pastings.}
	Fix $x$ and $v$ and unwind the pasting entrywise.
	The first unlabelled cell, from $\big((g'g)_!\circ M\big)(x,v)$ to $\big(g'_!\circ(g_!\circ M)\big)(x,v)$, collapses to the regrouping
	\begin{equation*}
		\bigoplus_{y\in(g'g)^{-1}(v)} M(x,y)
		\;\cong\;
		\bigoplus_{w\in g'^{-1}(v)}\ \bigoplus_{y\in g^{-1}(w)} M(x,y) :
	\end{equation*}
	both it and the generalized-associativity regrouping of \cref{doubleconstruction} satisfy the same finite-stage identities relative to the same reindexing of the fibers, which may be infinite, so they are equal by \cref{infinclusion,infinclusioncompat}.
	The whiskering of $\hat\varphi$ has components $\bigoplus_{w}(\hat\varphi_{x,w}\otimes 1)$ on $\bigoplus_{w} (g_!\circ M)(x,w)\otimes\delta(g'w,v)$, which the collapse of the $g'_!$ factor identifies with $\bigoplus_{w\in g'^{-1}(v)}\varphi_{x,w}$; this commutation is an instance of \cref{cannat}, legitimate because the Kronecker entries are fixed, with each whole fiber sum kept together as a single entry.
	Similarly, the whiskering of $\hat\psi$ collapses to the single component $\psi_{fx,v}$, and the remaining canonical cells collapse to identities.
	The total composite is the vertical formula of \cref{doubleconstruction}.

	\emph{Horizontal pastings.}
	Entrywise, the first unlabelled cell collapses to the regrouping
	\begin{equation*}
		\bigoplus_{z\in h^{-1}(v)}\,\bigoplus_{y} M(x,y)\otimes M'(y,z) \;\cong\; \bigoplus_{y}\, M(x,y)\otimes\Big(\bigoplus_{z\in h^{-1}(v)}M'(y,z)\Big)
	\end{equation*}
	by Fubini and distributivity; the whiskering of $\hat\psi$ collapses to $\bigoplus_y(\id\otimes\psi_{y,v})$; the middle associator collapses to the regrouping along the fibers of $g$ together with distributivity; the whiskering of $\hat\varphi$ collapses to $\bigoplus_w(\varphi_{x,w}\otimes\id)$; and the final associator collapses to the identity.
	At each step, the collapsed cell and the corresponding step of \cref{doubleconstruction} are composites of inclusion maps, distributors, and canonical isomorphisms relative to the same index data; the fibers may be infinite, so the comparisons are instances of \cref{infinclusion,infinclusioncompat}, with the distributor identity handling the steps that mix $\otimes$ with the insertions, and of \cref{cannat} for the whiskered squares, with the input fibers kept together.

	\emph{Identities, units, companions.}
	The identity square of $M$ collapses to identity components; the unit square of $f$ collapses to the canonical isomorphisms $\bigoplus_{x'\in f^{-1}(w)}\delta_X(x,x')\cong\delta_Y(fx,w)$ of \cref{collapse}; and the companion cells of \cref{quintets} collapse to the cells $q$ and $p$ of \cref{companionsprop}.
\end{proof}

The construction above lives under our standing assumptions, which the loose bicategory $\RMat$ needs anyway.
Its finite core does not, and this answers the first part of \cite[Question~A.1.5]{johnsonyauopen}, which asks whether the finite-matrix bicategory of a tight bimonoidal category is the horizontal bicategory of a double category.
Mind that every bicategory underlies \emph{some} double category, with only identity tight morphisms; see \cite{orendain} for this general lifting problem.
The content of the following statement is in the specific solution, with all functions as tight morphisms and companions for all of them.

\begin{proposition}[the finite double category over an arbitrary tight base]\label{finitedouble}
	Let $\cR$ be any tight bimonoidal category, not assumed semicocartesian or summable.
	Then finite sets, functions, finite $\cR$-matrices, and the 2-cells $g_{!}\circ M\Rightarrow N\circ f_{!}$ form a pseudo double category in which every function has a companion.
	Its loose bicategory is, after passing to a skeleton of finite sets, the finite-matrix bicategory of \cite[Theorem~8.4.12]{johnsonyau} applied to the \emph{reversed} base $\cR^{\mathrm{rev}}$ of \cref{defrev}; our composite tensors $M(i,j)\otimes N(j,k)$ in the diagrammatic order, while the convention of \cite[(8.1.4)]{johnsonyau} tensors $B_{kj}\otimes A_{ji}$.
	Reversal being involutive, applying the construction to $\cR^{\mathrm{rev}}$ realizes the matrix bicategory of \cite{johnsonyau} over any given tight base as the loose bicategory of such a double category.
\end{proposition}

\begin{proof}
	The reversal in the statement is the one used in the proof of \cref{matcoherence}, and $\cR^{\mathrm{rev}}$ is tight bimonoidal exactly when $\cR$ is.
	By \cref{quintets}, which assumes nothing beyond a bicategory and an identity-on-objects pseudofunctor, it suffices to make $f\mapsto f_{!}$ a pseudofunctor from finite sets and functions to finite matrices.
	The matrices $f_{!}$ have entries $I$ and $O$ only, and we take as compositors
	\begin{equation*}
		\gamma_{g,f} \,:\, (g_{!}\circ f_{!})(x,z) \;=\; \bigoplus_{y}\,\delta(fx,y)\otimes\delta(gy,z) \;\xrightarrow{\ \cong\ }\; \delta(gfx,z) \;=\; (gf)_{!}(x,z)
	\end{equation*}
	the canonical maps deleting the null summands and the unit factors, namely composites of absorbers, unitors of $\otimes$, and additive unitors, with no pointings involved; the unit comparisons are the equalities $(\mathrm{id})_{!}=\delta$.
	Each pseudofunctor axiom now asserts that two parallel composites of \emph{structure morphisms} of $\cR$ agree, between functorial expressions in the letters $I$ and $O$ built by $\oplus$ and $\otimes$.
	At a fixed pair of endpoints, at most one summand of such an expression is supported, i.e.~free of $O$-factors, namely the one indexed by the unique path through the graphs of the functions involved, when there is one.
	The distributivity normal form of each expression is therefore a single monomial in the letter $I$, or the empty sum; in both cases the regularity hypothesis of the coherence theorem for tight bimonoidal categories is satisfied, so the two composites agree \cite[Theorem~3.10.7]{johnsonyau}.
	Mind what this argument does \emph{not} use.
	Without initiality we cannot compare two arbitrary parallel morphisms out of a null object, but both sides of each axiom are composites of structure morphisms, which is exactly what coherence governs.
	\cref{quintets} now produces the double category and the companions.
\end{proof}

Without \cref{oinitial}, however, the finite statement is where the correspondence with the body ends.
An empty-fiber component $O\to N(fx,w)$ of a square may be absent, or may carry information, and the claims built on the injections (\cref{secinfsums}), on the uniqueness of empty-fiber data (\cref{twodirections}), and on conjoints (\cref{noconjoints,conjointdichotomy}) must not be imported.
The following strict example shows how much can vary.

\begin{example}[monads without initiality]\label{exnoninitialmonads}
	Take the category with objects $n\in\N$, no morphisms between distinct objects, and $\mathrm{End}(n)=\mathbb{F}_2$ under addition; put $m\oplus n = m+n$ and $m\otimes n = mn$ on objects, and
	\begin{equation*}
		a\oplus b \;=\; a+b,
		\qquad\qquad
		a\otimes b \;=\; na+mb
		\qquad\quad\text{(in $\mathbb{F}_2$)}
	\end{equation*}
	on arrows $a\in\mathrm{End}(m)$ and $b\in\mathrm{End}(n)$.
	All the rig laws hold strictly, with identity structure morphisms, and $\mathrm{End}(O)=\mathbb{F}_2$; the additive unit is not initial.
	On the Kronecker matrix $\delta_X$, for a finite set $X$, a 2-cell $u:\delta_X\Rightarrow\delta_X$ is an $X\times X$ array of bits, vertical composition is entrywise addition, and so is horizontal composition: $(v\circ u)_{x,z}=u_{x,z}+v_{x,z}$.
	Taking $\eta=\mu=u$, for an \emph{arbitrary} bit array $u$, satisfies both unit laws and associativity.
	Monads on $\delta_X$ with the same diagonal units can differ in their off-diagonal unit components, so the uniqueness of \cref{offdiagonal} does need semicocartesianness.
	(There is no contradiction with the uniqueness of units for a \emph{fixed} multiplication, which holds in any bicategory; here $\mu$ varies along with $\eta$.)
\end{example}

\bibliographystyle{alpha}
\bibliography{refs}

@book{maclane,
	author = {Mac Lane, Saunders},
	title = {Categories for the Working Mathematician},
	edition = {2},
	series = {Graduate Texts in Mathematics},
	volume = {5},
	publisher = {Springer},
	year = {1998},
}

@book{kelly,
	author = {Kelly, G. Maxwell},
	title = {Basic Concepts of Enriched Category Theory},
	series = {London Mathematical Society Lecture Note Series},
	volume = {64},
	publisher = {Cambridge University Press},
	year = {1982},
	note = {Republished in: Reprints in Theory and Applications of Categories 10 (2005)},
}

@article{lawvere-metric,
	author = {Lawvere, F. William},
	title = {Metric spaces, generalized logic, and closed categories},
	journal = {Rendiconti del Seminario Matematico e Fisico di Milano},
	volume = {43},
	pages = {135--166},
	year = {1973},
	note = {Republished in: Reprints in Theory and Applications of Categories 1 (2002)},
}

@incollection{benabou,
	author = {B{\'e}nabou, Jean},
	title = {Introduction to bicategories},
	booktitle = {Reports of the Midwest Category Seminar},
	series = {Lecture Notes in Mathematics},
	volume = {47},
	pages = {1--77},
	publisher = {Springer},
	year = {1967},
}

@article{distributeurs,
	author = {B{\'e}nabou, Jean},
	title = {Les distributeurs},
	journal = {Universit\'e Catholique de Louvain, Institut de Math\'ematique Pure et Appliqu\'ee, rapport},
	volume = {33},
	year = {1973},
}

@incollection{laplaza,
	author = {Laplaza, Miguel L.},
	title = {Coherence for distributivity},
	booktitle = {Coherence in Categories},
	series = {Lecture Notes in Mathematics},
	volume = {281},
	pages = {29--65},
	publisher = {Springer},
	year = {1972},
}

@book{johnsonyau,
	author = {Yau, Donald},
	title = {Bimonoidal Categories, {$E_n$}-Monoidal Categories, and Algebraic {$K$}-Theory. {Volume~I}: Symmetric Bimonoidal Categories and Monoidal Bicategories},
	series = {Mathematical Surveys and Monographs},
	volume = {283},
	publisher = {American Mathematical Society},
	year = {2024},
}

@misc{johnsonyauopen,
	author = {Johnson, Niles and Yau, Donald},
	title = {Bimonoidal Categories, {$E_n$}-Monoidal Categories, and Algebraic {$K$}-Theory (abridged version with open questions)},
	year = {2021},
	note = {arXiv:2107.10526},
}

@book{johnsonyau2,
	author = {Yau, Donald},
	title = {Bimonoidal Categories, {$E_n$}-Monoidal Categories, and Algebraic {$K$}-Theory. {Volume~II}: Braided Bimonoidal Categories with Applications},
	series = {Mathematical Surveys and Monographs},
	volume = {284},
	publisher = {American Mathematical Society},
	year = {2024},
}

@book{johnsonyau3,
	author = {Johnson, Niles and Yau, Donald},
	title = {Bimonoidal Categories, {$E_n$}-Monoidal Categories, and Algebraic {$K$}-Theory. {Volume~III}: From Categories to Structured Ring Spectra},
	series = {Mathematical Surveys and Monographs},
	volume = {285},
	publisher = {American Mathematical Society},
	year = {2024},
}

@book{gurski,
	author = {Gurski, Nick},
	title = {Coherence in Three-Dimensional Category Theory},
	series = {Cambridge Tracts in Mathematics},
	volume = {201},
	publisher = {Cambridge University Press},
	year = {2013},
}

@article{malkiewichponto,
	author = {Malkiewich, Cary and Ponto, Kate},
	title = {Coherence for bicategories, lax functors, and shadows},
	journal = {Theory and Applications of Categories},
	volume = {38},
	number = {12},
	pages = {328--373},
	year = {2022},
	note = {arXiv:2109.01249},
}

@article{fiore,
	author = {Fiore, Thomas M.},
	title = {Pseudo algebras and pseudo double categories},
	journal = {Journal of Homotopy and Related Structures},
	volume = {2},
	number = {2},
	pages = {119--170},
	year = {2007},
	note = {arXiv:math/0608760},
}

@article{street-ftm,
	author = {Street, Ross},
	title = {The formal theory of monads},
	journal = {Journal of Pure and Applied Algebra},
	volume = {2},
	number = {2},
	pages = {149--168},
	year = {1972},
}

@article{bcsw,
	author = {Betti, Renato and Carboni, Aurelio and Street, Ross and Walters, Robert},
	title = {Variation through enrichment},
	journal = {Journal of Pure and Applied Algebra},
	volume = {29},
	number = {2},
	pages = {109--127},
	year = {1983},
}

@misc{buckleygarner,
	author = {Buckley, Mitchell and Garner, Richard},
	title = {Composing double categories},
	year = {2026},
	note = {Preprint, arXiv:2610.41551},
}

@article{fgk,
	author = {Fiore, Thomas M. and Gambino, Nicola and Kock, Joachim},
	title = {Monads in double categories},
	journal = {Journal of Pure and Applied Algebra},
	volume = {215},
	number = {6},
	pages = {1174--1197},
	year = {2011},
}

@article{cruttwellshulman,
	author = {Cruttwell, G. S. H. and Shulman, Michael A.},
	title = {A unified framework for generalized multicategories},
	journal = {Theory and Applications of Categories},
	volume = {24},
	number = {21},
	pages = {580--655},
	year = {2010},
}

@article{shulman-framed,
	author = {Shulman, Michael},
	title = {Framed bicategories and monoidal fibrations},
	journal = {Theory and Applications of Categories},
	volume = {20},
	number = {18},
	pages = {650--738},
	year = {2008},
}

@article{wood-proarrows,
	author = {Wood, Richard J.},
	title = {Abstract pro arrows {I}},
	journal = {Cahiers de topologie et g\'eom\'etrie diff\'erentielle},
	volume = {23},
	number = {3},
	pages = {279--290},
	year = {1982},
}

@article{fritzrischel,
	author = {Fritz, Tobias and Rischel, Eigil Fjeldgren},
	title = {Infinite products and zero-one laws in categorical probability},
	journal = {Compositionality},
	volume = {2},
	number = {3},
	year = {2020},
	note = {arXiv:1912.02769},
}

@article{arbibmanes,
	author = {Arbib, Michael A. and Manes, Ernest G.},
	title = {Partially additive categories and flow-diagram semantics},
	journal = {Journal of Algebra},
	volume = {62},
	number = {1},
	pages = {203--227},
	year = {1980},
}

@phdthesis{haghverdi,
	author = {Haghverdi, Esfandiar},
	title = {A categorical approach to linear logic, geometry of proofs and full completeness},
	school = {University of Ottawa},
	year = {2000},
}

@article{lehmann,
	author = {Lehmann, Daniel J.},
	title = {Algebraic structures for transitive closure},
	journal = {Theoretical Computer Science},
	volume = {4},
	number = {1},
	pages = {59--76},
	year = {1977},
}

@book{leinster-operads,
	author = {Leinster, Tom},
	title = {Higher Operads, Higher Categories},
	series = {London Mathematical Society Lecture Note Series},
	volume = {298},
	publisher = {Cambridge University Press},
	year = {2004},
}

@incollection{kapranovvoevodsky,
	author = {Kapranov, Mikhail M. and Voevodsky, Vladimir A.},
	title = {2-categories and {Z}amolodchikov tetrahedra equations},
	booktitle = {Algebraic Groups and Their Generalizations: Quantum and Infinite-Dimensional Methods},
	series = {Proceedings of Symposia in Pure Mathematics},
	volume = {56, Part 2},
	pages = {177--259},
	publisher = {American Mathematical Society},
	year = {1994},
}

@book{albiackalton,
	author = {Albiac, Fernando and Kalton, Nigel J.},
	title = {Topics in {B}anach Space Theory},
	series = {Graduate Texts in Mathematics},
	volume = {233},
	publisher = {Springer},
	year = {2006},
}

@misc{wdiagrams,
	author = {Perrone, Paolo},
	title = {How to represent non-representable functors},
	year = {2024},
	note = {arXiv:2410.08019},
}

@article{litvinov,
	author = {Litvinov, G. L.},
	title = {The {M}aslov dequantization, idempotent and tropical mathematics: a brief introduction},
	journal = {Journal of Mathematical Sciences},
	volume = {140},
	number = {3},
	pages = {426--444},
	year = {2007},
	note = {arXiv:math/0507014},
}

@article{birkhoff1957,
	author = {Birkhoff, Garrett},
	title = {Extensions of {J}entzsch's theorem},
	journal = {Transactions of the American Mathematical Society},
	volume = {85},
	year = {1957},
	pages = {219--227},
}

@book{lemmensnussbaum,
	author = {Lemmens, Bas and Nussbaum, Roger},
	title = {Nonlinear {P}erron--{F}robenius Theory},
	series = {Cambridge Tracts in Mathematics},
	volume = {189},
	publisher = {Cambridge University Press},
	year = {2012},
}

@book{woess,
	author = {Woess, Wolfgang},
	title = {Random Walks on Infinite Graphs and Groups},
	series = {Cambridge Tracts in Mathematics},
	volume = {138},
	publisher = {Cambridge University Press},
	year = {2000},
}

@incollection{pimsner,
	author = {Pimsner, Mihai V.},
	title = {A class of {$C^*$}-algebras generalizing both {C}untz--{K}rieger algebras and crossed products by {$\mathbb{Z}$}},
	booktitle = {Free Probability Theory},
	series = {Fields Institute Communications},
	volume = {12},
	publisher = {American Mathematical Society},
	pages = {189--212},
	year = {1997},
}

@book{raeburn,
	author = {Raeburn, Iain},
	title = {Graph Algebras},
	series = {CBMS Regional Conference Series in Mathematics},
	volume = {103},
	publisher = {American Mathematical Society},
	year = {2005},
}

@article{karner,
	author = {Karner, Georg},
	title = {Continuous monoids and semirings},
	journal = {Theoretical Computer Science},
	volume = {318},
	number = {3},
	pages = {355--372},
	year = {2004},
}

@book{gondranminoux,
	author = {Gondran, Michel and Minoux, Michel},
	title = {Graphs, Dioids and Semirings: New Models and Algorithms},
	series = {Operations Research/Computer Science Interfaces},
	volume = {41},
	publisher = {Springer},
	year = {2008},
}

@book{kemenysnell,
	author = {Kemeny, John G. and Snell, J. Laurie},
	title = {Finite Markov Chains},
	publisher = {Van Nostrand},
	year = {1960},
}

@article{larsenskou,
	author = {Larsen, Kim G. and Skou, Arne},
	title = {Bisimulation through probabilistic testing},
	journal = {Information and Computation},
	volume = {94},
	number = {1},
	pages = {1--28},
	year = {1991},
}

@article{buchholz,
	author = {Buchholz, Peter},
	title = {Exact and ordinary lumpability in finite {M}arkov chains},
	journal = {Journal of Applied Probability},
	volume = {31},
	number = {1},
	pages = {59--75},
	year = {1994},
}

@book{yosida,
	author = {Yosida, K{\^o}saku},
	title = {Functional Analysis},
	edition = {Sixth},
	series = {Grundlehren der mathematischen Wissenschaften},
	volume = {123},
	publisher = {Springer},
	year = {1980},
}

@book{revuz,
	author = {Revuz, Daniel},
	title = {Markov Chains},
	edition = {Second},
	series = {North-Holland Mathematical Library},
	volume = {11},
	publisher = {North-Holland},
	year = {1984},
}

@book{pearl,
	author = {Pearl, Judea},
	title = {Heuristics: Intelligent Search Strategies for Computer Problem Solving},
	publisher = {Addison-Wesley},
	year = {1984},
}

@inproceedings{holte,
	author = {Holte, Robert C. and Perez, M. B. and Zimmer, Robert M. and MacDonald, Alan J.},
	title = {Hierarchical {A*}: searching abstraction hierarchies efficiently},
	booktitle = {Proceedings of the Thirteenth National Conference on Artificial Intelligence (AAAI-96)},
	pages = {530--535},
	year = {1996},
}

@book{bellman,
	author = {Bellman, Richard},
	title = {Dynamic Programming},
	publisher = {Princeton University Press},
	year = {1957},
}

@misc{nikolic,
	author = {Nikoli{\'c}, Branko and Di Pierro, Alessandra},
	title = {Note on filtered colimits of {Hilbert} spaces},
	year = {2019},
	note = {arXiv:1911.10060},
}

@misc{orendain,
	author = {Orendain, Juan},
	title = {Lifting bicategories through the {Grothendieck} construction},
	year = {2019},
	note = {arXiv:1910.13417},
}

@article{vasilakopoulou,
	author = {Vasilakopoulou, Christina},
	title = {Enriched duality in double categories: {$\mathcal{V}$}-categories and {$\mathcal{V}$}-cocategories},
	journal = {Journal of Pure and Applied Algebra},
	volume = {223},
	pages = {2889--2947},
	year = {2019},
	note = {arXiv:1704.00329},
}

@misc{goldstern,
	author = {Goldstern, Martin},
	title = {Completion of semirings},
	year = {2002},
	note = {arXiv:math/0208134. English summary of the author's 1985 diploma thesis, TU Wien},
}

@article{gerhold,
	author = {Gerhold, Malte and Lachs, Stephanie and Sch{\"u}rmann, Michael},
	title = {Categorial independence and {L}{\'e}vy processes},
	journal = {Symmetry, Integrability and Geometry: Methods and Applications (SIGMA)},
	volume = {18},
	pages = {075},
	year = {2022},
	note = {arXiv:1612.05139},
}

@article{fritzgraphs,
	author = {Fritz, Tobias},
	title = {A unified construction of semiring-homomorphic graph invariants},
	journal = {Journal of Algebraic Combinatorics},
	volume = {54},
	number = {3},
	pages = {693--718},
	year = {2021},
}

@article{witsenhausen,
	author = {Witsenhausen, H. S.},
	title = {The zero-error side information problem and chromatic numbers},
	journal = {IEEE Transactions on Information Theory},
	volume = {22},
	number = {5},
	pages = {592--593},
	year = {1976},
}

@article{nayaktuncelrose,
	author = {Nayak, Jayanth and Tuncel, Ertem and Rose, Kenneth},
	title = {Zero-error source--channel coding with side information},
	journal = {IEEE Transactions on Information Theory},
	volume = {52},
	number = {10},
	pages = {4626--4629},
	year = {2006},
}

\end{document}